\documentclass[11pt,a4paper]{article}
\usepackage[T1]{fontenc}
\ifdefined\XeTeXversion\else\usepackage[utf8]{inputenc}\fi
\usepackage[margin=28mm,top=29mm,bottom=30mm,headheight=14pt,headsep=15pt]{geometry}
\usepackage{amsmath,amssymb,amsthm,array}
\usepackage{xcolor}
\usepackage{mathptmx}
\usepackage{microtype}
\usepackage{cite}
\usepackage{fancyhdr}
\usepackage[hidelinks,
  pdftitle={The James constant and a Liouville theorem for the Navier-Stokes equations},
  pdfauthor={Qi Liu},
  pdfkeywords={James constant, Navier--Stokes equations, Liouville theorem},
  pdfsubject={Liouville theorems for the three-dimensional Navier-Stokes equations}]{hyperref}
\theoremstyle{plain}
\newtheorem{theorem}{Theorem}[section]
\newtheorem{lemma}[theorem]{Lemma}
\newtheorem{corollary}[theorem]{Corollary}
\newtheorem{rotationcor}{Corollary}[theorem]

\newtheorem{proposition}[theorem]{Proposition}
\theoremstyle{definition}
\newtheorem{definition}[theorem]{Definition}
\newtheorem{example}[theorem]{Example}
\newtheorem{remark}[theorem]{Remark}
\newtheorem*{comparison}{Remark}
\numberwithin{equation}{section}
\newcommand{\R}{\mathbb{R}}
\newcommand{\T}{\mathbb{T}}
\newcommand{\Z}{\mathbb{Z}}
\newcommand{\dv}{\operatorname{div}}

\newcommand{\tr}{\operatorname{tr}}
\newcommand{\dx}{\,dx\,dt}
\newcommand{\dd}{\,d}
\newcommand{\e}{\mathrm{e}}
\newcommand{\ii}{\mathrm{i}}
\newcommand{\av}{\mathop{\mathbb E}}
\newcommand{\Jt}{\widetilde J}
\newcommand{\F}{\mathcal F}
\newcommand{\Kb}{\mathcal K}
\newcommand{\G}{\mathcal G}
\newcommand{\A}{\mathcal A}
\newcommand{\KN}{Koch, Nadirashvili, Seregin and \v{S}ver\'ak}
\title{The James constant and a Liouville theorem for the Navier--Stokes equations}
\author{Qi Liu}
\date{}
\makeatletter
\renewcommand{\maketitle}{%
  \thispagestyle{empty}%
  \begingroup
  \setlength{\parindent}{0pt}%
  \centering
  \hrule height 1.3pt\vspace{10pt}
  {\LARGE\bfseries \@title\par}
  \vspace{9pt}\hrule height 0.45pt\vspace{14pt}
  {\large \@author\par}
  \vspace{4pt}
  {\small School of Mathematics and Statistics, Anqing Normal University\\
  Anqing, Anhui 246133, China\par}
  {\small\href{mailto:liuq67@aqnu.edu.cn}{liuq67@aqnu.edu.cn}\par}
  \vspace{5pt}
  \endgroup
}
\makeatother

\hypersetup{linktoc=all,bookmarksnumbered=true}
\makeatletter
\renewcommand*\l@section[2]{%
  \addpenalty{-\@highpenalty}%
  \vskip 12pt\relax
  \@dottedtocline{1}{0em}{1.5em}{\bfseries #1}{#2}}
\renewcommand*\l@subsection[2]{%
  \@dottedtocline{2}{1.5em}{2.25em}{#1}{#2}}
\renewcommand{\tableofcontents}{%
  \clearpage\thispagestyle{plain}%
  \pdfbookmark[1]{Contents}{paper-contents}%
  \begingroup
    \parindent\z@ \parskip\z@
    \renewcommand{\@dotsep}{3.3}%
    \renewcommand{\@pnumwidth}{1.85em}%
    \renewcommand{\@tocrmarg}{2.65em}%
    {\normalfont\fontsize{18}{22}\selectfont\bfseries\contentsname\par}%
    \vspace{24pt}%
    \normalfont\fontsize{12.2}{15.6}\selectfont
    \@starttoc{toc}%
  \endgroup
  \clearpage}
\renewcommand\subsection{\@startsection{subsection}{2}{\z@}%
    {-2.45ex\@plus -.6ex\@minus -.2ex}{1.0ex\@plus .2ex}%
    {\normalfont\large\bfseries}}
\makeatother

\begin{document}
\pagenumbering{roman}
\vspace*{43pt}
\maketitle
\vspace{22pt}

\begin{abstract}
\fontsize{11.7}{15.5}\selectfont
We use the James constant to quantify angular cancellation in the Navier--Stokes nonlinearity and establish two classes of Liouville criteria without assuming axisymmetry. Following Gao and Lau \cite{GL}, the James constant of a Banach space $X$ is defined by
\[
 J(X)=\sup_{\|x\|=\|y\|=1}\min\{\|x+y\|,\|x-y\|\}.
\]
Motivated by the duality results in \cite{SST,KST}, we associate normed planes with angular fluctuations and the full velocity field. Let $u$ be a bounded weak solution of the three-dimensional Navier--Stokes equations on $\R^3\times(-\infty,0)$ with viscosity $\nu>0$ satisfying $|u|\le C/r$, where $r$ denotes the distance to a fixed axis. We prove that $u\equiv0$ if, for some integer $N\ge\max\{66,2+2C/\nu\}$, almost every circle with nonzero fluctuation satisfies
\[
 J(X_{u,\pi/N})=J(X_{u,\pi/N}^{*})>2\cos\frac{\pi}{2N}.
\]
In particular, equivariance under a single rotation through $\pi/N$ suffices. In the axisymmetric case, this criterion reduces to the Liouville theorem of \KN{} \cite[Theorem~5.3]{KNSS}. {The threshold is sharp for the angular Fourier estimate. Without any decay assumption, we also prove vanishing if almost every nonzero circular profile $U$ of the full velocity admits a real $N\ge\max\{66,2+7r\|U\|_\infty/(5\nu)\}$ with $J(\widetilde X_{u,\pi/N})\ge\sqrt3$. This proof is independent of the axisymmetric theorem. We also estimate the projected quadratic stress using the Gowers $U^2$ norm and a weighted average of squared James constants. If the energy-normalized mixed box norm is maximal on almost every nonzero circle, then $J(\widetilde X_{u,h})=\sqrt{3-\cos h}$ there for every $h$.}

\end{abstract}

\tableofcontents
\pagenumbering{arabic}

\section{Introduction and main results}\label{sec:intro}

Write $x=(x',z)\in\R^2\times\R$, $r=|x'|$ and $Q_-=\R^3\times(-\infty,0)$. We consider the unforced equations
\begin{equation}\label{eq:NS}
 \partial_t u+\dv(u\otimes u)+\nabla p=\nu\Delta u,\qquad \dv u=0,
\end{equation}
where $\nu>0$. A bounded weak solution on $Q_-$ is a field $u\in L^\infty(Q_-;\R^3)$ satisfying \eqref{eq:NS} in distributions for some distribution $p$. Equivalently, one may test the momentum equation against smooth compactly supported divergence-free fields. Our first criterion uses the scale-invariant bound
\begin{equation}\label{eq:decay}
 |u(x,t)|\le C/r\qquad (r>0)
\end{equation}
almost everywhere, with no smallness restriction on $C$.

For axisymmetric fields, \KN{} proved that \eqref{eq:decay} implies $u=0$ \cite[Theorem~5.3]{KNSS}. Opposite frequencies can force the angular mean. In the first criterion we eliminate the nonzero modes before applying their theorem.

\begingroup
Liu and Zhang \cite{LZ} proved global existence of strong solutions for structured initial data with a sufficiently large angular Fourier mode. They estimated the evolving Fourier coefficients in scale-invariant spaces. Here we impose conditions on angular correlations at negative times and ask when a bounded solution must vanish.

Li, Liu and Zhang \cite{LLZrig} studied finite Fourier expansions in the periodic axial variable on $\R^2\times\T$. Their helical solution has just two axial frequencies. In cylindrical components it has precisely the first angular harmonics, irrespective of the axial frequency. Example~\ref{ex:helical} computes both James constants for this solution.
\par\endgroup

Theorem~\ref{thm:main} tests the fluctuation at a fixed angular step. Theorem~\ref{thm:newfull} tests the full velocity, including its angular mean. Section~\ref{sec:apps} treats a critical Besov bound and local regularity. {Section~\ref{sec:gowers} studies the interaction of angular modes in the quadratic stress. Theorem~\ref{thm:multi-jointtheorem} treats consecutive harmonics using the $U^2$ norm and an average of squared James constants. In Theorem~\ref{thm:multi-mixthm} the mixed box norm detects a dominant frequency class, and the James constant locates it relative to the projected stress. Proposition~\ref{prop:boxrigidity} treats equality in the box norm.}

\subsection{Angular fluctuations and discrete rotations}

Let $R_\theta$ be rotation about the $z$-axis through $\theta$. For almost every $(r,z,t)$ with $r>0$, define the vector of cylindrical components
\begin{equation}\label{eq:frame}
 U(\theta)=R_{-\theta}u(r\cos\theta,r\sin\theta,z,t)
          =(u^r,u^\theta,u^z)(r,\theta,z,t).
\end{equation}
Thus $U$ is independent of $\theta$ precisely when the velocity is axisymmetric on that circle. We use the real Hilbert space $H=L^2(\T;\R^3)$, where $\T=\R/(2\pi\Z)$ carries $d\theta/(2\pi)$. Put
\begin{equation}\label{eq:osc}
 w=U-\int_{\T}U\,\frac{d\theta}{2\pi},\qquad
 e=\|w\|_H^2,\qquad T_h w(\theta)=w(\theta+h).
\end{equation}
We call a circle active if $e>0$. On each active circle define a real normed plane $X_{u,h}=X_{u,h}(r,z,t)$ by
\begin{equation}\label{eq:plane}
 \|(a,b)\|_{u,h}
 =\frac{\max_{\sigma=\pm1}\|aw+\sigma bT_hw\|_H}{\|w\|_H}.
\end{equation}
Taking both signs gives a norm even for dependent vectors. We recall the James constant $J$ in Section~\ref{sec:james}.

\begin{theorem}\label{thm:main}
Let $u$ be a bounded weak solution of \eqref{eq:NS} on $Q_-$ satisfying \eqref{eq:decay}. Suppose there exists an integer $N$ such that
\begin{equation}\label{eq:N}
 N\ge66,\qquad N-2\ge 2C/\nu .
\end{equation}
If for almost every $(r,z,t)$ with $e(r,z,t)>0$ one has
\begin{equation}\label{eq:strict}
 J(X_{u,\pi/N})=J(X_{u,\pi/N}^{*})>2\cos\frac{\pi}{2N},
\end{equation}
then $u=0$ in $Q_-$.
\end{theorem}

\begin{comparison}
{If $u$ is axisymmetric, then $w=0$ almost everywhere. There are no active circles to test, and Theorem~\ref{thm:main} reduces to \cite[Theorem~5.3]{KNSS}. In Section~\ref{sec:proof} we first use \eqref{eq:strict} and the equations to show that $w=0$, and then apply the axisymmetric theorem.}

The dual equality in \eqref{eq:strict} follows from Proposition~\ref{prop:plane}, and the strict margin may vary from circle to circle.
\end{comparison}

\begingroup
\begin{rotationcor}[Liouville theorem under discrete rotational symmetry]\label{cor:discrete}
Let $u$ be a bounded weak solution of \eqref{eq:NS} on $Q_-$ with $\nu>0$ and $|u|\le C/r$. Fix an integer $N$ and an angle $h$ with
\[
 N\ge\max\{66,\,2+2C/\nu\},\qquad h=\pi/N .
\]
If $u(R_hx,t)=R_hu(x,t)$ for almost every $(x,t)\in Q_-$, then $u\equiv0$ in $Q_-$.
\end{rotationcor}

\begin{proof}
Since $R_{-(\theta+h)}R_h=R_{-\theta}$, the rotation law and \eqref{eq:frame} give $T_hU=U$ in $H$ on almost every circle. Subtracting the angular mean yields $T_hw=w$. On each such circle with $e>0$, Proposition~\ref{prop:plane} gives
\[
 \rho=\frac{|\langle w,T_hw\rangle_H|}{\|w\|_H^2}=1,
 \qquad J(X_{u,h})=J(X_{u,h}^*)=2>2\cos\frac h2 .
\]
Circles with $e=0$ require no test. Theorem~\ref{thm:main} now gives the conclusion.
\end{proof}
\endgroup

\begingroup
On a single circle, axisymmetry leaves only the mode $k=0$, whereas $T_hU=U$ for $h=\pi/N$ allows all modes $k\in 2N\Z$. For example, $U(\theta)=(0,0,\cos(2N\theta))$ has period $h$ but is nonconstant. The next example shows what happens to \eqref{eq:strict} when we add a first harmonic.
\par\endgroup

\begin{example}\label{ex:profile}
Fix $N$ as in \eqref{eq:N}, let $h=\pi/N$ and take $\varepsilon\in\R\setminus\{0\}$. Consider the cylindrical velocity profile
\[
 U(\theta)=\bigl(\cos(2N\theta)+\varepsilon\cos\theta\bigr)e_3,
 \qquad e_3=(0,0,1).
\]
If $U(\theta+\alpha)=U(\theta)$ for all $\theta$, comparison of the first Fourier coefficients gives $\varepsilon\e^{\ii\alpha}/2=\varepsilon/2$. Hence $\alpha\in2\pi\Z$. This profile has no nontrivial rotational symmetry about the chosen axis.

The mean of $U$ vanishes, so $w=U$. Translation by $h$ fixes the mode $2N$ and shifts the phase of the first harmonic by $h$. Thus
\[
 T_hw(\theta)=\bigl(\cos(2N\theta)+\varepsilon\cos(\theta+h)\bigr)e_3 .
\]
Orthogonality in $H$ gives
\[
 \|w\|_H^2=\frac{1+\varepsilon^2}{2},
 \qquad
 \langle w,T_hw\rangle_H=\frac{1+\varepsilon^2\cos h}{2}.
\]
The inner product is positive. Writing $X$ for the plane in \eqref{eq:plane} associated with this profile, we obtain from Proposition~\ref{prop:plane}
\[
 \begin{aligned}
 J(X)^2=J(X^*)^2
 &=2+2\frac{|\langle w,T_hw\rangle_H|}{\|w\|_H^2}\\
 &=2+2\frac{1+\varepsilon^2\cos h}{1+\varepsilon^2}\\
 &=4\cos^2\frac h2+\frac{2(1-\cos h)}{1+\varepsilon^2}.
 \end{aligned}
\]
The last term is strictly positive. Consequently,
\[
 J(X)=J(X^*)>2\cos\frac{\pi}{2N}.
\]
Thus \eqref{eq:strict} allows a nonconstant angular profile even in the absence of discrete rotational symmetry. Example~\ref{ex:shears} realizes the same two frequencies in a smooth Navier--Stokes solution on a finite time interval.
\end{example}

\begin{theorem}\label{thm:end}
Under the hypotheses of Theorem~\ref{thm:main} with $>$ in \eqref{eq:strict} replaced by $\ge$, every cylindrical component has angular Fourier support in $\{0,1,-1\}$. If, in addition, any one fixed component among $u^r,u^\theta,u^z$ is independent of $\theta$ throughout $Q_-$, then $u=0$.
\end{theorem}

\begingroup
The helical flow in Example~\ref{ex:helical} attains the angular threshold in Theorem~\ref{thm:end} with all three cylindrical components depending on $\theta$. It is defined for forward times.
\par\endgroup

\subsection{Weighted averages over circles}

Let $\lambda$ be a positive measure on the circle parameters and let the fluctuation $w$ be a strongly $\lambda$-measurable $H$-valued function. For profiles induced by a weak solution, we take $\lambda\ll dr\,dz\,dt$ so that the construction is independent of the representative of $u$. For a prescribed family of profiles, $\lambda$ may be arbitrary. Put $E_\lambda=\int e\dd\lambda$. If $0<E_\lambda<\infty$, define the norm on $Y_{\lambda,h}=\R^2$ by
\begin{equation}\label{eq:Ynorm}
 \|(a,b)\|_{Y_{\lambda,h}}^2
 =\frac{1}{E_\lambda}\int_{\{e>0\}}e\,\|(a,b)\|_{u,h}^2\dd\lambda .
\end{equation}
The normalization makes both coordinate vectors unit vectors. Proposition~\ref{prop:aggregate} relates the James constant of this plane to the individual constants. For $h=\pi/N$, $c=\cos h$ and $\Omega=(0,\infty)\times\R\times(-\infty,0)$, set
\begin{equation}\label{eq:measure}
 d\lambda_\nu=\frac{dr\,dz\,dt}{(1+r+|z|+\sqrt{-\nu t})^4},\qquad
 E=\int_\Omega e\dd\lambda_\nu .
\end{equation}
To relate the James bound to the energy estimates, define
\begin{equation}\label{eq:D}
 D_N=2\int_\Omega(e-|\langle w,T_hw\rangle_H|)\dd\lambda_\nu .
\end{equation}
The integrand vanishes on inactive circles. The integral of the weight in $z,t$ is $2/[3\nu(1+r)]$, so both $E$ and $D_N$ are finite by $|u|\le\min(\|u\|_\infty,C/r)$.

\begin{theorem}\label{thm:weighted}
Let $u$ satisfy the equation, boundedness and decay assumptions of Theorem~\ref{thm:main}, and let \eqref{eq:N} hold. Fix $0\le\eta\le1$. If $E>0$, assume
\begin{equation}\label{eq:globalJ}
 J(Y_{\lambda_\nu,h})=J(Y_{\lambda_\nu,h}^*)\ge\sqrt{4-2\eta(1-c)} .
\end{equation}
Then the cylindrical components of $u$ have angular Fourier support in $\{0,1,-1\}$. If $\eta<1$, then $u=0$. For $\eta=1$ the same conclusion holds if one fixed cylindrical component is independent of the angle.
\end{theorem}

For $E>0$, the identity \eqref{eq:weighted-J} proved below converts \eqref{eq:globalJ} into
\begin{equation}\label{eq:avg}
 D_N\le2\eta(1-c)E .
\end{equation}
When $E=0$, this inequality holds automatically and no plane needs to be defined. At $\eta=1$ the threshold in \eqref{eq:globalJ} is exactly $2\cos(h/2)$. For $\eta<1$ it is strictly larger, but individual circles can still fall below $2\cos(h/2)$.

\subsection{Criteria for the full velocity field}

The fluctuation $w$ discards the angular mean. To test the full velocity, let $\mathcal H=H\oplus_2 H$ with its Hilbert norm and put
\begin{equation}\label{eq:pairfull}
 A_U=\frac{(U,U)}{\sqrt2},\qquad B_{U,h}=\frac{(U,-T_hU)}{\sqrt2}.
\end{equation}
On each circle with $\|U\|_H>0$, define $\widetilde X_{u,h}$ to be $\R^2$ with the norm
\begin{equation}\label{eq:planefull}
 \|(a,b)\|_{\widetilde X_{u,h}}
 =\frac{\max_{\sigma=\pm1}\|a A_U+\sigma b B_{U,h}\|_{\mathcal H}}{\|U\|_H}.
\end{equation}
Both vectors in \eqref{eq:pairfull} have norm $\|U\|_H$. Their inner product is nonnegative and measures the change of $U$ under translation. Proposition~\ref{prop:full} gives the exact formula
\begin{equation}\label{eq:Jfull}
 \begin{aligned}
 J(\widetilde X_{u,h})^2=J(\widetilde X_{u,h}^{*})^2
 &=2+\frac{\|U-T_hU\|_H^2}{2\|U\|_H^2}\\
 &=3-\frac{\langle U,T_hU\rangle_H}{\|U\|_H^2}.
 \end{aligned}
\end{equation}
Write $M(r,z,t)=\|U\|_{L^\infty(\T)}$ for the essential supremum of the speed on the circle. In the next result the angular step may vary from circle to circle. The product $rM/\nu$ is unchanged by the Navier--Stokes scaling $u_\lambda(x,t)=\lambda u(\lambda x,\lambda^2 t)$ on corresponding circles.

\begingroup
For a nonzero profile $v$ write $c_v(h)=\langle v,T_hv\rangle_H/\|v\|_H^2$. In particular, $J(\widetilde X_{u,h})^2=3-c_U(h)$. We use normalized angular measure in all circle norms and put
\[
 E_U=\|U\|_H^2,\qquad B=\|U\|_4^4,\qquad
 \mathcal A=(B/E_U)^{1/2}\quad(E_U>0).
\]
Since $B\le M^2 E_U$, we have $\mathcal A\le M$. On the parameter space $\Omega$ in \eqref{eq:measure}, define
\[
 \dd\lambda=2\pi r\dd r\dd z\dd t,\qquad
 V=(1+r^2+z^2-\nu t)^{-3},\qquad \dd\mu_4=B V\dd\lambda .
\]
The measure $\mu_4$ is finite for bounded $u$. It weights each circle by its fourth moment.

\begin{theorem}\label{thm:newfull}
Let $u$ be a bounded weak solution of \eqref{eq:NS} on $Q_-$ with $\nu>0$. Let $G\subset\{E_U>0\}$ consist of the circles on which some real number $N=N(r,z,t)$ satisfies
\begin{equation}\label{eq:fullscale}
 N\ge66,\qquad N-2\ge\frac{7r\mathcal A}{5\nu}
\end{equation}
and
\begin{equation}\label{eq:fulltest}
 J(\widetilde X_{u,\pi/N})=J(\widetilde X_{u,\pi/N}^{*})\ge\sqrt3 .
\end{equation}
If $\mu_4(G)\ge0.98\,\mu_4(\Omega)$, then $u=0$ in $Q_-$. In particular, the conclusion holds if the test is satisfied on almost every nonzero circle.
\end{theorem}

By \eqref{eq:Jfull}, condition \eqref{eq:fulltest} says precisely that $\langle U,T_hU\rangle_H\le0$ for $h=\pi/N$. The stronger bound $J(\widetilde X_{u,h})\ge2\cos(h/2)$ would require $c_U(h)\le1-2\cos h$, approximately $-0.997735$ at $N=66$. Allowing the angle to vary does not require a variable projection in the equation.
\par\endgroup

\begin{corollary}\label{cor:full}
Let $u$ be a bounded weak solution of \eqref{eq:NS} on $Q_-$ satisfying \eqref{eq:decay}. If there is one integer
\begin{equation}\label{eq:fullfixed}
 N\ge\max\left\{66,\,2+\frac{7C}{5\nu}\right\}
\end{equation}
for which {$J(\widetilde X_{u,\pi/N})\ge\sqrt3$} holds on almost every circle with $\|U\|_H>0$, then $u=0$ in $Q_-$.
\end{corollary}

Theorem~\ref{thm:newfull} assumes no spatial decay. Its proof requires neither a reduction to axisymmetry nor an appeal to \cite[Theorem~5.3]{KNSS}. On a nonzero axisymmetric profile, the fluctuation test is vacuous, while $J(\widetilde X_{u,h})=\sqrt2$ rules out \eqref{eq:fulltest}. The coefficients in \eqref{eq:N} and \eqref{eq:fullfixed} apply to different tests.

\begingroup
\begingroup
A rotation that nearly reverses the velocity changes its quadratic stress only slightly. At a fixed angle this cancellation allows $C/\nu$ to grow quadratically in $N$.
\par\endgroup

\begin{samepage}
\begin{theorem}\label{thm:quadratic}
Let $u$ be a bounded weak solution of \eqref{eq:NS} on $Q_-$ with viscosity $\nu>0$. Suppose that $\lvert u(x,t)\rvert\le C/r$ and that a single integer $N$ satisfies
\begin{equation}\label{eq:quadsize}
 N\ge66,\qquad (N-2)^2\ge\frac{2.7C}{\nu}.
\end{equation}
If for almost every $(r,z,t)$ with $\|U\|_H>0$ one has
\begin{equation}\label{eq:quadtest}
 J(\widetilde X_{u,\pi/N})=J(\widetilde X_{u,\pi/N}^{*})
 \ge \sqrt{4-\frac{\pi^2}{N^2}},
\end{equation}
then $u\equiv0$ in $Q_-$.
\end{theorem}
\end{samepage}

\begingroup
For a fixed $N\ge66$, the threshold $\sqrt{4-h^2}$ is higher than $\sqrt3$ in Corollary~\ref{cor:full}. The admissible upper bound on $C/\nu$ increases from $5(N-2)/7$ to $(N-2)^2/2.7$. The proof also allows the pointwise condition \eqref{eq:quadtest} to be replaced by a weighted average of the squared James deficit, as in \eqref{eq:avgfixed}.
\par\endgroup

\begin{example}\label{ex:adjacent}
Take $N=66$, $h=\pi/66$ and consider the angular profile
\[
 U(\theta)=\bigl(\cos(66\theta)+\cos(67\theta)\bigr)e_3 .
\]
If $T_\alpha U=U$, then $\e^{66\ii\alpha}=\e^{67\ii\alpha}=1$ by uniqueness of Fourier coefficients. Hence $\e^{\ii\alpha}=1$, so there is no nontrivial rotational symmetry. Orthogonality gives $\|U\|_H^2=1$ and
\[
 \langle U,T_hU\rangle_H
 =\tfrac12\bigl(\cos(66h)+\cos(67h)\bigr)
 =-\tfrac12(1+\cos h).
\]
By \eqref{eq:Jfull}, the full velocity plane satisfies
\[
 J(\widetilde X_{u,h})^2
 =3+\frac{1+\cos h}{2}
 >2+2\cos h=4\cos^2(h/2)>4-h^2.
\]
{The excess over the squared threshold in \eqref{eq:quadtest} is $h^2-(1-\cos h)/2>3h^2/4$.}

At $C/\nu=100$, condition \eqref{eq:quadsize} holds since $64^2>270$. Condition \eqref{eq:fullfixed} requires an integer $N'\ge142$. For $h'=\pi/N'$ both $\cos(66h')$ and $\cos(67h')$ are positive, so $J(\widetilde X_{u,h'})^2{<3}$. Thus no choice of $N'$ in Corollary~\ref{cor:full} admits this profile at that value of $C/\nu$. This comparison concerns angular profiles only. It does not assert the existence of a nonzero solution of \eqref{eq:NS}.
\end{example}
\endgroup

\subsection{The sign of the angular correlation}

\begingroup
For a fluctuation, the James constant records the magnitude of $c_w(h)$ but loses its sign. Retaining that sign permits a different threshold when the correlation is negative.

\begin{theorem}\label{thm:signed}
Let $u$ be a bounded weak solution of \eqref{eq:NS} on $Q_-$ satisfying \eqref{eq:decay}. Suppose that on almost every active circle there is a real $N\ge66$ with $N-2\ge2rM/\nu$ such that, for $h=\pi/N$,
\begin{equation}\label{eq:twosign}
 c_w(h)>\cos h\qquad\text{or}\qquad c_w(h)\le-1/2 .
\end{equation}
Then $u=0$ in $Q_-$.
\end{theorem}

On the positive branch the James test is $J(X_{u,h})>2\cos(h/2)$. On the negative branch it is $J(X_{u,h})\ge\sqrt3$. The latter bound alone does not specify the branch. Theorem~\ref{thm:main} follows as a special case since $rM\le C$ and $\cos(\pi/N)>1/2$.

\begin{example}\label{ex:sign}
Two angular profiles distinguish the tests. First take $U=a(\cos33\theta+\cos35\theta)e_3$, with $a\ne0$ and $rM/\nu\le320/7$. At $N=66$,
\[
 c_U(\pi/66)=-\tfrac12\sin(\pi/33)<0 .
\]
Thus \eqref{eq:fulltest} holds even though there are no modes of order at least $60$. For every $N\ge66$, $c_w(h)=c_U(h)=\cos(34h)\cos h$, so \eqref{eq:strict} fails. The coprime frequencies rule out a nontrivial rotational period.

Next take $U=a(1+\cos44\theta+\cos47\theta)e_3$ with $a\ne0$ and $rM/\nu\le32$. At $N=66$ we have $c_w(h)<-1/2$. For every $N\ge66$,
\[
 |c_w(h)|=|\cos(91h/2)\cos(3h/2)|\le\cos(3h/2)<\cos h,\qquad
 c_U(h)=(1+c_w(h))/2>0 .
\]
Only the signed test among \eqref{eq:strict}, \eqref{eq:fulltest} and \eqref{eq:twosign} accepts this profile. Both comparisons concern individual circles.
\end{example}
\par\endgroup

\subsection{Sketch of the proofs}

On each active circle, Proposition~\ref{prop:plane} gives
\[
 J(X_{u,h})>2\cos(h/2)
 \quad\Longleftrightarrow\quad
 |\langle w,T_hw\rangle_H|>c\|w\|_H^2 .
\]
The correlation has Fourier multipliers $\cos(kh)$. In the non-strict comparison, the modes $k=\pm1$ cancel. For $2\le |k|\le N-2$ the absolute multiplier is below $c$, so higher frequencies must supply the deficit.

Let $\mathcal E_j$ be the energy of modes $|k|\ge j$ integrated against $\lambda_\nu$. Lemmas~\ref{lem:spectrum} and~\ref{lem:energy} give
\[
 \mathcal E_2\le\left(1+\frac{1}{1+2c}\right)\mathcal E_{N-1},
 \qquad
 \mathcal E_{N-6}=0 .
\]
Proposition~\ref{prop:sharp} proves sharpness of the threshold for the first estimate. For the second we test the projected equation against the weighted projected velocity. The angular Poincar\'e factor $(N-7)^{-1}$ allows the dissipation to absorb the nonlinear and pressure terms under \eqref{eq:N}.

Thus $\mathcal E_2=0$. A pure first harmonic gives equality, so strictness in Theorem~\ref{thm:main} forces $w=0$. The axisymmetric theorem \cite[Theorem~5.3]{KNSS} gives $u=0$. Integration gives the same comparison for Theorem~\ref{thm:weighted}. At equality we use the equation for the vanishing second harmonic in Theorem~\ref{thm:end}.

\begingroup
In Theorem~\ref{thm:newfull}, a nonpositive correlation forces a lower bound on angular dissipation. A fixed projection and a joint estimate of the pressure and symmetric stress give the opposite bound. The two inequalities are incompatible when the qualifying circles carry at least $98\%$ of the weighted fourth moment. In Theorem~\ref{thm:signed}, a low frequency approximation preserving the mean and the first harmonics isolates the contribution of the higher modes.

For Theorem~\ref{thm:quadratic}, we apply a fixed rotation difference to the equation. The identity in Lemma~\ref{lem:quad} gives one factor of order $1/N$ in the stress, and angular dissipation gives another. 

The cancellation in Section~\ref{sec:gowers} comes from addition of frequencies. A single harmonic of order $n$ contributes only $0,\pm2n$ to the quadratic stress. More generally, if $S$ is disjoint from $S+S$, projecting onto $S$ removes every quadratic interaction between two modes in $S$. Proposition~\ref{prop:multi-leak} bounds the remaining stress by the size of the velocity outside a particular such set, uniformly in its bandwidth.
\par\endgroup

\section{The James constant and duality on normed planes}\label{sec:james}

James \cite{James} introduced uniform nonsquareness in his study of reflexivity. Gao \cite{Gao} quantified this property using the lengths of the diagonals of a parallelogram spanned by two unit vectors. We use the notation $J(X)$ of Gao and Lau \cite[p.~102]{GL} for the supremum of the shorter diagonal.

\begin{definition}\label{def:james}
For a real Banach space $X$ of dimension at least two, with unit sphere $S_X$, the James constant is
\begin{equation}\label{eq:J}
 J(X)=\sup_{x,y\in S_X}\min\{\|x+y\|,\|x-y\|\}.
\end{equation}
The dual constant $J(X^*)$ is given by the same formula on the unit sphere of the continuous dual endowed with its operator norm.
\end{definition}

The triangle inequality gives $J(X)\le2$. In a Hilbert space the parallelogram identity gives $J(X)=\sqrt2$, with equality attained at an orthonormal pair. In $\ell_1^2$ the coordinate vectors give $J=2$. The condition $J(X)<2$ characterizes uniform nonsquareness.

The James constant and related geometric constants have found a variety of applications in functional analysis \cite{CGR,GPSq,GPSd}. For related results on geometric constants and orthogonality, see \cite{LWB}.

\subsection{Duality and Lorentz sequence spaces}

Kato, Maligranda and Takahashi \cite[Proposition~1, Theorem~1 and Example~2]{KMT} proved
\[
 2J(X)-2\le J(X^*)\le 1+\tfrac12 J(X)
\]
and exhibited a real plane with unequal constants. Thus passing to the dual can change the value already in dimension two.

\begingroup
\interlinepenalty=10000
Saito, Sato and Tanaka \cite{SST} proved that $J(X)=J(X^*)$ for real normed planes with absolute symmetric norms. Komuro, Saito and Tanaka \cite{KST} showed that invariance under a quarter turn suffices. In \eqref{eq:plane}, this symmetry concerns the coefficients $(a,b)$ and imposes no symmetry on the velocity field. Each such plane is linearly isometric to a two-dimensional Lorentz sequence space whose weight is determined by the angular correlation of $w$ and $T_hw$. We can therefore use the known James constants of this space and its dual.
\par\endgroup

\begin{proposition}\label{prop:plane}
{For $0\le\rho\le1$, let $X_\rho=(\R^2,p_\rho)$, where}
\begin{equation}\label{eq:p}
 p_\rho(a,b)^2=a^2+b^2+2\rho|ab|.
\end{equation}
Then $p_\rho$ is a norm and
\begin{equation}\label{eq:Jrho}
 J(X_\rho)=J(X_\rho^*)=\sqrt{2+2\rho}.
\end{equation}
For $e>0$, the plane in \eqref{eq:plane} is $X_\rho$ with $\rho=|\langle w,T_hw\rangle_H|/e$. In particular,
\begin{equation}\label{eq:deficit}
 \big(4-J(X_{u,h})^2\big)e
  =\min_{\sigma=\pm1}\|w-\sigma T_hw\|_H^2 .
\end{equation}
\end{proposition}

\begingroup
\begin{proof}
For $0<\rho<1$, put $\omega=(1-\rho)/(1+\rho)$. The norm on $d^{(2)}(\omega,2)$ is
\[
 \|(x,y)\|_{\omega,2}^2
 =\max\{|x|,|y|\}^2+\omega\min\{|x|,|y|\}^2.
\]
Define the invertible linear map
\[
 T_\rho(a,b)=\sqrt{\frac{1+\rho}{2}}\,(a+b,a-b).
\]
Rearranging $|a+b|$ and $|a-b|$ in decreasing order gives $|a|+|b|$ and $\bigl||a|-|b|\bigr|$. Thus
\[
 \|T_\rho(a,b)\|_{\omega,2}^2
 =\frac{1+\rho}{2}(|a|+|b|)^2
  +\frac{1-\rho}{2}(|a|-|b|)^2
 =p_\rho(a,b)^2.
\]
Hence $p_\rho$ is a norm and $T_\rho$ is an isometry onto $d^{(2)}(\omega,2)$. The formulas of Kato and Maligranda \cite{KM01} and Mitani and Saito \cite{MS09} for the space and its dual, respectively, give
\[
 J(X_\rho)=J(X_\rho^*)=\frac{2}{\sqrt{1+\omega}}=\sqrt{2+2\rho}.
\]
The endpoints follow from $X_0=\ell_2^2$ and $X_1=\ell_1^2$. Expanding the squared norms in \eqref{eq:plane} gives the stated value of $\rho$ since $T_h$ is an isometry. Taking the smaller squared distance gives $2e(1-\rho)$, proving \eqref{eq:deficit}.\footnote{For the parallelogram characterization of inner product spaces, see Jordan and von Neumann \cite{JN35}. For the von Neumann--Jordan constant, see Clarkson \cite{Clarkson37}. On the planes considered here, $C_{\mathrm{NJ}}(X_\rho)=1+\rho=J(X_\rho)^2/2$. Indeed, $\|x\|_2^2\le p_\rho(x)^2\le(1+\rho)\|x\|_2^2$ and the Euclidean parallelogram identity give the upper bound $1+\rho$, attained by the two coordinate vectors. Consequently, several of our results admit equivalent formulations in terms of $C_{\mathrm{NJ}}$. We prefer the James constant for its direct geometric interpretation in terms of angular sums and differences of the velocity field.}
\end{proof}
\endgroup

\begingroup
\begin{comparison}
On each active circle, the Lorentz weight satisfies
\[
 \omega(u,h)=\frac{1-\rho}{1+\rho}
 =\frac{4-J(X_{u,h})^2}{J(X_{u,h})^2}
 =\frac{\min\{\|w-T_hw\|_H^2,\|w+T_hw\|_H^2\}}
        {\max\{\|w-T_hw\|_H^2,\|w+T_hw\|_H^2\}}.
\]
For $0<h<\pi$, the inequality $2/\sqrt{1+\omega(u,h)}>2\cos(h/2)$ is equivalent to $\omega(u,h)<\tan^2(h/2)$. Taking $h=\pi/N$ with $N\ge2$ gives the following reformulation of \eqref{eq:strict}.
\[
 J(X_{u,\pi/N})=J(X_{u,\pi/N}^*)>2\cos\frac{\pi}{2N}
 \quad\Longleftrightarrow\quad
 \omega\left(u,\frac{\pi}{N}\right)<\tan^2\frac{\pi}{2N}.
\]
\end{comparison}
\endgroup

The identity \eqref{eq:deficit} explains why large values of $J$ occur here. The translate can be close to $w$ or to $-w$. An exact sign change gives $J=2$ just as an exact repetition does. For $h=\pi/N$ and $c=\cos h$ the lower bound \eqref{eq:strict} is equivalent to
\begin{equation}\label{eq:corr}
 |\langle w,T_hw\rangle_H|>c e,
\end{equation}
because $4\cos^2(h/2)=2+2c$. A pure first harmonic attains equality. For comparison, the stronger bound $J(X_{u,h})\ge\sqrt{3+c}$ would require $\rho\ge(1+c)/2$. The profile in Example~\ref{ex:profile} violates this stronger bound whenever $|\varepsilon|>1$.

\subsection{Normed planes for weighted averages and the full velocity}

We next realize the plane in \eqref{eq:Ynorm} as a subspace of a space of pairs of functions. This gives a formula for its James constant whenever $0<E_\lambda<\infty$.

\begin{proposition}\label{prop:aggregate}
The map
\begin{equation}\label{eq:map}
 (a,b)\longmapsto E_\lambda^{-1/2}
       (aw+bT_hw,aw-bT_hw)
 \quad\text{in }L^2(\lambda;H\oplus_\infty H)
\end{equation}
is a linear isometry from $Y_{\lambda,h}$ onto its image. Moreover,
\begin{equation}\label{eq:aggregate}
 J(Y_{\lambda,h})^2=J(Y_{\lambda,h}^*)^2
  =\frac{1}{E_\lambda}\int_{\{e>0\}} eJ(X_{u,h})^2\dd\lambda .
\end{equation}
\end{proposition}

\begin{proof}
The norm of a pair in $H\oplus_\infty H$ is the larger of its two $H$-norms. By \eqref{eq:plane}, the squared norm of the image in \eqref{eq:map} is therefore the right-hand side of \eqref{eq:Ynorm}. Expanding the two squares yields $a^2+b^2+2\bar\rho |ab|$, where $\bar\rho=E_\lambda^{-1}\int|\langle w,T_hw\rangle_H|\dd\lambda$. This expression is at least $a^2+b^2$, so the map is injective. Applying \eqref{eq:Jrho} to $Y_{\lambda,h}$ and to the individual planes proves \eqref{eq:aggregate}.
\end{proof}

The order in \eqref{eq:map} matters. Taking the maximum after integrating would replace the integral of the absolute value by the absolute value of an integral. Theorem~\ref{thm:main} uses only the individual planes $X_{u,h}$.

For $E>0$, Proposition~\ref{prop:aggregate} and \eqref{eq:deficit} give the identity
\begin{equation}\label{eq:weighted-J}
 D_N=\big(4-J(Y_{\lambda_\nu,h})^2\big)E .
\end{equation}
Consequently \eqref{eq:avg} holds for some $\eta<1$ precisely when $J(Y_{\lambda_\nu,h})>2\cos(h/2)$. Here $J(Y_{\lambda_\nu,h})$ is the classical James constant of a single plane. Formula \eqref{eq:aggregate} computes it from the squared constants on the active circles.

For the full velocity, the choice of sign in the second component of $B_{U,h}$ makes the correlation enter the formula with a fixed sign.

\begin{proposition}\label{prop:full}
If $\|U\|_H>0$, the norm in \eqref{eq:planefull} is $p_\rho$ from \eqref{eq:p} with
\[
 \rho=\frac{\|U-T_hU\|_H^2}{4\|U\|_H^2}.
\]
In particular, \eqref{eq:Jfull} holds. For $h=\pi/N$ with $N\ge2$, {the inequality $J(\widetilde X_{u,h})\ge2\cos(h/2)$} is equivalent to
\begin{equation}\label{eq:antishift}
 \|U+T_hU\|_H^2\le4(1-\cos h)\|U\|_H^2.
\end{equation}
\end{proposition}

\begin{proof}
The translation $T_h$ is an isometry. Hence
\[
 \langle A_U,B_{U,h}\rangle_{\mathcal H}
 =\tfrac12\bigl(\|U\|_H^2-\langle U,T_hU\rangle_H\bigr)
 =\tfrac14\|U-T_hU\|_H^2.
\]
Expanding the two squared norms in \eqref{eq:planefull} gives $p_\rho^2$ with the stated $\rho\in[0,1]$. Proposition~\ref{prop:plane} proves \eqref{eq:Jfull}. The parallelogram identity yields
\[
 4-J(\widetilde X_{u,h})^2
 =\frac{\|U+T_hU\|_H^2}{2\|U\|_H^2}.
\]
Since $4\cos^2(h/2)=2+2\cos h$, this proves the equivalence.
\end{proof}

For instance, the profiles $\cos(N\theta)e_3$ and $\cos(2N\theta)e_3$ both give $J(X_{u,\pi/N})=2$. Their translates are respectively the negative of the profile and the profile itself. The associated full velocity planes have James constants $2$ and $\sqrt2$, respectively. The distinction explains why the two criteria have different equality cases.

\begingroup
The Lorentz weight also identifies the role of $\sqrt3$. For $\rho\in[0,1]$ put $\omega=(1-\rho)/(1+\rho)$. Proposition~\ref{prop:plane} gives
\[
 J(X_\rho)\ge\sqrt3\quad\Longleftrightarrow\quad
 \omega\le\tfrac13\quad\Longleftrightarrow\quad\rho\ge\tfrac12 .
\]
For the full velocity $\rho=(1-c_U(h))/2$, whereas for the fluctuation $\rho=|c_w(h)|$. This explains why the same numerical bound detects a nonpositive correlation in \eqref{eq:fulltest} but needs a sign condition in \eqref{eq:twosign}.
\par\endgroup

\section{Technical lemmas}\label{sec:lemmas}

The inner product in \eqref{eq:corr} is a weighted sum of angular Fourier energies. We first use this identity to bound the intermediate modes by the high frequencies. We then use the Navier--Stokes equations to eliminate the latter. Through Lemma~\ref{lem:energy}, we take $N$ as in \eqref{eq:N}. {Lemma~\ref{lem:symstress} estimates a projected equation with symmetric stress. Lemma~\ref{lem:angcost} relates this estimate to the sign of a correlation. The last two lemmas concern a fixed rotation.}

\subsection{Angular Fourier estimates and sharpness}

To see how the angular shift acts on each mode, write $\widehat U_k=\int_{\T}U(\theta)\e^{-\ii k\theta}\,d\theta/(2\pi)$ and $a_k=|\widehat U_k|^2$. Since $U$ is real, Parseval's identity gives
\begin{equation}\label{eq:parseval}
 e=\sum_{k\ne0}a_k,\qquad
 \langle w,T_hw\rangle_H=\sum_{k\ne0}\cos(kh)a_k .
\end{equation}
The factor $\cos(kh)$ equals $c$ when $|k|=1$. The first harmonics therefore drop out of the following estimate. We state it for a general measure so that it also applies on finite time intervals.

\begin{lemma}\label{lem:spectrum}
Let $w\in L^2(\lambda;H)$ be a family of mean-zero profiles. Suppose \eqref{eq:avg} holds with $\lambda$ in place of $\lambda_\nu$ in both $D_N$ and $E$. For $2\le |k|\le N-2$ put $l_k=\min(|k|,N-|k|)$ and $q_k=(c-|\cos(kh)|)/(1-c)$. Then
\begin{equation}\label{eq:q}
 \int\sum_{2\le |k|\le N-2}q_k a_k\dd\lambda
 \le\int\sum_{|k|\ge N-1}a_k\dd\lambda .
\end{equation}
Moreover $q_k\ge l_k^2/2$ and
\begin{equation}\label{eq:tail}
 \int\sum_{|k|\ge2}a_k\dd\lambda
 \le\left(1+\frac{1}{1+2c}\right)
       \int\sum_{|k|\ge N-1}a_k\dd\lambda .
\end{equation}
\end{lemma}

\begin{proof}
By \eqref{eq:avg} the integral of $|\langle w,T_hw\rangle_H|-ce$ is nonnegative. Apply the triangle inequality to \eqref{eq:parseval}. The terms $|k|=1$ cancel, and each coefficient in the tail is at most $1-c$. This proves \eqref{eq:q}. On the indicated band,
\[
 q_k=\frac{\sin^2(l_kh/2)}{\sin^2(h/2)}-1
 \ge\frac{8}{\pi^2}l_k^2-1\ge l_k^2/2,
\]
using $\sin x\ge2\sqrt2 x/\pi$ on $[0,\pi/4]$ and $l_k\ge2$. The minimum is $(c-\cos(2h))/(1-c)=1+2c$, giving \eqref{eq:tail}.
\end{proof}

For $w\in H$ with $w\ne0$ and $\widehat w_0=0$, write $J_h(w)$ for the James constant of the plane in \eqref{eq:plane}. We can now identify the exact threshold in Lemma~\ref{lem:spectrum}.

\begin{proposition}\label{prop:sharp}
Fix $h=\pi/N$ and put $\tau_N=2\cos(h/2)$. For $b\in\R$, the implication
\[
 J_h(w)\ge b
 \quad\Longrightarrow\quad
 \sum_{|k|\ge2}|\widehat w_k|^2
 \le K\sum_{|k|\ge N-1}|\widehat w_k|^2
\]
holds for all such $w$ with a finite constant $K$ independent of $w$ if and only if $b\ge\tau_N$. The same criterion holds with $J_h(w)>b$.
\end{proposition}

\begin{proof}
For $b\ge\tau_N$, the implication follows from Lemma~\ref{lem:spectrum} applied to a single circle with unit mass. Indeed, $J_h(w)\ge\tau_N$ gives $|\langle w,T_hw\rangle_H|\ge c\|w\|_H^2$ by Proposition~\ref{prop:plane}.

Now fix $b<\tau_N$ and take $w_\varepsilon(\theta)=(\cos\theta+\varepsilon\cos 2\theta)e_3$. Orthogonality of the two harmonics and positivity of $\cos(2h)$ give
\[
 J_h(w_\varepsilon)^2
 =2+2\frac{c+\varepsilon^2\cos(2h)}{1+\varepsilon^2}
 =\tau_N^2-\frac{2\varepsilon^2(c-\cos(2h))}{1+\varepsilon^2}.
\]
Since $c>\cos(2h)$, every sufficiently small nonzero $\varepsilon$ gives $b<J_h(w_\varepsilon)<\tau_N$. The left-hand sum is $\varepsilon^2/2$, whereas the right-hand sum is zero. Hence no finite $K$ works for this $b$.
\end{proof}

The example concerns angular profiles. Whether the non-strict James bound alone suffices in Theorem~\ref{thm:main} depends on which profiles can occur in a solution on $Q_-$. Section~\ref{sec:proof} identifies the remaining case.

\subsection{Weighted energy estimates under spatial decay}

We return to the velocity field. By \eqref{eq:tail}, it remains to eliminate the modes with $|k|\ge N-1$. To estimate these modes directly from the equation, we first normalize the viscosity. The change $v(x,s)=\nu^{-1}u(x,s/\nu)$ reduces the viscosity to one, replaces $C$ by $A=C/\nu$, and multiplies the two integrals in \eqref{eq:avg} by the same factor. We retain $u,t$ for the new variables.

The energy estimate below requires interior regularity. We first show that $u$ has a mild representative at interior times on any bounded time slab where it is bounded and tends uniformly to zero as $r\to\infty$. Indeed, by \cite[Lemma~3.1]{KNSS}, $u=v_0+w_0+b_0(t)$, where $v_0$ is the zero-initial Stokes response to $-\dv(u\otimes u)$ and $w_0$ is bounded and caloric. The kernel for this response satisfies
\begin{equation}\label{eq:oseen}
 |K(x,s)|\le C_0(|x|+\sqrt s)^{-4},\qquad
 \|K(\cdot,s)\|_1\le C_1 s^{-1/2},\qquad s>0,
\end{equation}
by \cite[Eq.~(3.7)]{KNSS}. Splitting the convolution into bounded and unbounded spatial displacements shows that $v_0$ also tends to zero as $r\to\infty$. At almost every time $w_0$ therefore tends to $-b_0(t)$ uniformly in $z$. Heat evolution preserves this limit between any two such times. Thus $b_0$ is constant almost everywhere and can be absorbed into $w_0$. Restarting the integral formula at interior times proves the assertion. We use the smoothness and the interior derivative bounds of \cite[Section~4]{KNSS} on shorter time slabs.

To project the equation onto high angular frequencies, we must rotate both the spatial argument and the components of each field. For a tensor field of rank $j$ we therefore use the action $f(x)\mapsto(R_{-\alpha})^{\otimes j} f(R_\alpha x)$. The projection $P_{\ge M}$ retains the frequencies $|k|\ge M$ of this action. Thus it acts in the rotating frame on each tensor index. It is the identity minus a finite sum of rotation averages and takes smooth compactly supported functions to functions of the same class, also across the axis. Gradient, divergence and Laplacian commute with the projections in their respective ranks. Each projection is orthogonal for rotation-invariant weights.

Set
\begin{equation}\label{eq:cutoffs}
 M=N-6,\qquad m=M-1=N-7\ge59,\qquad g=P_{\ge M}u.
\end{equation}
The time derivative of $\sqrt{-t}$ is singular at zero. For the energy estimate we use the comparable weight
\begin{equation}\label{eq:V}
 S=\sqrt{-t+r^2/32^2},\quad L=1+r+|z|+S,\quad
 V=rL^{-4},\quad W=V^{-1}.
\end{equation}
Write $\|\cdot\|_V$ for the norm in $L^2(Q_-,V\dx)$, using Euclidean tensor norms, and similarly for $W$. With $d\mu=d\theta\,d\lambda_1$, one has
\begin{equation}\label{eq:bounds}
 \begin{aligned}
 r|\nabla\log V|&\le5,\qquad r^2\partial_t\log V\le64,\\
 V\dx/r^2&\le d\mu\le(33/32)^4 V\dx/r^2 .
 \end{aligned}
\end{equation}
Indeed $0\le rL_r/L\le1$, so $r\partial_r\log V$ lies in $[-3,1]$ and $r|\partial_z\log V|\le4$. Also $\partial_t\log V=2/(SL)$ and $0\le S-\sqrt{-t}\le r/32$. The use of $d\theta$ in $\mu$ introduces the same factor $2\pi$ on both sides of every comparison of circle energies.

Each Cartesian component of $g$ has frequencies of modulus at least $m$, since changing the vector frame shifts frequencies by at most one. Consequently
\begin{equation}\label{eq:poincare}
 mZ\le X,\qquad Z=\|g/r\|_V,\quad X=\|\nabla g\|_V .
\end{equation}
Here $Z<\infty$ by \eqref{eq:bounds} and the argument after \eqref{eq:D}. The finiteness of $X$ will follow from a cutoff estimate.

We now isolate the transport term in the projected nonlinearity. In the energy estimate, incompressibility will move the derivative in this term onto the weight. The remaining terms can be controlled using \eqref{eq:q}.

\begin{lemma}\label{lem:nonlinear}
Assume \eqref{eq:q} with $\lambda=\lambda_1$. Then there is a splitting
\begin{equation}\label{eq:F}
 F=P_{\ge M}(u\otimes u)=P_{\ge M}(g\otimes u+G)
\end{equation}
such that $\|G\|_V\le1.285AZ$ and $\|F\|_V\le2.285AZ$.
\end{lemma}

\begin{proof}
Apply the multiplier
\[
 \beta_k=(1-|k|/30)_++\frac1{30}\mathbf{1}_{\{|k|=1\}}
\]
to $U$ and return to Cartesian coordinates to obtain $b$. The first summand is convolution with a nonnegative Fej\'er kernel of mass one. The correction has kernel $2\cos\theta/30$. Thus
\[
 |b|\le(1+4/(30\pi))A/r\le1.043 A/r .
\]
The correction ensures $\beta_0=\beta_{\pm1}=1$. Also $P_{\ge M}(b\otimes b)=0$, since the tensor has angular degree at most $58$ and $M\ge60$.

Write $B=u-b=g+d$. On $2\le |k|<M$ the multiplier defining $d$ is $\min(|k|/30,1)$, and it is zero elsewhere. On this band it is at most $l_k/7$, since $N-|k|\ge7$ when $|k|>N/2$. Hence \eqref{eq:q} and $q_k\ge l_k^2/2$ yield
\[
 \|d\|_{L^2(\mu)}^2\le\frac{2}{49}
     \|P_{\ge N-1}u\|_{L^2(\mu)}^2
 \le\frac{2}{49}\|g\|_{L^2(\mu)}^2 .
\]
Using \eqref{eq:bounds} and orthogonality of $d$ and $g$ on every circle gives
\begin{equation}\label{eq:split}
 \|d/r\|_V\le (33/32)^2\frac{\sqrt2}{7}Z\le0.216Z,
 \qquad \|B/r\|_V\le1.024Z.
\end{equation}
Since $u\otimes u-b\otimes b=B\otimes u+b\otimes B$, take $G=d\otimes u+b\otimes B$. The two bounds follow from $0.216+1.043\cdot1.024<1.285$ and $\|g\otimes u\|_V\le AZ$.
\end{proof}

We next estimate the pressure generated by $F$. The weight $V$ depends on space, so the pressure contributes to the energy identity even though $g$ is divergence free. We obtain the required bound by testing against functions in the same range of angular frequencies as $g$.

\begin{lemma}\label{lem:pressure}
There is a scalar $p_g$ such that, in distributions,
\begin{equation}\label{eq:stokes}
 \partial_tg-\Delta g+\dv F+\nabla p_g=0,\qquad
 \|p_g\|_V\le\frac{m}{m-5}\|F\|_V .
\end{equation}
\end{lemma}

\begin{proof}
For a real $\phi\in C_c^\infty(Q_-)$ with $P_{\ge M}\phi=\phi$, put $X_0=\|D^2\phi\|_W$ and $Y_0=\|\Delta\phi\|_W$. Here and below all Hessians are spatial. Two integrations by parts give
\begin{equation}\label{eq:hess}
 X_0^2-Y_0^2
 =\int_{Q_-}\nabla W\cdot
   (\nabla\phi\,\Delta\phi-D^2\phi\,\nabla\phi)\dx .
\end{equation}
To justify this at the axis, the Taylor polynomial of $\phi$ in $x'$ through degree $M-1$ vanishes, because its angular frequencies have modulus below $M$. Thus $\nabla\phi=O(r^{M-1})$ and $D^2\phi=O(r^{M-2})$. The boundary terms at $r=\epsilon$ tend to zero. At $z=0$ only first weak derivatives of the continuous weight are used.

The Cartesian derivatives of $\phi$ have frequencies of modulus at least $m$, so $m\|\nabla\phi/r\|_W\le X_0$. By \eqref{eq:bounds} and \eqref{eq:hess},
\[
 X_0^2-Y_0^2\le(5/m)X_0(X_0+Y_0),\qquad
 X_0\le\frac{m}{m-5}Y_0 .
\]
The functional $\Delta\phi\mapsto-\int F:D^2\phi\dx$ extends continuously to the closure of these Laplacians in $L^2(W)$. Multiply its Riesz representative by $W$ to obtain $p_g$. This proves the norm bound and
\[
 -\Delta p_g=\dv\dv F .
\]
The distributional identity holds for all tests since both sides have only the projected modes. In particular, $p_g$ is locally integrable because $W$ is.

We check that this choice of pressure solves the projected equation. Pair its left side in \eqref{eq:stokes} with any smooth time test supported in a compact interval $I\subset(-\infty,0)$. The resulting vector distribution is curl free by \eqref{eq:NS} and divergence free by the pressure identity. It is therefore harmonic in space. Convolution with a radial smooth unit-mass bump of radius $R$ leaves it unchanged. At any fixed centre $x$, the time derivative term after convolution is $O(R^{-1})$, since $|g|\le C_M A/r$ and the integral of $1/r$ over $B_R(x)$ is $O(R^2)$. Boundedness of $g,F$ gives convergence to zero for the other terms except the pressure. Its contribution is bounded by a constant times
\[
 R^{-4}\|p_g\|_V
  \left(\int_{I\times B_R(x)}W(y,t)\,dy\,dt\right)^{1/2}
 = O(R^{-1}),
\]
as the integral is $O(R^6)$. Letting $R$ tend to infinity proves \eqref{eq:stokes}.
\end{proof}

Lemmas~\ref{lem:nonlinear} and~\ref{lem:pressure} bound both the nonlinear remainder and the pressure in terms of $Z$. The factor $1/m$ in $Z\le X/m$ then allows us to absorb their contributions into the dissipation.

\begin{lemma}\label{lem:energy}
Under \eqref{eq:N} and \eqref{eq:q} with $\lambda=\lambda_1$, one has $g=0$.
\end{lemma}

\begin{proof}
We first justify the global energy test. On $[-S_0,b_1]$ with $-S_0<b_1<0$, test \eqref{eq:stokes} by $\zeta_R^2 Vg$, where $\zeta_R$ is a radial cutoff equal to one on $B_R$, supported in $B_{2R}$ and satisfying $|\nabla\zeta_R|\le C_2/R$. On its transition region this is at most $2C_2/r$. The test is locally Lipschitz on the slab. Spatial smoothing gives uniformly bounded first derivatives on its support and convergence almost everywhere. The smoothness of $g,F$ and local integrability of $p_g$ justify passage to the limit, with time endpoints obtained by approximating the time indicator.

At the initial end, angular contraction and \eqref{eq:V} give
\[
 \int_{\R^3}|g(x,-S_0)|^2V(x,-S_0)\,dx
 \le 2\pi A^2\int_0^\infty\!\int_{\R}
       \frac{dz\,dr}{(1+r+|z|+\sqrt{S_0})^4}
 =\frac{2\pi A^2}{3(1+\sqrt{S_0})^2}.
\]
Write $X_R$ for $\|\zeta_R\nabla g\|_V$ restricted to this slab. Estimating $F$ as a whole and dropping the nonnegative terminal energy gives, by \eqref{eq:bounds},
\[
 X_R^2\lesssim\frac{A^2}{(1+\sqrt{S_0})^2}
 + Z^2+ZX_R+\|F\|_V(X_R+Z)+\|p_g\|_V Z .
\]
The implicit constant is independent of $S_0,b_1,R$. Exhaustion gives $X<\infty$. Terms involving $\nabla\zeta_R$ now tend to zero by Cauchy--Schwarz on the tails of the finite integrals.

For the precise estimate, the projection in \eqref{eq:F} drops out against $\nabla(Vg)$ by rotation invariance. With $(a\otimes b)_{ij}=a_i b_j$ and $(\nabla g)_{ij}=\partial_jg_i$, incompressibility gives
\[
 \int_{Q_-}(g\otimes u):\nabla(Vg)\dx
       =\tfrac12\int_{Q_-}(u\cdot\nabla V)|g|^2\dx .
\]
This identity follows first with the cutoff included in the weight. In the limit the absolute value is at most $(5/2)AZ^2$. The pressure pairs only with $g\cdot\nabla V$. Using \eqref{eq:bounds} and sending $S_0\to\infty$, $b_1\uparrow0$ yields
\begin{equation}\label{eq:energy}
 X^2\le32Z^2+5ZX+\tfrac52 AZ^2+
       \|G\|_V(X+5Z)+5\|p_g\|_V Z .
\end{equation}
If $X>0$, substitute \eqref{eq:poincare} and Lemmas~\ref{lem:nonlinear} and~\ref{lem:pressure} into \eqref{eq:energy}. Division by $X^2$ gives
\begin{equation}\label{eq:absorb}
 m\le A\frac{1.285(1+5/m)+2.285\cdot5/(m-5)+5/(2m)}
                   {1-5/m-32/m^2}.
\end{equation}
For $m\ge59$ the denominator is positive and increasing, while the numerator and $1+5/m$ are decreasing. At $m=59$ the fraction times $64/59$ is less than $2$. Hence $N-2=m+5<2A$, contrary to \eqref{eq:N}. Thus $X=0$, and \eqref{eq:poincare} gives $g=0$.
\end{proof}

\subsection{Pressure and symmetric stress}\label{sec:stress}

\begingroup
We restore $\nu>0$ and use $M=\|U\|_\infty$ for the speed on a circle. In the rest of this section, $V$ denotes the integrable weight used in Theorem~\ref{thm:newfull}. The angular norm $\|\cdot\|_H$ of a tensor uses the Frobenius norm on its entries.

We combine the pressure and the symmetric part of the weighted velocity gradient before applying Cauchy--Schwarz. For a tensor of rank $j$, write the rotation action introduced above as
\[
 \mathcal T_\alpha f(x,t)=(R_{-\alpha})^{\otimes j}f(R_\alpha x,t).
\]
Thus $\mathcal T_\alpha$ translates all components in the rotating frame.
The projection $P_{\ge m+1}$ retains the modes $|k|\ge m+1$ of this
action. It is orthogonal in every rotation-invariant $L^2$ weight.
More generally, integrating $\mathcal T_\alpha$ against a fixed finite
signed measure on $\T$ gives a bounded operator on $L^\infty$ and acts
on distributions by duality. Indeed, the rotated test functions have a
common compact support bound and uniform derivative bounds. By covariance
under rotations the operator commutes with $\partial_t,\Delta,\nabla$
and $\dv$, using the appropriate tensor rank on each side. This covers
$P_{\ge m+1}$, a point mass minus a trigonometric polynomial density,
as well as periodic Fourier multipliers on $\Z$ and multipliers with
square-summable symbols. The former are finite sums of translations
by discrete Fourier inversion, and the latter have $L^2(\T)$ kernels.

\begin{lemma}\label{lem:symstress}
Let $m\ge20$ be an integer and $P=P_{\ge m+1}$. Suppose $g=Pg$ and
$F=PF$ are bounded on $Q_-$, $F$ is a symmetric matrix field and, for
some distribution $p'$,
\[
 \partial_tg-\nu\Delta g+\dv F+\nabla p'=0,\qquad \dv g=0 .
\]
Put $S=1+|x|^2-\nu t$, $V=S^{-3}$, $W=V^{-1}$, and write
$\|f\|_V^2=\int_{Q_-}V|f|^2\dx$, with the analogous convention for $W$.
Define
\[
 \alpha_m=(1-36/m^2)^{-1/2},\qquad
 c_m=\sqrt{\frac23}\,
 \frac{\sqrt{1/2+(36\alpha_m^2+72\alpha_m/m)/m^2}}{1-33/(2m^2)} .
\]
Then $X=\|\nabla g\|_V$ is finite and, with $Z=\|g/r\|_V$,
\begin{equation}\label{eq:symstress}
 mZ\le X,\qquad \nu X\le\sqrt{3/2}\,c_m\|F\|_V .
\end{equation}
In particular $c_{20}<0.665$, $c_{25}<0.631$ and $c_{59}<0.587$.
\end{lemma}

\begin{proof}
All integrals in this proof are over $Q_-$ with measure $dx\,dt$ unless
otherwise indicated. We have $V\in L^1(Q_-)$ since its spatial integral
is a constant multiple of $(1-\nu t)^{-3/2}$. For
$\phi=P\phi\in C_c^\infty(Q_-)$ each Cartesian derivative has angular
frequencies of modulus at least $m$. Hence
$m\|\nabla\phi/r\|_W\le\|D^2\phi\|_W$. Two integrations by parts yield
\[
 \|D^2\phi\|_W^2-\|\Delta\phi\|_W^2
 =\int\big((\Delta W\,I-D^2W)\nabla\phi\big)\cdot\nabla\phi
 \le36\|\nabla\phi/r\|_W^2 ,
\]
because $\Delta W\,I-D^2W=12S^2I+24S(|x|^2I-x\otimes x)\le36Wr^{-2}I$.
Let $\mathcal D_m$ be the closure of these Laplacians in $L^2(W)$.
The map $K(\Delta\phi)=D^2\phi$ extends to $\mathcal D_m$ with norm at
most $\alpha_m$. Riesz representation gives a scalar $q$ with
$Vq\in\mathcal D_m$ such that
\begin{equation}\label{eq:symrepr}
 \int q y=-\int F:Ky\quad(y\in\mathcal D_m),\qquad
 \|q\|_V\le\alpha_m\|F\|_V .
\end{equation}
In particular $q=Pq$. Projecting arbitrary test functions gives
$-\Delta q=\dv\dv F$.

To recover the momentum equation, pair
$\partial_tg-\nu\Delta g+\dv F+\nabla q$ with a smooth time test
function supported in a compact interval $I\subset(-\infty,0)$.
The resulting spatial distribution $L$ has zero curl by the equation
with $p'$ and zero divergence by the equation for $q$. It is harmonic.
At a fixed point, compute $\nabla L$ by convolving $L$ with the
gradient of a smooth radial averaging kernel of radius $R$.
The first three terms contribute respectively $O(R^{-1})$, $O(R^{-3})$
and $O(R^{-2})$ by boundedness. The pressure term is bounded by
\[
 C R^{-5}\|q\|_V
 \left(\int_I\int_{B_R(x)} W(y,t)\dd y\dd t\right)^{1/2}
 =O(R^{-1/2}).
\]
Thus $\nabla L=0$ by the mean value property. A constant vector has
rotating frequencies in $\{0,\pm1\}$, whereas $PL=L$. This proves $L=0$.

For a smooth compactly supported scalar $\Phi$ the resulting equation
gives
\[
 \nu\int\Phi|\nabla g|^2
 =\tfrac12\int |g|^2(\partial_t+\nu\Delta)\Phi
 +\int F:\nabla(\Phi g)+\int q\,g\cdot\nabla\Phi .
\]
Indeed, mollify in space and time on a neighbourhood of the support.
Testing first with the mollified velocity times a squared cutoff and
using Young's inequality bounds its gradient locally in $L^2$ in terms
of the local $L^2$ norms of $g,F,q$ on a larger cylinder. Hence
$\nabla g\in L^2_{\rm loc}$, and the mollified gradients converge
strongly on compact subsets, giving the identity.

Take $\Phi=\eta_T\zeta_R^2V$ with smooth cutoffs between zero and one.
The spatial cutoff equals one on $B_R$, vanishes outside $B_{2R}$ and
satisfies $|D^j\zeta_R|\le C_jR^{-j}$ for $j=1,2$. The time cutoff
equals one on $[-T,-1/T]$, is supported in $(-2T,-1/(2T))$ and has
$(\eta_T')_+\le C/T$ for $T\ge2$. Since the first derivatives and
spatial Hessian of $V$ are bounded by multiples of $V$, for $R\ge1$
we obtain
\[
 \nu\int\Phi|\nabla g|^2
 \le C_\nu(\|g\|_V^2+\|F\|_V^2+\|q\|_V^2)
 +\|F\|_V\left(\int\Phi|\nabla g|^2\right)^{1/2}.
\]
Fatou's lemma gives $X<\infty$. Passing to Cartesian components shifts
the frequencies of $g$ by at most one, so angular Poincar\'e gives
$mZ\le X$. Discard the nonpositive part of the time cutoff term. The
remaining cutoff errors vanish as $R,T\to\infty$ by integrability.
Using $(\partial_t+\nu\Delta)V=\nu V(-15/S+48|x|^2/S^2)\le33\nu V/r^2$
we find
\begin{equation}\label{eq:symenergy}
 \nu(X^2-33Z^2/2)\le\int F:\nabla(Vg)+\int q\,\dv(Vg).
\end{equation}

Put $b=\nabla\log V=-6x/S$, $A_{ij}=V^{-1}\partial_j(Vg_i)$,
$D=(A+A^{\top})/2$ and $T=\|g\cdot b\|_V$. Integration by parts
and $\dv g=0$ give, summing over repeated indices,
\[
 \|A\|_V^2=X^2-\int V|g|^2\dv b,\qquad
 \int V A_{ij}A_{ji}=-\int Vg_i g_j\partial_j b_i .
\]
These identities follow first by spatial mollification and cutoff, then
by convergence in $L^2(V)$ of the fields and their gradients, since
$b,\nabla b$ are bounded. Therefore
\[
 \|D\|_V^2
 =\tfrac12X^2+\int V\left(\frac{12}{S}-\frac{6|x|^2}{S^2}\right)|g|^2
 -\frac{T^2}{6}
 \le\tfrac12 X^2+6Z^2-\frac{T^2}{6},
\]
where $2s-s^2\le1$ at $s=|x|^2/S$.

Let $y$ be the orthogonal projection of $\dv(Vg)$ onto $\mathcal D_m$ in
$L^2(W)$. Then $Y=\|y\|_W\le T\le6Z$. Since $Vq\in\mathcal D_m$ and $F$
is symmetric, \eqref{eq:symrepr} rewrites the right side of
\eqref{eq:symenergy} as $\int VF:(D-WKy)$. For the test functions used
to define $K$, incompressibility gives
\[
 \int D:D^2\phi
 =\int g_i b_j\partial_{ij}\phi
 =-\int g_i(\partial_i b_j)\partial_j\phi .
\]
Since $\|\nabla b\|_{\rm op}\le6/r^2$ and
$\|\nabla\phi/r\|_W\le(\alpha_m/m)\|\Delta\phi\|_W$, density yields
$|\int D:Ky|\le(6\alpha_m/m)ZY$. Consequently
\[
 \begin{aligned}
 \|D-WKy\|_V^2
 &\le\tfrac12 X^2+6Z^2+(\alpha_m^2-1/6)Y^2
       +(12\alpha_m/m)ZY\\
 &\le\tfrac12 X^2+(36\alpha_m^2+72\alpha_m/m)Z^2 .
 \end{aligned}
\]
Apply Cauchy--Schwarz in \eqref{eq:symenergy} and use $mZ\le X$ to
obtain \eqref{eq:symstress}. The three numerical bounds follow by
substitution.
\end{proof}

\subsection{Angular dissipation and rotation differences}

The next estimate converts a bound on a correlation into a lower bound on angular dissipation. Its cutoff is fixed even when the angle varies from circle to circle. With $a_k$ as in \eqref{eq:parseval}, put
\[
 d_m(k)=(|k|-1)\mathbf{1}_{\{|k|\ge m+1\}},\qquad
 H_m=\sum_{k\in\Z}d_m(k)^2a_k .
\]

\begin{lemma}\label{lem:angcost}
For every real $N\ge66$ and every $k\in\Z$,
\begin{equation}\label{eq:angcost}
 1-\cos(\pi k/N)\le b_m+\ell_m\frac{d_m(k)^2}{(N-2)^2},
 \qquad
 (b_m,\ell_m)=
 \begin{cases}
 (0.42,5/2),&m=20,\\
 (2/3,2),&m=25.
 \end{cases}
\end{equation}
For a bounded weak solution of \eqref{eq:NS} on $Q_-$ and any integer $m\ge20$, write $P=P_{\ge m+1}$ and $A^0=A-(\tr A)I/3$. Then
\begin{equation}\label{eq:angstress}
 \nu^2\int_\Omega \frac{H_m}{r^2} V\dd\lambda
 \le\nu^2\|\nabla Pu\|_V^2
 \le \tfrac32 c_m^2\|P((u\otimes u)^0)\|_V^2
 \le c_m^2\mu_4(\Omega).
\end{equation}
\end{lemma}

\begin{proof}
For $|k|\le m$ it suffices to check $1-\cos(\pi m/66)<b_m$. For $m=20$, use $20\pi/66<0.952$ and the upper Taylor bound $s^2/2-s^4/24+s^6/720<0.42$ at $s=0.952$. The same polynomial at $s=1.191$ gives the claim for $m=25$.

For $|k|>m$ set $x=|k|/N$ and $y=(|k|-1)/(N-2)$. If $x\le1/2$, then $y\le1/2$ and $x=y+(1-2y)/N\le(1+64y)/66$. Convexity on $[0,1/2]$ gives
\[
 1-\cos(\pi x)-\ell_m y^2
 \le 2x-\ell_m y^2
 \le \frac{1}{33}+\frac{(64/66)^2}{\ell_m}<b_m.
\]
If $1/2\le x\le1$, then $y\ge x$. The tangent line at $1/2$ gives
\[
 1-\cos(\pi x)-\ell_m y^2
 \le 1+\pi(x-1/2)-\ell_m x^2
 \le 1-\frac{\pi}{2}+\frac{\pi^2}{4\ell_m}<b_m.
\]
For $x\ge1$ we have $y\ge1$, which proves \eqref{eq:angcost}.

Apply Lemma~\ref{lem:symstress} to $g=Pu$ and $F=P((u\otimes u)^0)$, absorbing the trace into the pressure. In the rotating frame the angular derivative of $g$ acts on the $k$th coefficient by $\ii kI+R'_0$, where $\|R'_0\|_{\mathrm{op}}=1$. Thus $r^2\|\nabla g\|_H^2\ge H_m$ by Parseval's identity. Finally, $P$ is an orthogonal projection in $L^2(V)$ and $|(u\otimes u)^0|^2=2|u|^4/3$. These facts give \eqref{eq:angstress}.
\end{proof}

At a fixed step, modes with small $\cos^2(kh/2)$ must pay a high angular derivative cost. The next comparison lets us average this cost before imposing a bound on the James deficit.

\begin{lemma}\label{lem:fixedcost}
Let $N\ge66$ be real, $h=\pi/N$ and $k\in\Z$. Then
\begin{equation}\label{eq:fixedcost}
 \frac{d_{59}(k)^2}{(N-2)^2}+\frac{N^2}{12\pi^2}\cos^2(kh/2)\ge1.
\end{equation}
\end{lemma}
\begin{proof}
Put $j=|k|$. If $j\le59$, then $\cos(jh/2)\ge\sin(7h/2)$ and
\[
 \frac{N}{\pi}\sin(7h/2)\ge
 \frac72\left(1-\frac{(7\pi/132)^2}{6}\right)>\sqrt{12}.
\]
If $j\ge N-1$, the first term suffices. Otherwise, for $59<j<N-1$ set $a=N-j>1$. Concavity of sine on $[0,\pi/2]$ gives $\cos(jh/2)=\sin(ah/2)\ge a/N$, and
\[
 1-\frac{(j-1)^2}{(N-2)^2}\le\frac{2(a-1)}{N-2}\le\frac{a^2}{12\pi^2},
\]
since $4(a-1)\le a^2$ and $N-2\ge64>6\pi^2$.
\end{proof}
\par\endgroup

\begingroup
For Theorem~\ref{thm:quadratic} we use the same rotation on every circle. In the rotating frame put
\[
 D_h=\tfrac12(I-T_h),\qquad S_h=\tfrac12(I+T_h).
\]
For tensors, $T_h$ translates the components in the rotating frame on both indices. We use $\|\cdot\|_H$ for their angular $L^2$ norm with the Euclidean norm on entries.

\begin{lemma}\label{lem:quad}
Let $U\in L^\infty(\T;\R^3)$, $M=\|U\|_\infty$ and $\|U\|_H>0$. Then
\begin{equation}\label{eq:quadproduct}
 \|D_h(U\otimes U)\|_H
 \le \sqrt{2\bigl(4-J(\widetilde X_{u,h})^2\bigr)}\,M\|U\|_H .
\end{equation}
\begingroup
More precisely, with $\delta_h=4-J(\widetilde X_{u,h})^2$,
\begin{equation}\label{eq:tracestress}
 \|(D_h(U\otimes U))^0\|_H^2\le \tfrac43 M^2 E_U\delta_h .
\end{equation}
For $h=\pi/N$ with $N\ge66$ we also have
\begin{equation}\label{eq:quadtail}
 \sum_k d_{59}(k)^2|\widehat{D_hU}_k|^2
 \ge (N-2)^2 E_U\left[1-\frac{\delta_h}{2}
 \left(1+\frac{N^2}{12\pi^2}\right)\right] .
\end{equation}
\par\endgroup
\end{lemma}

\begin{proof}
Expanding the tensor products gives the identity
\[
 D_h(U\otimes U)=D_hU\otimes S_hU+S_hU\otimes D_hU .
\]
Since $|D_hU|\le M$, the norm of the right-hand side is at most $2M\|S_hU\|_H$. By \eqref{eq:Jfull},
\[
 2\|S_hU\|_H=\|U+T_hU\|_H
 =\sqrt{2\bigl(4-J(\widetilde X_{u,h})^2\bigr)}\,\|U\|_H .
\]
This proves \eqref{eq:quadproduct}.
\begingroup
For the trace-free part, use
\[
 |(a\otimes b+b\otimes a)^0|^2
 =2|a|^2|b|^2+\tfrac23(a\cdot b)^2
 \le\tfrac83|a|^2|b|^2
\]
with $a=D_hU$, $b=S_hU$ and $\|S_hU\|_H^2=\delta_h E_U/2$. This proves \eqref{eq:tracestress}.

The squared moduli of the multipliers for $D_h$ and $S_h$ are $\sin^2(kh/2)$ and $\cos^2(kh/2)$, respectively. Multiply \eqref{eq:fixedcost} by $a_k\sin^2(kh/2)$ and sum. The left side is bounded above by
\[
 \frac{\sum_k d_{59}(k)^2|\widehat{D_hU}_k|^2}{(N-2)^2}
 +\frac{N^2}{12\pi^2}\|S_hU\|_H^2 .
\]
The right side is $\|D_hU\|_H^2=E_U-\|S_hU\|_H^2$. Rearrangement gives \eqref{eq:quadtail}.
\par\endgroup
\end{proof}
\endgroup

\section{Proofs of the main theorems}\label{sec:proof}

\subsection{Reduction to the mean and first angular harmonics}

We first give the reduction common to Theorems~\ref{thm:main}, \ref{thm:end} and \ref{thm:weighted}. Suppose that \eqref{eq:avg} holds with $\eta=1$. After the normalization in Section~\ref{sec:lemmas}, the viscosity is one and the decay constant is $A=C/\nu$. Lemma~\ref{lem:spectrum} gives \eqref{eq:q} for $\lambda=\lambda_1$. By Lemma~\ref{lem:energy}, all modes of order at least $M=N-6$ vanish. Consequently the right-hand side of \eqref{eq:tail} is zero. Since $\lambda_1$ has positive density, we obtain in the original variables
\begin{equation}\label{eq:reduction}
 \widehat U_k=0\quad (|k|\ge2),\qquad
 \langle w,T_hw\rangle_H=c e,\qquad D_N=2(1-c)E .
\end{equation}
The last two identities follow from \eqref{eq:parseval} because $w$ has zero mean.

\begin{proof}[Proof of Theorem~\ref{thm:main}]
On almost every active circle, \eqref{eq:strict} gives \eqref{eq:corr}. On circles with $e=0$ the correlation vanishes. Integrating the non-strict bound first gives \eqref{eq:avg} with $\eta=1$. The identity \eqref{eq:reduction} contradicts the strict inequality on any set of active circles of positive measure. Hence $E=0$, and $u$ is axisymmetric. The Liouville theorem of \KN{} \cite[Theorem~5.3]{KNSS} gives $u=0$.
\end{proof}

\begin{proof}[Proof of Theorem~\ref{thm:end}]
The non-strict version of \eqref{eq:strict} yields $|\langle w,T_hw\rangle_H|\ge ce$. Integration gives \eqref{eq:avg} with $\eta=1$. Thus \eqref{eq:reduction} proves the Fourier support assertion. To prove vanishing under the additional assumption on one component, we again work at viscosity one with decay constant $A$. Although the second velocity harmonic vanishes, its equation still constrains the first harmonic.

Write $u=b+v+\overline v$, where $b$ is now the axisymmetric mean and the positive first harmonic is
\begin{equation}\label{eq:first}
 v=\e^{\ii\theta}(f e_r+\ii D e_\theta+a e_3),\qquad
 D=(rf)_r+ra_z .
\end{equation}
The second identity expresses $\dv v=0$. The complex coefficients $f,D,a$ are bounded and have modulus at most $A/r$. In the following products we use the complex bilinear extension of the real nonlinearity.

The second mode of the equation reduces to $(v\cdot\nabla)v=-\nabla(\e^{2\ii\theta}P)$. The angular component determines $P$ on $r>0$ even if the initial pressure was only distributional. At a fixed time the resulting identities are
\begin{equation}\label{eq:second}
 \begin{aligned}
 ff_r+af_z+(D^2-Df)/r&=-P_r,\\
 fD_r+aD_z+(fD-D^2)/r&=-2P/r,\\
 fa_r+aa_z-Da/r&=-P_z .
 \end{aligned}
\end{equation}

If $u^r$ is independent of $\theta$, then $f=0$ and $D=ra_z$. The third equation gives $P_z=0$, so $D^2=-rP_r$ is independent of $z$. By continuity $D$ is constant along each $z$-line. Boundedness of $a$ on that line implies $a_z=D=0$.

If $u^\theta$ is independent of $\theta$, then $D=0$ and $P=0$. In the $(r,z)$ variables let $V_0=(f,a)$. We have $(V_0\cdot\nabla)V_0=0$ and $\dv V_0=-f/r$. Wherever $V_0\ne0$, the matrix $\nabla V_0$ has a nonzero null vector and hence determinant zero. Taking the divergence of the transport equation gives
\[
 f^2/r^2=V_0\cdot\nabla(-f/r)
 =-\tr((\nabla V_0)^2)=-(\dv V_0)^2=-f^2/r^2 .
\]
Thus $f=0$ everywhere, reducing to the preceding case.

If $u^z$ is independent of $\theta$, then $a=0$. Fix $z,t$ and denote radial differentiation by a prime. Now $D=(rf)'$ and $v$ is a horizontally divergence-free field with zero vertical component. Its vertical vorticity equals $\ii\e^{\ii\theta} L_1$, where $L_1=rf''+3f'$. Taking the vertical curl of the second-mode equation gives
\[
 fL_1'-(D/r)L_1=0 .
\]
On each interval with $f\ne0$ this means $(L_1/(rf))'=0$, or
\begin{equation}\label{eq:radial}
 f''+3f'/r=\lambda f
\end{equation}
for some complex constant $\lambda$. If $f$ is nonzero somewhere, this equation holds with one $\lambda$ on $(0,\infty)$. Indeed, at a finite positive endpoint $r_0$ of a maximal interval of validity one must have $f(r_0)=0$. Uniqueness for \eqref{eq:radial} gives $f'(r_0)\ne0$. This zero is isolated, and on both sides the constant must equal $L_1'(r_0)/(r_0 f'(r_0))$, contradicting maximality.

For $\lambda=0$ the solutions are linear combinations of $1$ and $r^{-2}$, excluded by boundedness at zero and decay at infinity. For $\lambda\ne0$, the bounds on $D,f$ give $f'=O(r^{-2})$ at infinity. Integration of $(r^3 f')'=\lambda r^3 f$ over $[r,r+1]$ gives a left side of order $O(r)$. Since $f(r+s)=f(r)+O(r^{-2})$ uniformly for $0\le s\le1$, it follows that $f=O(r^{-2})$. Consequently
\[
 \int_0^R r^3\big(|f'|^2+\lambda |f|^2\big)\,dr
 =R^3 f'(R)\overline{f(R)}=O(R^{-1}).
\]
At zero the boundary term vanishes since $rf'=D-f$ is bounded. For a nonzero $f$, the imaginary and real parts imply $\lambda=-\kappa^2$ with $\kappa>0$. Setting $y=r^{3/2} f$ gives
\[
 y''+\left(\kappa^2-\frac{3}{4r^2}\right)y=0,\qquad
 y,y'=O(r^{-1/2}) .
\]
The energy $H_0=|y'|^2+\kappa^2|y|^2$ satisfies $|H_0'|\le 3H_0/(4\kappa r^2)$. Integrating from $r$ to $R>r$ gives $H_0(r)\le H_0(R)\exp(3/(4\kappa r))$. Passing to infinity gives $H_0=0$, contradicting nontriviality. Thus $v=0$ in this case.

In every case $u=b+q$, with $q$ a possibly zero vertical field independent of $z$. Hence $(q\cdot\nabla)q=0$, and the two mixed terms with $b$ have zero angular mean in the rotating frame. Averaging the equation now shows that $b$ is an axisymmetric solution with the same decay and boundedness. By \cite[Theorem~5.3]{KNSS}, $b=0$. The remaining mild solution satisfies $u(t)=\e^{s\Delta}u(t-s)$ for every $s>0$. Convolving $A/r$ with the heat kernel gives the bound $A\sqrt{\pi}/(2\sqrt s)$, since the horizontal convolution of radial decreasing functions is maximal at zero. Letting $s\to\infty$ gives $u=0$.
\end{proof}

\begin{proof}[Proof of Theorem~\ref{thm:weighted}]
If $E=0$, the solution is axisymmetric and \cite[Theorem~5.3]{KNSS} gives $u=0$. Suppose $E>0$. By \eqref{eq:weighted-J}, the James bound \eqref{eq:globalJ} gives \eqref{eq:avg} and hence \eqref{eq:reduction}. It follows that $J(Y_{\lambda_\nu,h})=2\cos(h/2)$, which rules out $\eta<1$. When $\eta=1$, the correlation identity in \eqref{eq:reduction} gives $J(X_{u,h})=2\cos(h/2)$ on almost every active circle. Theorem~\ref{thm:end} then gives the conclusion under the additional assumption on one component.
\end{proof}

Conversely, if the cylindrical components have angular frequencies only in $\{0,\pm1\}$, then $J(X_{u,h})=2\cos(h/2)$ on every active circle for $h=\pi/N$ and $N\ge2$. Thus the remaining endpoint question in Theorem~\ref{thm:end} is whether a bounded solution on $Q_-$ satisfying \eqref{eq:decay} can have this Fourier support with a nontrivial first harmonic in all three components.

\subsection{The full velocity at variable and fixed angles}

We turn to the criterion for the full velocity. Here the frequency cutoff in the equation is fixed, even though the shift in the James condition can vary with $(r,z,t)$.

\begingroup
\begin{proof}[Proof of Theorem~\ref{thm:newfull}]
On $E_U>0$, the allowed angles form $(0,h_*]$, where
\[
 h_*=\pi/\max\{66,\,2+7r\mathcal A/(5\nu)\}.
\]
By \eqref{eq:Jfull} the qualifying set $G$ consists of those circles on which $\min_{0\le h\le h_*}c_U(h)\le0$. This set is measurable. Indeed, the correlation is continuous in $h$, equals one at zero and has the same infimum over rational multiples of $h_*$ in $[0,h_*]$.

On a circle in $G$, take $h=\pi/N$ satisfying both the scale restriction and $c_U(h)\le0$. Sum \eqref{eq:angcost} with $m=20$ against $a_k$ to obtain
\[
 E_U\le (1-c_U(h))E_U
 \le 0.42E_U+\frac{5H_{20}}{2(N-2)^2}.
\]
Since $\mathcal A^2 E_U=B$, the scale restriction implies
\[
 \frac{\nu^2 H_{20}}{r^2}
 \ge \left(\frac75\right)^2\frac{0.58}{5/2}B=0.45472B .
\]
No selection of angles enters the projected equation. Integrating over $G$ and using \eqref{eq:angstress} gives
\[
 0.45472\,\mu_4(G)\le c_{20}^2\mu_4(\Omega)
 \le 0.665^2\mu_4(\Omega).
\]
The measure is finite by boundedness of $u$ and integrability of $V$. Since $0.98\cdot0.45472>0.665^2$, we obtain $\mu_4(\Omega)=0$ and hence $u=0$.
\end{proof}
\par\endgroup

\begin{proof}[Proof of Corollary~\ref{cor:full}]
By \eqref{eq:decay} and Fubini's theorem, $rM(r,z,t)\le C$ on almost every circle. {Since $\mathcal A\le M$, the fixed integer} in \eqref{eq:fullfixed} satisfies \eqref{eq:fullscale} there, and Theorem~\ref{thm:newfull} applies.
\end{proof}

\begingroup
For a single fixed $h=\pi/N$ define $\delta_h=4-J(\widetilde X_{u,h})^2$ on $\{E_U>0\}$ and put $\delta_h=0$ elsewhere. Set $\dd\sigma=M^2 E_U V\dd\lambda$. In general $\sigma$ differs from $\mu_4$.

\begin{proof}[Proof of Theorem~\ref{thm:quadratic}]
Fix an integer $N$ satisfying \eqref{eq:quadsize}. We may assume $C>0$. It suffices to prove the result under the weaker assumption
\begin{equation}\label{eq:avgfixed}
 \int_\Omega\delta_h\dd\sigma\le h^2\sigma(\Omega).
\end{equation}
Indeed, \eqref{eq:quadtest} gives $\delta_h\le h^2$ almost everywhere. If $\sigma(\Omega)>0$, then \eqref{eq:avgfixed} is equivalent to the single James bound $J(X_{\bar\rho})\ge\sqrt{4-h^2}$ by Proposition~\ref{prop:plane}, with
\[
 \bar\rho=1-\frac{1}{2\sigma(\Omega)}\int_\Omega\delta_h\dd\sigma .
\]

Let $P=P_{\ge60}$ and $\mathcal D_h=(I-\mathcal T_h)/2$. Apply $P\mathcal D_h$ to the equation in the appropriate tensor ranks, and absorb the trace into the pressure. The angle is the same on every circle, so the projected equation has velocity $g=P\mathcal D_hu$ and symmetric stress $F=P\mathcal D_h((u\otimes u)^0)$. By Lemma~\ref{lem:symstress}, orthogonality and \eqref{eq:tracestress},
\[
 \nu^2\|\nabla g\|_V^2
 \le\tfrac32 c_{59}^2\|F\|_V^2
 \le 2c_{59}^2\int_\Omega\delta_h\dd\sigma
 \le 2c_{59}^2 h^2\sigma(\Omega).
\]
As in Lemma~\ref{lem:angcost}, $r^2\|\nabla g\|_H^2$ dominates the sum in \eqref{eq:quadtail}. Multiply this circle inequality by $M^2$ and use $rM\le C$ on the left before integrating. Since $h^2N^2=\pi^2$, we obtain
\[
 C^2\|\nabla g\|_V^2
 \ge (N-2)^2\left(\frac{23}{24}-\frac{h^2}{2}\right)\sigma(\Omega).
\]
If $\sigma(\Omega)>0$, the two estimates give
\[
 \frac{\nu(N-2)^2}{C}\le
 \frac{N-2}{N}\frac{\sqrt2\,\pi c_{59}}{\sqrt{23/24-h^2/2}}
 <\frac{\sqrt2\,\pi\,(0.587)}{\sqrt{23/24-\pi^2/(2\cdot66^2)}}<2.666 .
\]
This contradicts \eqref{eq:quadsize}, which gives $\nu(N-2)^2/C\ge2.7$. Hence $\sigma(\Omega)=0$, which forces $u=0$.
\end{proof}

For a nonzero solution, how often can the James constant reach the threshold in \eqref{eq:quadtest} if we allow the angle to vary as in Theorem~\ref{thm:newfull}?

\begin{proposition}[A distribution bound for the James constant]\label{prop:distribution}
Let $u\not\equiv0$ be a bounded weak solution of \eqref{eq:NS} on $Q_-$ with $\nu>0$. On $\{E_U>0\}$ put
\[
 \mathcal N(r,z,t)=
 \left[\max\left\{66,\,2+\frac{7r\mathcal A}{5\nu}\right\},\infty\right).
\]
There is a measurable set $D\subseteq\{E_U>0\}$ with
\[
 \frac{\mu_4(D)}{\mu_4(\Omega)}>81.65\%
\]
such that, for almost every $(r,z,t)\in D$ and every real $N\in\mathcal N(r,z,t)$,
\[
 \sqrt2\le J(\widetilde X_{u,\pi/N})<\sqrt{4-\frac{\pi^2}{N^2}} .
\]
The proportion is measured by $\dd\mu_4=BV\dd\lambda$. No spatial decay is assumed.
\end{proposition}

\begin{proof}
On a nonzero circle, set $h=\pi/N$. By \eqref{eq:Jfull} and Parseval,
\[
 \sum_k a_k\cos^2(kh/2)
 =\tfrac12 E_U\bigl(4-J(\widetilde X_{u,h})^2\bigr).
\]
Summing \eqref{eq:fixedcost} against $a_k/E_U$ gives
\[
 \frac{H_{59}}{(N-2)^2E_U}
 \ge 1-\frac{N^2}{24\pi^2}\bigl(4-J(\widetilde X_{u,h})^2\bigr).
\]
If the upper threshold is attained or exceeded for even one admissible $N$, the right side is at least $23/24$. Since $\mathcal A^2E_U=B$, this implies
\[
 \frac{\nu^2H_{59}}{r^2}\ge \kappa B,\qquad
 \kappa=\frac{49}{25}\cdot\frac{23}{24}.
\]
Take $D=\{E_U>0,\ \nu^2H_{59}/r^2<\kappa B\}$. This measurable set works simultaneously for all admissible $N$, and the lower bound follows from \eqref{eq:Jfull}. By \eqref{eq:angstress} with the fixed cutoff $m=59$,
\[
 \kappa\,\mu_4(\Omega\setminus D)
 \le \nu^2\int_\Omega \frac{H_{59}}{r^2}V\dd\lambda
 \le c_{59}^2\mu_4(\Omega).
\]
Since $0<\mu_4(\Omega)<\infty$, division gives $\mu_4(D)/\mu_4(\Omega)\ge 1-c_{59}^2/\kappa>1-0.587^2/\kappa>0.8165$.
\end{proof}

\subsection{Positive and negative correlations}

\begin{proof}[Proof of Theorem~\ref{thm:signed}]
We first show that both signs force the same lower bound on the dissipation of modes above a fixed cutoff. Put $\Gamma=\sum_{|k|\ge2}a_k$. We claim that
\begin{equation}\label{eq:signedcost}
 \frac{\nu^2 H_{25}}{r^2}\ge\frac53 M^2\Gamma
\end{equation}
almost everywhere. This is immediate if $e=0$. If $c_w(h)\le-1/2$, summation of \eqref{eq:angcost} over $k\ne0$ gives
\[
 \tfrac32 e\le (1-c_w(h))e\le\tfrac23 e+2H_{25}/(N-2)^2 .
\]
Now use $e\ge\Gamma$ and $N-2\ge 2rM/\nu$.

If $c_w(h)>\cos h$, subtract $e\cos h$ from the correlation in \eqref{eq:parseval}. The first harmonics cancel. For $2\le|k|<N-1$ we have $\cos(kh)\le\cos(2h)$, and $\cos h-\cos(2h)=(1-\cos h)(1+2\cos h)$. Consequently
\[
 (1+2\cos h)\sum_{2\le|k|<N-1}a_k
 \le \sum_{|k|\ge N-1}a_k .
\]
At least half of $\Gamma$ lies in the last sum, so $H_{25}\ge(N-2)^2\Gamma/2$. This also implies \eqref{eq:signedcost}.

For the upper bound we need an approximation that reproduces the mean and first harmonics and whose square has degree at most $25$. Take the Fej\'er kernel $F_7$ with $\widehat F_7(k)=(1-|k|/7)_+$ and set $L=F_7^2/\|F_7\|_2^2$. Convolution of these coefficients gives $\|F_7\|_2^2=33/7$ and $\widehat L(1)=32/33$. On each circle let
\[
 v=\bigl(L+(2/33)\cos\theta\bigr)*U ,
\]
where convolution uses normalized angular measure. The multiplier is one at $0,\pm1$, lies in $[0,1]$ elsewhere and vanishes for $|k|>12$. Since $L\ge0$ has integral one,
\[
 \|v\|_\infty\le\bigl(1+4/(33\pi)\bigr)M,\qquad
 \|U-v\|_H^2\le\Gamma .
\]
As in Lemma~\ref{lem:quad},
\[
 |(a\otimes b+b\otimes a)^0|^2
 =2|a|^2|b|^2+\tfrac23(a\cdot b)^2 .
\]
Take $a=U-v$ and $b=(U+v)/2$. The projection $P_{\ge26}$ annihilates $v\otimes v$, so
\[
 \|P_{\ge26}((U\otimes U)^0)\|_H
 \le\sqrt{2/3}\bigl(2+4/(33\pi)\bigr)M\sqrt{\Gamma}.
\]
With $I=\int_\Omega M^2\Gamma V\dd\lambda<\infty$, the first two bounds in \eqref{eq:angstress} and \eqref{eq:signedcost} yield
\[
 \tfrac53 I\le\nu^2\|\nabla P_{\ge26}u\|_V^2
 \le\bigl[0.631\bigl(2+4/(33\pi)\bigr)\bigr]^2 I\le1.655 I.
\]
Thus $I=0$, which forces $\Gamma=0$ almost everywhere. Any remaining active circle would have $c_w(h)=\cos h$ for all $h$, violating both alternatives. The field is therefore axisymmetric and \cite[Theorem~5.3]{KNSS} applies by \eqref{eq:decay}.
\end{proof}
\par\endgroup

\section{James constant bounds near a terminal time}\label{sec:finite}

\subsection{Weighted bounds and blow-up limits}

We now apply Theorem~\ref{thm:weighted} to rule out blow-up at a finite terminal time. We rescale so that $\nu=1$ and the terminal time is $1$. Let $u$ be a weak solution on $\R^3\times(0,1)$ bounded on $\R^3\times(0,T')$ for each $T'<1$. The centre and scale of a possible blow-up are unknown, so we impose the same lower bound on the James constant for a family of translated and rescaled measures. For
\[
 0<\ell\le1,\qquad z_0\in\R,\qquad 3/4<t_0<1
\]
use the measure
\begin{equation}\label{eq:window}
 d\lambda_{\ell,z_0,t_0}
 =\frac{dr\,dz\,dt}{(\ell+r+|z-z_0|+\sqrt{t_0-t})^4},
 \qquad r>0,\quad z\in\R,\quad 1/2<t<t_0 .
\end{equation}
For each such $\lambda$, write $D_{N,\lambda}$ for \eqref{eq:D} with $\lambda$ in place of $\lambda_\nu$. The energy $E_\lambda$ is finite because $t_0<1$ and $\ell>0$. For a fixed integer $N$ set $h=\pi/N$ and $c=\cos h$. We require a single number $0\le\eta<1$ such that
\begin{equation}\label{eq:family}
 J(Y_{\lambda,h})\ge\sqrt{4-2\eta(1-c)}
 \quad\text{for every window with }E_\lambda>0 .
\end{equation}
By Proposition~\ref{prop:aggregate}, the dual plane has the same James constant. Equivalently, $D_{N,\lambda}\le2\eta(1-c)E_\lambda$ for every window, including those with $E_\lambda=0$. This form passes to the rescaled limit even when the angular fluctuation vanishes there. A strict bound on each circle with no uniform margin need not retain its strictness in a limit.

\begin{theorem}\label{thm:term}
Suppose the James bound \eqref{eq:family} holds and $|u|\le C/r$. If $N\ge66$ and $N-2\ge2C$, then $u$ is bounded on $\R^3\times(0,1)$.
\end{theorem}

\begin{proof}
Suppose the velocity is unbounded. By the mildness argument of Section~\ref{sec:lemmas}, we may take a smooth representative. Select times $t_j\uparrow1$ and points $x_j=(x_j',z_j)$ with
\[
 M_j=\sup_{0<t\le t_j}\|u(t)\|_\infty\longrightarrow\infty,\qquad
 |u(x_j,t_j)|\ge M_j/2 .
\]
Such times can be chosen at first crossings of increasing levels, using temporal continuity in the supremum norm on interior strips. Put $\ell_j=1/M_j$ and keep the axis fixed by taking
\begin{equation}\label{eq:rescale}
 v_j(y,s)=\ell_j u(z_je_3+\ell_j y,t_j+\ell_j^2s).
\end{equation}
Then $|v_j|\le\min(1,C/|y'|)$ for $-t_j/\ell_j^2<s\le0$. The rescaled points at time zero have $y_3=0$ and $|y'|\le2C$. By \cite[Lemma~4.1 and Eq.~(4.6)]{KNSS}, a subsequence converges locally uniformly to a bounded mild solution $v$ on $\R^3\times(-\infty,0)$. The interior derivative estimates on strips starting a fixed time earlier give equicontinuity up to $s=0$. The peak bound therefore implies that $v$ is nonzero.

Use the equivalent integral form of \eqref{eq:family} with $(\ell_j,z_j,t_j)$. The volume $dr\,dz\,dt$ and the denominator both scale by $\ell_j^4$, and the two quadratic densities have the common factor $\ell_j^{-2}$ in the original variables. The resulting weight is that in \eqref{eq:measure} for unit viscosity, with lower time limit $(1/2-t_j)/\ell_j^2\to-\infty$. Extend the integrands by zero below this limit. Their densities are continuous in the circle data, even at $w=0$, and bounded by a constant times $\min(1,C^2/r^2)$. This function is integrable against $\lambda_1$. Dominated convergence gives \eqref{eq:avg} for $v$ with the same $\eta<1$. Theorem~\ref{thm:weighted} contradicts $v\ne0$.
\end{proof}

For an axisymmetric solution \eqref{eq:family} is automatic. We thus recover the boundedness conclusion of \cite[Theorem~6.1]{KNSS}. The bound $C/\sqrt{r^2+1-t}$ considered, after a time change, by Chen, Strain, Tsai and Yau \cite[Theorem~1.1]{CSTY} implies both the required preterminal boundedness and the bound $C/r$.

\begin{theorem}\label{thm:typeI}
For $C,R_0>0$ there is an integer $N_0(C,R_0)$ with the following property. Suppose the James bound \eqref{eq:family} holds for $N\ge N_0(C,R_0)$ and
\begin{equation}\label{eq:type}
 |u(x,t)|\le\frac{C}{\sqrt{1-t}},\qquad
 |u(x,t)|\le\frac C r\quad\text{when }r\ge R_0 .
\end{equation}
Then $u$ is bounded on $\R^3\times(0,1)$.
\end{theorem}

\begin{proof}
We follow the off-axis rescaling of \cite[Theorem~6.2]{KNSS}. We must show that the limiting field is independent of the tangential variable. Suppose unbounded counterexamples exist along a sequence $N\to\infty$ with fixed $C,R_0$. We suppress the sequence index. The number $\eta<1$ may vary along the sequence. Set $M=N^{1/10}$. For large $N$, if $r|u|\le M$ everywhere, Theorem~\ref{thm:term} applies since $N-2\ge2M$. Thus $r|u|$ must cross level $M$.

For $t\le3/4$ we have $r|u|\le\max(C,2CR_0)<M$ for large $N$. The exterior decay in \eqref{eq:type} gives mildness on full spatial strips bounded away from the terminal time by Section~\ref{sec:lemmas}. In particular the supremum of $r|u|$ over $r\le R_0$ is continuous in time there, by uniform bounds on the time derivative. Let $t_*$ be its first crossing of $M$. Rotate coordinates to select a point $(r_*,0,z_*)$ where $r_*|u|\ge M/2$ at that time. Then $r_*\le R_0$ and $1-t_*\le4C^2R_0^2/M^2$.

Use \eqref{eq:rescale} with centre $(z_*,t_*)$ and $\ell=r_*/M$, denoting the resulting field by $v$. Translate it by setting $q(x,s)=v(Me_1+x,s)$, where $e_1=(1,0,0)$. Then $\ell\to0$ and
\begin{equation}\label{eq:translated}
 |q(0,0)|\ge\tfrac12,\qquad
 |v(y,s)|\le\min\{M/|y'|, C/\sqrt{-s}\},\qquad -t_*/\ell^2<s<0 .
\end{equation}
The time bound gives compactness on each closed strip strictly below zero. A diagonal subsequence of $q$ converges locally uniformly on $\R^3\times(-\infty,0)$ to a mild solution $q_\infty$. Since $M/|(Me_1+x)'|\to1$ at each fixed $x$, the limit is bounded by one.

Fix $\delta>0$ and apply the integral form of \eqref{eq:family} with $t_0=t_*-\delta\ell^2$, $z_0=z_*$ and scale $\ell$. These parameters are admissible for large $N$. In the coordinates of $v$, write $\lambda'$ for the measure with denominator $(1+r+|z|+\sqrt{-\delta-s})^4$ and time interval $((1/2-t_*)/\ell^2,-\delta)$. Here $r=|y'|$ and $z=y_3$. For each time in this interval at least one unit of earlier rescaled time is available for large $N$. The interior estimates and \eqref{eq:translated} give $|v|+|\nabla v|\le K_\delta$, uniformly on the interval. Its cylindrical vector $U$ satisfies $|\partial_\theta U|\le K'_\delta(1+r)$.

The marginal density in $r$ is at most $2/[3(1+r)]$. On $r\le\sqrt N$ apply Parseval's identity to $\partial_\theta U$. Outside this region use $|v|\le M/r$. For the angular coefficients of $v$ this gives
\begin{equation}\label{eq:largeN}
 \begin{aligned}
 \int\sum_{|k|\ge N-1}a_k\dd\lambda'
 &\le \frac{K''_\delta}{(N-1)^2}\int_0^{\sqrt N}(1+r)\,dr
     +K_2 M^2\int_{\sqrt N}^\infty\frac{dr}{r^2(1+r)}\\
 &=O_\delta((1+M^2)/N).
 \end{aligned}
\end{equation}
By \eqref{eq:tail} the same estimate holds for $|k|\ge2$, uniformly in $\eta$. On each fixed compact space-time cylinder $Q$ in the translated variables with $s<-\delta$, one has $r=M+O_Q(1)$. Removing the weight costs at most a factor of order $M^4$, and the cylindrical Jacobian at most a factor of order $M$. Thus
\[
 \int_Q |(P_{\ge2}v)(Me_1+x,s)|^2\,dx\,ds
       =O_{Q,\delta}(M^7/N)\longrightarrow0 .
\]
The remaining three coefficients and their radial derivatives are uniformly bounded. Since $\partial_{x_2}r=O_Q(M^{-1})$ and $\partial_{x_2}\theta=O_Q(M^{-1})$, the tangential derivative of the translated low modes tends to zero, including the derivative of the moving frame. Testing against compactly supported functions now gives $\partial_{x_2}q_\infty=0$ because $\delta$ is arbitrary.

Integrating out the second variable in the mild formula yields the planar mild equation for $(q_{\infty,1},q_{\infty,3})$. Indeed the kernel terms differentiated in $x_2$ integrate to zero, and the Leray multiplier at $\xi_2=0$ restricts to the planar projection on components one and three. By \cite[Theorem~5.1 and Remark~6.1]{KNSS} these components are constant in space and time. The bound $C/\sqrt{-s}$ makes them zero. The second component then solves the heat equation and is bounded for all $s<0$. The same bound forces it to vanish.

It remains to check the value at $s=0$, where compact convergence was not established. Evaluate the mild formula at $(0,0)$ starting at time $-1$. The heat term tends to zero by dominated convergence. In the region $|(Me_1+x)'|\ge M/2$ the bound $|q|\le2$ and \eqref{eq:oseen} give the same conclusion for the nonlinear term. In the complementary cylinder the horizontal distance from the origin is at least $M/2$. Put $|(Me_1+x)'|=M\rho$, $x_3=M\xi$ and $\tau=-s$. Combining both bounds in \eqref{eq:translated}, the remaining contribution is at most
\[
 \frac{K_C}{M}
 \int_{\R}\frac{d\xi}{(1/4+\xi^2)^2}
 \int_0^1\int_0^{1/2}\frac{\rho\,d\rho\,d\tau}{(\sqrt\tau+\rho)^2}
 =O_C(M^{-1}).
\]
The inner $\rho$-integral is $O(1+|\log\tau|)$. This is the terminal estimate of \cite[Eq.~(6.17)]{KNSS}. We obtain $q(0,0)\to0$, contradicting \eqref{eq:translated}.
\end{proof}

\begin{remark}\label{rem:endfinite}
Both terminal results remain valid with $\eta=1$ if the same one cylindrical component is independent of the angle throughout the interval. This property passes to the axis-preserving limit in Theorem~\ref{thm:term}. The off-axis argument of Theorem~\ref{thm:typeI} uses only \eqref{eq:tail} after invoking that theorem.
\end{remark}

\subsection{Shear flows and a helical solution}

\begin{example}\label{ex:shears}
The following solutions distinguish a bound on each $J(X_{u,h})$ from a bound on $J(Y_{\lambda,h})$. Let $L=1+4t$ and
\[
 G_k(r,\theta,t)=L^{-k-1}r^k\e^{-r^2/L}\cos(k\theta),
 \qquad k=1,2,\ldots .
\]
Since $r^k\cos(k\theta)$ is harmonic and homogeneous of degree $k$, differentiation gives $\partial_t G_k=\Delta_{x'}G_k$. Every finite real linear combination of the $G_k$ times $e_3$ is divergence free and has zero convective term. It therefore solves \eqref{eq:NS} for $\nu=1$ with $p=0$. For fixed $N$ its amplitude can be reduced to meet the decay and numerical bounds of Theorem~\ref{thm:term}.

First take $u=b(G_{2N}+\varepsilon G_1)e_3$, with $b\varepsilon\ne0$. Let $A_k=L^{-k-1}r^k\e^{-r^2/L}$. Then
\[
 \rho=\frac{A_{2N}^2+c\varepsilon^2 A_1^2}
            {A_{2N}^2+\varepsilon^2 A_1^2}>c \qquad(r>0).
\]
Thus $J(X_{u,h})>2\cos(h/2)$ on every circle, but the difference tends to zero as $r\downarrow0$. The first harmonic precludes any nonidentity rotation about the axis.

Now take $u=b(G_{2N}+\varepsilon G_2+\varepsilon G_3)e_3$. Since $2$ and $3$ are relatively prime, the same lack of rotational symmetry holds. For a measure in \eqref{eq:window} put $I_k=\int A_k^2\dd\lambda/2$. All three translation cosines are positive. Orthogonality gives
\[
 \frac{D_{N,\lambda}}{2(1-c)E_\lambda}
 =\frac{\varepsilon^2[(1-\cos(2h))I_2+(1-\cos(3h))I_3]}
        {(1-c)[I_{2N}+\varepsilon^2(I_2+I_3)]}.
\]
For fixed $N$, the region $1\le r\le2$, $|z-z_0|\le1$, $1/2<t<5/8$ gives a uniform positive lower bound for $I_{2N}$. To bound $I_2,I_3$ from above, use $\sup_{1/2<t<1}A_k^2\le r^{2k}\e^{-2r^2/5}$ and the marginal bound $2/(3r)$. Hence a single sufficiently small $\varepsilon>0$ gives \eqref{eq:family} with $\eta=1/2$. Yet the second mode dominates as $r\downarrow0$, so $\rho\to\cos(2h)<c$. Hence $J(X_{u,h})<2\cos(h/2)$ on a set of positive measure even though the James bound for $Y_{\lambda,h}$ holds uniformly.
\end{example}

\begingroup
\begin{example}[A helical solution attaining the angular threshold]\label{ex:helical}
Consider the solution of Li, Liu and Zhang \cite[Eq.~(1.5)]{LLZrig} on $\R^2\times\T$ for $t\ge0$ and $\nu=1$. We write $m\ge1$ for their integer axial frequency, reserving $N$ for the angular step. For $\sigma_0>0$ set
\[
 \sigma(t)=\frac{\sigma_0}{1+2\sigma_0 t},\qquad
 G(t,r)=\frac{\exp(-m^2t-\sigma(t)r^2/2)}{1+2\sigma_0t}.
\]
In Cartesian coordinates the velocity and pressure are
\[
 u=G\begin{pmatrix}
 m\sin(mz)\\
 m\cos(mz)\\
 -\sigma(t)(x_1\cos(mz)-x_2\sin(mz))
 \end{pmatrix},\qquad p=-\tfrac12 m^2G^2 .
\]
In fact $\partial_tG-\Delta_{x'}G=-m^2G$ and $u^3=\partial_1G\cos(mz)-\partial_2G\sin(mz)$. Hence $\dv u=0$ and $\partial_tu=\Delta u$. Direct differentiation gives $(u\cdot\nabla)u=-m^2\sigma G^2(x_1,x_2,0)=-\nabla p$.

In the rotating frame \eqref{eq:frame}, the same solution takes the form
\[
 U(\theta)=G\begin{pmatrix}
 m\sin(mz+\theta)\\
 m\cos(mz+\theta)\\
 -\sigma(t)r\cos(mz+\theta)
 \end{pmatrix}.
\]
Thus the axial frequencies $\pm m$ give the angular frequencies $\pm1$ for every $m$. The angular mean vanishes, and orthogonality yields
\[
 w=U,\qquad E_U=G^2\bigl(m^2+\sigma(t)^2r^2/2\bigr),\qquad
 \langle U,T_hU\rangle_H=E_U\cos h .
\]
For $h=\pi/N$ and $N\ge66$, Proposition~\ref{prop:plane} and \eqref{eq:Jfull} give
\begin{equation}\label{eq:helical}
 \begin{aligned}
 J(X_{u,h})&=J(X_{u,h}^*)=2\cos(h/2),\\
 J(\widetilde X_{u,h})&=J(\widetilde X_{u,h}^*)=\sqrt{3-\cos h}<\sqrt3 .
 \end{aligned}
\end{equation}
On every circle with $r>0$, the fluctuation attains the angular threshold in Theorem~\ref{thm:end}, while the full velocity fails \eqref{eq:fulltest}. All three cylindrical components depend on $\theta$. Extending the solution periodically in $z$ gives a flow on $\R^3$ for $t\ge0$. This example therefore addresses equality in the angular comparison only.
\end{example}
\par\endgroup

For solutions on $Q_-$, our argument leaves unresolved whether the second-mode identities \eqref{eq:second}, together with the evolution of the mean and first harmonic, exclude the remaining equality case.

\section{Further applications of the James constant}\label{sec:apps}

A critical Besov bound can replace pointwise decay if the angular step is sufficiently small. On a single cylinder, a quantitative form of the same test gives regularity. Normalize $\nu=1$ as in Section~\ref{sec:lemmas}. For \cite{SZhou}--\cite{SS} we use the preprint numbering.

\begingroup
A related regularity question concerns the circulation $\Gamma=ru^\theta$ of an axisymmetric strong solution. For divergence-free initial data in $H^2(\R^3)$ with bounded initial circulation, Li, Liu and Zhang \cite{LLZcirc} prove continuation under the bound $|\Gamma|\le A(\log(1/r))^{-\gamma}$ for small $r$, uniformly in $z$ and in time near the maximal time, when $\gamma>1/4$ or when $\gamma=1/4$ and $A$ is sufficiently small. The local tests below concern fluctuations about the angular mean. For an axisymmetric velocity these fluctuations vanish even when the circulation is nonzero.
\par\endgroup

On $Q_R=B_R(x_0)\times I_R$, $I_R=(t_0-R^2,t_0)$, let $p_R$ be the ball mean and set
\[
 \begin{aligned}
 A(R)&=R^{-1}\operatorname{ess\,sup}_{I_R}\int_{B_R}|u|^2\dd x,
 &X(R)&=A(R)+R^{-1}\int_{Q_R}|\nabla u|^2\dx,\\
 C_3(R)&=R^{-2}\int_{Q_R}|u|^3\dx,
 &D_p(R)&=R^{-2}\int_{Q_R}|p-p_R|^{3/2}\dx .
 \end{aligned}
\]
We use suitable solutions in the local energy class with $p\in L^{3/2}_{\rm loc}$ and the local energy inequality up to the top time. The critical $L^\infty_t{\dot B}^{-1}_{\infty,\infty}$ norm is
\begin{equation}\label{eq:thermal}
 \mathcal B(u)=\operatorname*{ess\,sup}_{t<0}\sup_{s>0}
      \sqrt{s}\,\|\e^{s\Delta}u(\cdot,t)\|_\infty .
\end{equation}

\begin{lemma}\label{lem:allscales}
A bounded weak solution on $Q_-$ with $B=\mathcal B(u)<\infty$ admits a pressure making it suitable, with a universal bound
\begin{equation}\label{eq:allscales}
 \sup_{x_0,\,t_0\le0,\,R>0}(X+C_3+D_p)(R)\le C_*(B^2+B^6).
\end{equation}
\end{lemma}

\begin{proof}
For $U_*=\|u\|_\infty$ take $p=\sum_{i,j}\mathcal R_i\mathcal R_j(u_i u_j)$ using spatial Riesz transforms, modulo time functions. Then $\|p\|_{L^\infty_t\mathrm{BMO}_x}\le C U_*^2$. Fix the mean on $B_1$ to be zero. The momentum residual tested in time is curl free and divergence free, hence harmonic. A radial smooth unit-mass bump $\chi_L=L^{-3}\chi(\cdot/L)$ preserves it. By \eqref{eq:thermal},
\[
 \chi_L*u=\chi_L*\e^{L^2\Delta}u-
 \int_0^{L^2}\Delta\chi_L*\e^{s\Delta}u\dd s=O(B/L).
\]
Thus the time derivative vanishes after averaging as $L\to\infty$. The other terms are $O(U_*/L^2+U_*^2/L)$ after subtracting a pressure mean. This proves the equation. John--Nirenberg gives $u\otimes u+pI\in L^2_{\rm loc}$. Testing the mollified equation against the mollified velocity times a squared cutoff first gives $\nabla u\in L^2_{\rm loc}$, then the energy equality by strong convergence. The cutoff estimate is
\begin{equation}\label{eq:caccsix}
 X(R)\le C(C_3^{2/3}+C_3+D_p)(2R)\le C(U_*^2R^2+U_*^3R^3).
\end{equation}
Local interpolation \cite[Lemma~2.4]{SZhou} and a pressure decomposition give
\begin{equation}\label{eq:sixinterp}
 C_3(R)\le C B^{3/2}X(2R)^{3/4},
\end{equation}
\begin{equation}\label{eq:annularp}
 D_p(R)^{2/3}\le C\sum_{k\ge0}2^{-5k/3}C_3(2^{k+1}R)^{2/3}.
\end{equation}
Indeed, use $L^{3/2}$ boundedness on the tensor cut off to $B_{2R}$. On $B_{2L}\setminus B_L$, $L=2^kR$, $k\ge1$, subtract the kernel at $x_0$. The shell contributes at most $CRL^{-4}\int_{B_{2L}}|u|^2\dd x$ pointwise. Taking $R^{-4/3}$ times its $L^{3/2}(Q_R)$ norm and enlarging the time interval gives the factor $(R/L)^{5/3}$.

For $\varepsilon>0$ put $W_R=1+\varepsilon R$ and $T=\sup X(R)/W_R^3$ over the cylinders in \eqref{eq:allscales}. This is finite by \eqref{eq:caccsix}. Equations \eqref{eq:sixinterp} and \eqref{eq:annularp} give
\[
 (C_3^{2/3}+D_p^{2/3})(R)\le C B T^{1/2}W_R^{3/2}
             \sum_{k\ge0}2^{-k/6}.
\]
Hence $T\le C(BT^{1/2}+B^{3/2}T^{3/4})$ by \eqref{eq:caccsix}. Young's inequality and $\varepsilon\downarrow0$ give \eqref{eq:allscales}.
\end{proof}

Let $P_0u$ be the angular mean in the rotating frame, returned to Cartesian coordinates. A bounded rotation-invariant region $D$ is active if $\int_D|u-P_0u|^2\dx>0$. On such a region write $Y_{D,h}$ for \eqref{eq:Ynorm} with $r\dd r\dd z\dd t$ on its circle parameters. Set $\tau_N=2\cos(\pi/(2N))$.

\begin{theorem}\label{thm:besov}
For every $M>0$ there exists an integer $N_0(M)\ge66$ with the following property. A bounded weak solution $u$ on $Q_-$ with $\mathcal B(u)\le M$ vanishes if for some integer $N\ge N_0(M)$ we have, on almost every active circle,
\begin{equation}\label{eq:besovj}
 J(X_{u,\pi/N})=J(X_{u,\pi/N}^*)>\tau_N.
\end{equation}
The non-strict bound also suffices if the active set is null or strict inequality holds on a subset of positive measure.
\end{theorem}

\begingroup
Two estimates help interpret the bound on $\mathcal B(u)$. Under \eqref{eq:decay}, convolution of $C/r$ with the heat kernel gives $\mathcal B(u)\le C\sqrt{\pi}/2$. The BMO stream function in \cite[Theorem~1.2]{LeiZ} gives another sufficient condition. Indeed, if $u=\nabla\times H$, then
\[
 \mathcal B(u)\le C_0\operatorname*{ess\,sup}_{t<0}\|H(\cdot,t)\|_{\mathrm{BMO}} .
\]
To see this, subtract the mean of $H$ on $B_{\sqrt{s}}(x)$ in the convolution with the differentiated heat kernel. The mean oscillation relative to this constant on $B_{2^k\sqrt{s}}(x)$ grows at most linearly in $k$, and the Gaussian decay makes the sum over annuli finite.
\par\endgroup

Allow the shift to vary over the boxes ($R=2^m$, $m,k\in\Z$, $j=0,1,\ldots$)
\begin{equation}\label{eq:boxes}
 D_{R,k,j}=\{r<R,\ kR<z<(k+1)R,\ -(j+1)R^2<t<-jR^2\}.
\end{equation}
For a fixed integer $n\ge66$, require on each active box $D$ that
\begin{equation}\label{eq:boxj}
 J(Y_{D,\pi/N_D})\ge\tau_{N_D}\qquad\text{for some integer }N_D\ge n .
\end{equation}

\begin{lemma}\label{lem:offaxis}
Under the solution and norm assumptions of Theorem~\ref{thm:besov}, condition \eqref{eq:boxj} with $n\ge n_1(M)$ implies $r|u|\le L(M)$ almost everywhere.
\end{lemma}

\begin{proof}
The frame change shifts each frequency by at most one. By \eqref{eq:tail}, angular Poincar\'e in Cartesian components and \eqref{eq:allscales} on an enclosing cylinder of radius $2R$,
\begin{equation}\label{eq:boxhigh}
 \int_D|P_{\ge2}u|^2\dx\le 2\int_D|P_{\ge n-1}u|^2\dx
 \le\frac{2R^2}{(n-2)^2}\int_D|\nabla u|^2\dx
 \le\frac{C(M)R^3}{(n-2)^2}.
\end{equation}
If the claimed pointwise bound failed, we could take $n_i\to\infty$ and, after rotation, parabolic Lebesgue points $(r_i e_1+z_i e_3,t_i)$ with $r_i|u_i|\to\infty$. Set $v_i(y,s)=r_i u_i(z_i e_3+r_i y,t_i+r_i^2s)$. Up to null sets, the original region corresponding to $Q_4$ lies in $O(1)$ boxes of size $4r_i\le R<8r_i$. Summing \eqref{eq:boxhigh} and dividing by $r_i^3$ gives $P_{\ge2}v_i\to0$ in $L^2(Q_4)$.

By \eqref{eq:allscales} and \cite[Lemma~2.2]{AB}, after normalizing pressure means, a subsequence converges strongly in $L^3(Q_3)$ to a suitable limit $v$ with modes $0,\pm1$ only. Near $(e_1,0)$ their coefficients $d_k(r,z,s)$ lie in $L^\infty_s L^2_{r,z}\cap L^2_s H^1_{r,z}$, hence in $L^4$ by the two-dimensional energy embedding. The cylinder $Q_\rho(e_1,0)$ has aperture $O(\rho)$ and projects to $G_\rho$ of $(r,z,s)$-volume $O(\rho^4)$. Hence
\[
 C_{3,v}(\rho)\le C\rho^{-1}\sum_{|k|\le1}\int_{G_\rho}|d_k|^3
 \le C\sum_{|k|\le1}\|d_k\|_{L^4(G_\rho)}^3\longrightarrow0 .
\]

To control the pressure, write $q_i$ for the pressure of $v_i$ and $D_i=D_{q_i}$. In this argument the balls and cylinders are centred at $e_1$ and $(e_1,0)$, respectively. For $0<\rho<1/2$ and almost every time, decompose $q_i=a_i+b_i$ as in the proof of \cite[Proposition~2.3]{AB}, with
\[
 a_i=\sum_{j,k=1}^3\mathcal R_j\mathcal R_k
       (\mathbf 1_{B_\rho}v_i^j v_i^k),
 \qquad
 \rho^{-2}\int_{Q_\rho}|a_i|^{3/2}\dx\le C C_{3,v_i}(\rho).
\]
Here $\mathcal R_j$ are the spatial Riesz transforms, and the estimate follows from their $L^{3/2}$ boundedness. The pressure equation makes $b_i$ harmonic in $B_\rho$. For $0<\sigma<1/4$, the interior mean value estimate applied to $b_i-(b_i)_\rho$ gives
\[
 \int_{B_{\sigma\rho}}|b_i-(b_i)_{\sigma\rho}|^{3/2}\dd x
 \le C\sigma^3\int_{B_\rho}|b_i-(b_i)_\rho|^{3/2}\dd x .
\]
Integrating over $I_{\sigma\rho}$, dividing by $(\sigma\rho)^2$ and using the bound on $a_i$, we obtain
\[
 D_i(\sigma\rho)\le C\sigma D_i(\rho)+C\sigma^{-2} C_{3,v_i}(\rho).
\]
Since $C_{3,v_i}(\sigma\rho)\le\sigma^{-2}C_{3,v_i}(\rho)$, we can make $C_{3,v_i}(\sigma\rho)+D_i(\sigma\rho)$ smaller than the $\varepsilon$-regularity threshold. First choose $\sigma$ small using \eqref{eq:allscales}, then $\rho$ small using $C_{3,v}(\rho)\to0$, and finally $i$ large using strong $L^3$ convergence. The resulting uniform bound in $Q_{\sigma\rho/2}(e_1,0)$ contradicts $|v_i(e_1,0)|\to\infty$ by one-sided Lebesgue differentiation.
\end{proof}

\begin{proposition}\label{prop:dyadic}
Under the hypotheses of Lemma~\ref{lem:offaxis} with $n$ large enough in terms of $M$, only modes $0,\pm1$ remain. If at least one box is active, require strictness in \eqref{eq:boxj} on one such box. Then $u=0$.
\end{proposition}

\begin{proof}
{In this proof $V$ denotes the weight in \eqref{eq:V}.} Multiply the first inequality in \eqref{eq:boxhigh} by $\omega_D=R^{-1}(1+R+|k|R+\sqrt j\,R)^{-4}$ and sum. Almost every point belongs to one box per dyadic $R>r$. There the bracket is comparable to $1+R+|z|+\sqrt{-t}$, so the first such scale dominates and $\sum_D\omega_D\mathbf{1}_D\asymp V/r^2$ by \eqref{eq:V}. Put $g=P_{\ge n-1}u$, $b=u-P_{\ge2}u$, $Z=\|g/r\|_V$ and $X=\|\nabla g\|_V$. Thus $\|(u-b)/r\|_V\le CZ$. Since $|b|\le3L(M)/r$ and $b\otimes b$ has degree at most two,
\[
 F=P_{\ge n-1}((u-b)\otimes u+b\otimes(u-b)),\qquad
 \|F\|_V\le CL(M)Z .
\]
For $m=n-2$ Lemma~\ref{lem:pressure} gives $\|p_g\|_V\le m\|F\|_V/(m-5)$. Keeping $F$ intact in the cutoff test of Lemma~\ref{lem:energy} gives
\[
 X^2\le32Z^2+5ZX+\|F\|_V(X+5Z)+5\|p_g\|_V Z,\qquad mZ\le X .
\]
For large $m$ the right side is at most $X^2/2$. Hence $g=0$ and \eqref{eq:boxhigh} removes all modes of order at least two. A surviving first harmonic gives equality on every active box by \eqref{eq:aggregate}. The strict test excludes it, and \cite[Theorem~5.3]{KNSS} now gives $u=0$.
\end{proof}

\begin{proof}[Proof of Theorem~\ref{thm:besov}]
Take $N_D=N$ in Proposition~\ref{prop:dyadic}. Formula \eqref{eq:aggregate} gives \eqref{eq:boxj}, strictly on some box if the strict set has positive measure, since the cover is countable up to null sets.
\end{proof}

We next work on $Q_R$ centred at $(0,0)$. Write $\partial_\theta=x_1\partial_2-x_2\partial_1$ in Cartesian components and let $\Pi_N$ retain the nonzero multiples of $N$ in the rotating frame.

\begin{proposition}\label{prop:resonance}
For $u\in L^2(I_R;H^1(B_R))$ on an active $Q_R$ put $J_R=J(Y_{Q_R,\pi/N})$. For integers $N\ge4$ and $\|\cdot\|_2$ on $Q_R$,
\begin{equation}\label{eq:resonance}
 \frac{(J_R^2-\tau_N^2)_+}{4-\tau_N^2}\|u-P_0u\|_2^2
 \le\|\Pi_Nu\|_2^2
 \le\frac{\|\partial_\theta u\|_2^2}{(N-1)^2}
 \le\frac{R^2\|\nabla u\|_2^2}{(N-1)^2}.
\end{equation}
The middle inequality is sharp even for smooth local solutions.
\end{proposition}

\begin{proof}
Outside $N\Z$, $|\cos(k\pi/N)|\le c=\cos(\pi/N)$. Subtract $ce$ from the absolute correlation in \eqref{eq:parseval} and use \eqref{eq:aggregate} with $4-\tau_N^2=2(1-c)$. The projection commutes with $\partial_\theta$ and retains Cartesian orders at least $N-1$, so angular Poincar\'e and $r\le R$ finish the estimate. For $\zeta=x_1+\ii x_2$ the potential flow $u=\nabla\operatorname{Re}(\zeta^N/N)$, $p=-|u|^2/2$ has cylindrical order $N$ and Cartesian order $N-1$, attaining equality in the middle step.
\end{proof}

Write $A_0=A_{P_0u}$. Fix $K>0$. If $Q_{R/2}$ is inactive the local test is automatic. Otherwise require, for some integer $N\ge4$,
\begin{equation}\label{eq:onetest}
 J(Y_{Q_{R/2},\pi/N})^2\ge\tau_N^2+K/N^4.
\end{equation}

\begin{theorem}\label{thm:onelocal}
Given $M>0$ there exist $K,C>0$, $0<\delta<1/2$ such that every suitable weak solution in $Q_R$ satisfying \eqref{eq:onetest} and
\begin{equation}\label{eq:meanbound}
 C_3(R)+D_p(R)\le M,\qquad \sup_{0<\rho<R/2} A_0(\rho)\le M
\end{equation}
obeys the regularity estimate
\begin{equation}\label{eq:regbound}
 R\|u\|_{L^\infty(Q_{\delta R})}\le C .
\end{equation}
\end{theorem}

\begin{proof}
Scale to $R=1$. Use \eqref{eq:resonance}, $4-\tau_N^2\le\pi^2/N^2$ and the first inequality in \eqref{eq:caccsix} to obtain
\begin{equation}\label{eq:L2small}
 \int_{Q_{1/2}}|u-P_0u|^2\dx
 \le\frac{\pi^2N^2}{4K(N-1)^2}\int_{Q_{1/2}}|\nabla u|^2\dx
 \le\frac{C(M)}{K}.
\end{equation}
Suppose the assertion fails. For $i\ge4$ take $K=C=i$ and $\delta=1/i$. Choose suitable solutions $(u_i,p_i)$ violating \eqref{eq:regbound} and subtract the spatial mean of each pressure on $B_1$ at each time. The first bound in \eqref{eq:meanbound} gives uniform $L^3(Q_1)$ and $L^{3/2}(Q_1)$ bounds for $u_i$ and $p_i$, respectively. The local energy inequality gives uniform energy bounds on $Q_{3/4}$. By \cite[Lemma~2.2]{AB}, a subsequence converges to a suitable solution $(v,q)$ on $Q_{1/2}$, with $u_i\to v$ strongly in $L^3$ and $p_i\rightharpoonup q$ weakly in $L^{3/2}$. For every fixed $0<\rho<1/2$ and all $i>1/\rho$,
\[
 \|u_i\|_{L^\infty(Q_\rho)}
 \ge \|u_i\|_{L^\infty(Q_{1/i})}>i.
\]
Thus the persistence result of \cite[Proposition~2.3]{AB} implies that the origin is singular for $v$. On the other hand, strong $L^2$ convergence and \eqref{eq:L2small} give $v=P_0v$ since $P_0$ is an orthogonal projection. The pressure is axisymmetric as well. Its difference under a rotation has zero spatial gradient and zero ball mean.

The second bound in \eqref{eq:meanbound} enters at this point. Weak star lower semicontinuity for the angular means in $L^\infty_t L^2_x$ gives $A_v(\rho)\le M$ for every $\rho<1/2$. The singularity is therefore of Type I, excluded by \cite[Definition~1.7 and Theorem~2.1]{Ser}. Balls and spatial cylinders are interchangeable here by inclusions at comparable radii.
\end{proof}

\begingroup
The weighted kinetic energy in \cite[Theorem~1.2]{SZaj} controls the second quantity in \eqref{eq:meanbound}. Indeed, angular averaging is an $L^2$ contraction and $r\le\rho$ on $B_\rho$, so
\[
 \sup_{0<\rho<R/2} A_0(\rho)
 \le \operatorname*{ess\,sup}_{t\in I_R}
       \int_{B_R}\frac{|u(x,t)|^2}{r}\dd x .
\]
Theorem~\ref{thm:onelocal} also requires $C_3(R)+D_p(R)\le M$ and, on an active cylinder, the angular bound \eqref{eq:onetest}.
\par\endgroup

\begin{corollary}\label{cor:large}
For each $M>0$ there exists $K_*(M)>0$ such that every bounded weak solution on $Q_-$ with $\mathcal B(u)\le M$ vanishes if \eqref{eq:onetest} {holds with $K=K_*(M)$ and $Q_{R_i}$ in place of $Q_{R/2}$ for a sequence $R_i\to\infty$. On inactive cylinders the test is automatic.} The integers $N_i$ may vary.
\end{corollary}

\begin{proof}
Take $R=2R_i$. Lemma~\ref{lem:allscales} and angular contraction give \eqref{eq:meanbound} uniformly. With the corresponding $K_*$, \eqref{eq:regbound} bounds $|u|$ by $C/(2R_i)$ on $Q_{2\delta R_i}$. Let $i\to\infty$.
\end{proof}

Write $b=(P_0u)^r e_r+(P_0u)^z e_3$ for the meridional mean and $w_u=u-P_0u$.

\begin{theorem}\label{thm:two}
Theorem~\ref{thm:onelocal} remains valid, with constants depending only on $M$, if the second bound in \eqref{eq:meanbound} is replaced by either of
\begin{equation}\label{eq:partial}
 \|\sqrt{-t}\,b\|_{L^\infty(Q_{R/2})}\le M
 \qquad\text{or}\qquad \|r b\|_{L^\infty(Q_{R/2})}\le M .
\end{equation}
\end{theorem}

\begin{proof}
The singular axisymmetric limit constructed above inherits one alternative by strong convergence after passage to a subsequence. The first contradicts \cite[Theorem~1.1]{SS}. In the second, \cite[Eq.~(2.9)]{Ser} bounds $r|v^\theta|$ locally before any Type I assumption, hence $|v|\le C/r$. Take $s=9/5$, $l=8$. Since $\int_{B_\rho(y)}r^{-s}\dd x\le C_s\rho^{3-s}$ uniformly in $y$, every interior cylinder satisfies
\[
 \rho^{1-3/s-2/l}\|v\|_{L^l_t L^s_x(Q_\rho(y,a))}\le C' .
\]
As $3/s+2/l=23/12<2$, \cite[Lemma~2.6]{AB} gives Type I bounds. Again \cite[Theorem~2.1]{Ser} excludes the singularity.
\end{proof}

\begin{corollary}\label{cor:weak}
Assume $u\in L^3(Q_R)$, $p\in L^{3/2}(Q_R)$ satisfy \eqref{eq:NS} in distributions, $C_3(R)+D_p(R)\le M$ and \eqref{eq:partial}. In $Q_{R/2}$ below time zero suppose $w_u$ is locally bounded in the time-weighted case, or $u$ in the radial case. Then \eqref{eq:onetest} {with testing cylinder $Q_{R/4}$ in place of $Q_{R/2}$ (automatically satisfied on an inactive cylinder)} implies \eqref{eq:regbound} with constants depending only on $M$.
\end{corollary}

\begin{proof}
In the first case $b$ is locally bounded before time zero. Let $S$ reflect $x_2$ and act on every tensor index as well. Then $\mathcal P=(I-S)P_0/2$ extracts the mean swirl $q=\mathcal Pu$, kills scalars and commutes with gradient and divergence across ranks. Reflection parity and $P_0 w_u=0$ give
\[
 (\partial_t-\Delta)q=-\dv(b\otimes q+q\otimes b+\mathcal P(w_u\otimes w_u)).
\]
On compact rotation-invariant subcylinders the tensor is in $L^3$. Cut it off and subtract its heat potential, leaving a caloric remainder locally. The heat kernel gradient lies in space-time $L^{6/5}$ on finite time intervals. Young's inequality gives $q\in L^6$ locally and a second application gives $q\in L^\infty$ locally.

In either case test the mollified equation by $\chi^2 u_\varepsilon$ on compact subcylinders below zero. Incompressibility leaves only $p_\varepsilon u_\varepsilon\cdot\nabla\chi^2$ from the pressure, controlled by $L^{3/2}$ and $L^3$. Local boundedness gives $u\otimes u\in L^2_{\rm loc}$, hence the gradient bound and energy equality as in Lemma~\ref{lem:allscales}. Exhaustion up to zero using the outer integrals gives uniform energy control on $Q_{3R/8}$. This suffices for \eqref{eq:L2small} and compactness on $Q_{R/4}$ after rescaling. The proof of Theorem~\ref{thm:two} now applies.
\end{proof}

\begingroup
For an axisymmetric velocity, $b$ is the meridional velocity and $w_u=0$. The two bounds in \eqref{eq:partial} then take the form used in \cite[Theorems~1.1 and~1.2]{SS}. In the radial case, both \cite[Theorem~1.2]{SS} and Corollary~\ref{cor:weak} assume boundedness on earlier subcylinders. The next example illustrates the local test on a solution with no nontrivial rotational symmetry about the chosen axis.
\par\endgroup

\begin{example}\label{ex:localharm}
For fixed $a\ne0$ and $\zeta=x_1+\ii x_2$, take on $Q_1$
\[
 u_N=\left[a+N^{-1}\operatorname{Re}
   \left(\zeta^{2N}+\tfrac12\zeta^{2N+1}\right)\right]e_3,\qquad p_N=0 .
\]
This stationary shear is harmonic with zero convection and mean $ae_3$. The coprime orders $2N,2N+1$ exclude every nonidentity rotation about the axis. Their energies have ratio $1:r^2/4$, so \eqref{eq:parseval} gives
\[
 J(X_{u_N,\pi/N})^2-\tau_N^2
 =\frac{4}{4+r^2}(4-\tau_N^2)\ge\tfrac45(4-\tau_N^2)\qquad(0<r\le1).
\]
By \eqref{eq:aggregate} the same bound holds on active concentric subcylinders. The outer and mean bounds are uniform in $N$, so Theorems~\ref{thm:onelocal} and~\ref{thm:two} apply for large $N$. Polynomial growth precludes a global bounded example.
\end{example}

\begin{example}\label{ex:excess}
For nonzero $\phi\in C_c^\infty((1/8,1/4))$ take $f_N=\phi(r)(\cos\theta+N^{-1}\cos(2N\theta))e_3$ on $Q_{1/2}$. These divergence-free fields have zero mean, bounded $L^2_tH^1_x$ norms and $L^2$ norms bounded below. Orthogonality gives
\[
 J(Y_{Q_{1/2},\pi/N})^2-\tau_N^2
   =\frac{4-\tau_N^2}{N^2+1}\sim\pi^2 N^{-4}.
\]
Replacing $N^{-1}$ by $a_N/N$, $0<a_N\to0$, gives excess $o(N^{-4})$ with the same obstruction. Thus the coefficient in \eqref{eq:onetest} matters for \eqref{eq:L2small}. This example concerns the energy argument alone and does not establish a sharp PDE threshold.
\end{example}

We conclude with an application of the velocity direction criterion of Lei, Ren and Tian \cite[Proposition~6.1]{LRT}. Under the angular condition \eqref{eq:onetest}, we impose their direction constraint on the angular mean $\bar u=P_0u$, allowing an exceptional set of small space-time measure. For $L>0$, $0<\delta<1$ and a vector field $b$ on $Q_{1/2}$, write
\[
 E(b)=\bigl\{(x,t)\in Q_{1/2}: |b(x,t)|>L,\quad
 |b(x,t)\cdot e_3|>(1-\delta)|b(x,t)|\bigr\}.
\]

\begin{theorem}\label{thm:mean-direction}
Fix $M,L>0$ and $0<\delta<1$. There exist $K,C>0$, $0<\varepsilon<1$ and $0<\rho<1/2$ depending only on these data. Suppose that $(u,p)$ is a suitable weak solution in $Q_1$ with
\begin{equation}\label{eq:mean-direction}
 C_3(1)+D_p(1)\le M,\qquad
 \frac{|E(\bar u)|}{|Q_{1/2}|}\le\varepsilon .
\end{equation}
If $Q_{1/2}$ is active, suppose also that for some integer $N\ge4$,
\[
 J(Y_{Q_{1/2},\pi/N})^2
 \ge 4\cos^2\!\left(\frac{\pi}{2N}\right)+\frac{K}{N^4}.
\]
Then $\|u\|_{L^\infty(Q_\rho)}\le C$.
\end{theorem}

\begin{proof}
We follow the proof of Theorem~\ref{thm:onelocal}. Fix $M,L,\delta$ and suppose the assertion fails. For each $i\ge4$ choose a counterexample $(u_i,p_i)$ with $K=C=i$ and $\rho=\varepsilon=1/i$. Writing $\bar u_i=P_0u_i$, we obtain from \eqref{eq:L2small} and \eqref{eq:mean-direction}
\[
 \int_{Q_{1/2}}|u_i-\bar u_i|^2\dx\le\frac{C(M)}{i},
 \qquad |E(\bar u_i)|\le\frac{|Q_{1/2}|}{i}.
\]
After subtracting the spatial mean of each pressure on $B_1$ at each time, we apply \cite[Lemma~2.2]{AB}. Along a subsequence, $u_i\to v$ strongly in $L^3(Q_{1/2})$ and $p_i\rightharpoonup q$ weakly in $L^{3/2}(Q_{1/2})$, where $(v,q)$ is a suitable weak solution. For each $0<s<1/2$ and all $i>1/s$,
\[
 \|u_i\|_{L^\infty(Q_s)}\ge\|u_i\|_{L^\infty(Q_{1/i})}>i .
\]
Thus $v$ is singular at the origin by \cite[Proposition~2.3]{AB}.

By \eqref{eq:L2small} and strong $L^2$ convergence, $\bar u_i\to v$ in $L^2(Q_{1/2})$. Since $P_0$ is an orthogonal projection, $v=P_0v$. The pressure $q$ is also axisymmetric, as in the proof of Theorem~\ref{thm:onelocal}. Passing to a further subsequence, we have $\bar u_i\to v$ almost everywhere. Both inequalities defining $E$ are strict, so almost every point of $E(v)$ belongs to $E(\bar u_i)$ for all sufficiently large $i$. Fatou's lemma gives
\[
 |E(v)|\le\liminf_{i\to\infty}|E(\bar u_i)|=0.
\]
Consequently $|v\cdot e_3|\le(1-\delta)|v|$ almost everywhere on $\{|v|>L\}\cap Q_{1/2}$. To fit the cylindrical domain of \cite[Proposition~6.1]{LRT}, take $a=1/4$. For $x_1^2+x_2^2<1$, $|x_3|<1$ and $-1<t<0$, we have $(ax,a^2t)\in Q_{1/2}$. Applying that proposition to $a v(ax,a^2t)$ with threshold $aL$ yields regularity at the origin, a contradiction.
\end{proof}

\begin{comparison}
When $|E(\bar u)|=0$, the direction constraint holds almost everywhere on $\{|\bar u|>L\}\cap Q_{1/2}$. If $u$ is also axisymmetric, then $\bar u=u$, the angular test is automatic and regularity at the origin follows directly from \cite[Proposition~6.1]{LRT}. For a small exceptional set of positive measure, we use that proposition only for the axisymmetric limit.
\end{comparison}

\begin{comparison}
The double cone condition on vorticity in \cite[Theorem~1.1]{LRT} also has a simple expression in the notation of Proposition~\ref{prop:plane}. At a regular point where $|\omega|$ exceeds the threshold in that theorem, put $\xi=\omega/|\omega|$, with $\omega=\nabla\times u$. For a fixed unit vector $d$ and $0<\eta<1$,
\[
 |\xi\times d|\le 1-\eta
 \quad\Longleftrightarrow\quad
 J(X_{|\xi\cdot d|})\ge\sqrt{2+2\sqrt{2\eta-\eta^2}} .
\]
This follows from $|\xi\times d|^2=1-|\xi\cdot d|^2$. The plane here depends on a single vorticity direction. The angular test in Theorem~\ref{thm:mean-direction} compares velocity fluctuations over a cylinder.
\end{comparison}

\begingroup
\section{Gowers uniformity norms and the James constant}\label{sec:gowers}

We return to arbitrary $\nu>0$. In Theorem~\ref{thm:multi-mixthm}(i), a near-maximal mixed box norm concentrates most of the energy in one horizontal frequency class. The James bound places this class in a band that excludes all pairwise sums of its frequencies. The projection thus retains the main part of the velocity and removes its self-interaction. Proposition~\ref{prop:modulation} shows how modulation can destroy this cancellation without changing the box norm.

For background on near extremizers see Eisner and Tao \cite{ET}. Herr and Kwak \cite{HK} use Gowers uniformity norms in their work on the periodic nonlinear Schr\"odinger equation. Here the $U^2$ estimates follow from the Fourier identity below.

\subsection{Near extremizers and Fourier concentration}

On a nonzero circle write $M=\|U\|_\infty$, $E=E_U=\|U\|_2^2$ and $\widetilde J_h=J(\widetilde X_{u,h})$. All norms with a numerical subscript in this section use normalized angular measure. In the frame \eqref{eq:frame} set
\[
 f=\frac{U_1+\ii U_2}{M},\qquad
 \delta_2=1-\|f\|_{U^2}^4,\qquad \delta_3=1-\|f\|_{U^3}^8,
\]
where
\[
 \|f\|_{U^2}^4=\sum_{k\in\Z}|\widehat f(k)|^4,\qquad
 \|f\|_{U^3}^8=\int_\T\|(T_sf)\overline f\|_{U^2}^4\,\frac{\dd s}{2\pi}.
\]
Normalizing by the speed of the full vector field lets us control the energy outside the selected pair of components.

\begin{lemma}\label{lem:gjchar}
If $|f|\le1$ and $\delta_3<1/50$, then $\delta_2\le\delta_3$. For either $j\in\{2,3\}$ with $\delta=\delta_j<1/50$, there is an $n\in\Z$ such that $p=|\widehat f(n)|^2$ satisfies
\begin{equation}\label{eq:gjmass}
 p\ge1-\delta,\qquad 2p(1-p)\le\delta .
\end{equation}
\end{lemma}

\begin{proof}
Write $\epsilon=\delta_3$ and $b_s=(T_sf)\overline f$. Since $\|b_s\|_{U^2}^4\le\|b_s\|_2^2$, averaging gives $\|f\|_2^4\ge1-\epsilon$. The set of shifts with $\|b_s\|_{U^2}^4\ge1-2\epsilon$ has measure greater than $1/2$. Indeed, on the complement the deficit strictly exceeds twice its average, and for $\epsilon=0$ the assertion holds almost everywhere. For each such shift,
$\max_k|\widehat b_s(k)|^2\ge\|b_s\|_{U^2}^4$. Thus $b_s$ lies within $2\sqrt\epsilon$ in $L^2$ of a character times a constant of modulus one.

Every $s$ is a difference $k-l$ of two shifts in this set, since two translates of the set intersect. The identity $b_k\overline{b_l}=|f|^2T_l b_s$ and $\|1-|f|^2\|_2\le\sqrt\epsilon$ put every $b_s$ within $5\sqrt\epsilon<1/\sqrt2$ of a character up to phase. Distinct frequencies give distance $\sqrt2$ for all phases. Continuity of $s\mapsto b_s$ in $L^2$ and connectedness of $\T$ therefore make the nearest frequency constant. It is zero at $s=0$, since $b_0=|f|^2$. It follows that
\[
 \|f\|_{U^3}^8\le\int_\T|\widehat b_s(0)|^2\,\frac{\dd s}{2\pi}
 =\sum_k|\widehat f(k)|^4 .
\]
Choosing a largest Fourier coefficient of $f$ now gives
$1-\delta\le\|f\|_{U^2}^4\le\min\{p,p^2+(1-p)^2\}$ by Parseval.
\end{proof}

\subsection{Sharp estimates for the projected quadratic stress}\label{sec:gjsingle}

For an integer $N\ge66$ and $h=\pi/N$, let $P_N$ denote the orthogonal projection in the rotating frame onto
\[
 S_N=\{k\in\Z:|\cos(kh)|<1/2\}.
\]
For a matrix $A$, write $A^0=A-(\tr A)I/3$ and use the Frobenius norm. Set
$\mathcal F_N(U)=\|P_N((U\otimes U)^0)\|_2$.

\begin{proposition}\label{prop:gjstress}
Let $\delta=\delta_j<1/50$ for $j=2$ or $3$. If $|3-\widetilde J_h^2|\le0.47$, then
\begin{equation}\label{eq:gjsplit}
 \|P_NU\|_2^2\ge(1-\delta)M^2,\qquad
 \mathcal F_N(U)\le M^2\sqrt{\frac{\delta}{1-\delta}} .
\end{equation}
As $\delta_j\downarrow0$, uniformly in $N$ and $U$,
\begin{equation}\label{eq:gjsharp}
 \frac{\mathcal F_N(U)}{M\|U\|_2}
 \le (C_j+O(\delta_j))\sqrt{\delta_j},\qquad C_2=1,\quad C_3=1/\sqrt2 .
\end{equation}
Both leading constants are optimal for this angular estimate.
\end{proposition}

\begin{proof}
Take $n,p$ from Lemma~\ref{lem:gjchar}, put $d=1-p$, and write $\widehat f(n)=\sqrt p\,\e^{\ii\alpha}$. Define
\[
 a=U/M,\qquad v=(\cos(n\theta+\alpha),\sin(n\theta+\alpha),0).
\]
In the first two coordinates, identified with $\mathbb C$, $\sqrt p\,v$ is the orthogonal projection of $a$ onto the complex mode $n$. This plane and its orthogonal complement are translation invariant. The remainder has squared norm $E_U/M^2-p$, so \eqref{eq:Jfull} yields
\begin{equation}\label{eq:gjloc}
 |3-\widetilde J_h^2-\cos(nh)|\le2(1-pM^2/E_U)\le2d\le\delta/p<1/49 .
\end{equation}
Thus $|\cos(nh)|<1/2$, giving $\|P_N U\|_2^2\ge pM^2$. Since $\cos(2nh)=2\cos^2(nh)-1<-1/2$, the projection removes all three possible frequencies $0,\pm2n$ of $v\otimes v$.

Writing $\tau=a\cdot v$ and using $|a|\le1$ gives
\[
 |(a\otimes a-v\otimes v)^0|^2
 =2(|a|^2-\tau^2)+\tfrac23(1-|a|^2)^2\le2(1-\tau^2).
\]
The angular mean of $\tau$ is $\sqrt p$. Consequently,
\begin{equation}\label{eq:gjerror}
 \|(a\otimes a-v\otimes v)^0\|_2^2\le2d\le\delta/p .
\end{equation}
Orthogonal projection proves \eqref{eq:gjsplit}.

For the asymptotics, the fourth powers away from $n$ sum to at most $d^2$, hence $\delta_2=2d+O(d^2)$. Multiplying $f$ by $\e^{-\ii(n\theta+\alpha)}$ preserves both Gowers norms and gives $\sqrt p+b$ with $b$ of mean zero, $\|b\|_2^2\le d$ and $\|b\|_\infty\le2$. For independent Haar variables $\theta,s_1,s_2,s_3$, the cube expansion of the defining integral reads
\[
 \|f\|_{U^3}^8=\mathbb E_{\theta,s}
 \prod_{\xi\in\{0,1\}^3}\mathcal C^{|\xi|}
 \big(\sqrt p+b(\theta+\xi\cdot s)\big),
\]
where $\mathcal C$ is complex conjugation. Any three distinct vertices are affinely independent. The map from $\T^4$ to their three arguments is therefore a surjective homomorphism, so these arguments are independent. Terms with one, two or three factors of $b$ or $\overline b$ vanish. In every remaining nonconstant term, select four factors. Cauchy--Schwarz between two disjoint pairs and independence within each pair give
\[
 \mathbb E|b_1 b_2 b_3 b_4|
 \le(\mathbb E|b_1b_2|^2)^{1/2}(\mathbb E|b_3b_4|^2)^{1/2}\le d^2 .
\]
Bounding any other factors by two gives $\|f\|_{U^3}^8=p^4+O(d^2)$, so $\delta_3=4d+O(d^2)$. Since $\mathcal F_N(U)^2/(M^2 E_U)\le2d/p$, this proves \eqref{eq:gjsharp}.

For sharpness take $N=66$ and $U_\varepsilon=(\cos25\theta,\sin25\theta,\varepsilon)$. The correlation tends to $\cos(25\pi/66)$, which lies in $(-0.47,0.47)$. Here $M^2=E_U=1+\varepsilon^2$, and
\[
 \delta_2=1-(1+\varepsilon^2)^{-2},\qquad
 \delta_3=1-(1+\varepsilon^2)^{-4}.
\]
Only the cross terms involving the third component survive projection. Thus $\mathcal F_{66}(U_\varepsilon)=\sqrt2|\varepsilon|$, and the quotient of the left side of \eqref{eq:gjsharp} by $\sqrt{\delta_j}$ tends to $C_j$.
\end{proof}

In fact \eqref{eq:gjloc} holds for all $h$ with the same $n$, even without the James hypothesis. Dividing by the sum of the two square roots gives
\[
 \sup_{h\in\T}\left|\Jt_h-\sqrt{3-\cos(nh)}\right|
 \le \frac{\delta}{2\sqrt2(1-\delta)} .
\]
At $h=\pi/N$, the model gives the same value for $n$ and $n+2N$. Even exact knowledge of $\Jt_h$ at one step leaves the projected stress undetermined. For $N=66$ write $c_k=\cos(kh)$ and $b^2=(c_{25}-c_{26})/(1-c_{25})$. The profiles $(\cos25\theta,\sin25\theta,0)$ and $(\cos26\theta,\sin26\theta,b)$ have correlation $c_{25}$ and projected stress norms $0$ and $\sqrt2|b|$, respectively.

\subsection{Liouville criteria near a single harmonic}

\begin{corollary}\label{thm:gj}
Let $u$ be a bounded weak solution of \eqref{eq:NS} on $Q_-$. Fix $j\in\{2,3\}$ and suppose $\delta=\delta_j<1/50$ on almost every nonzero circle. Either of the following tests on these circles implies $u=0$.
\begin{enumerate}
\item[\normalfont(i)] For a fixed integer $N\ge66$,
\[
 |3-\Jt_{\pi/N}^2|\le0.47,\qquad (rM/\nu)\sqrt\delta\le N/3-1 .
\]
\item[\normalfont(ii)] For a real $N\ge66$ that may depend on the circle,
\[
 \Jt_{\pi/N}\ge1.60,\qquad
 \frac{rM}{\nu}\left(\frac1N+\frac{\sqrt\delta}{20}\right)\le1 .
\]
\end{enumerate}
\end{corollary}
We deduce both tests from Theorem~\ref{thm:multi-mixthm} in Section~\ref{sec:box}.

\begin{example}\label{ex:gj}
Consider the angular profile $U=a(\cos25\theta,\sin25\theta,\tfrac1{20}\cos\theta)$ with $a>0$ chosen so that $rM/\nu=45$. Here
\[
 \delta_3=1-(400/401)^4<0.01,\qquad
 3-\widetilde J_h^2=\frac{\cos(25h)+\cos(h)/800}{1+1/800}.
\]
At $N=66$ we have $\Jt_h\simeq1.621$ and both tests of Corollary~\ref{thm:gj} hold. The correlation is positive for every $N\ge66$, so the $\sqrt3$ test fails on this profile. The smaller bound in (ii) comes with the additional concentration hypothesis.
\end{example}
\par\endgroup

\subsection{A sum-free band of angular frequencies}\label{sec:sumfree}

The proof of Proposition~\ref{prop:gjstress} separates a mode from its double. To separate many modes from all their pairwise sums, we use the full set $S_N$ from Section~\ref{sec:gjsingle}. For an integer $N\ge66$ and $h=\pi/N$, take residues in $[0,N)$. Then
\begin{equation}\label{eq:multi-band}
 S_N=\{k\in\Z:k\bmod N\in(N/3,2N/3)\},\qquad
 (S_N+S_N)\cap S_N=\varnothing .
\end{equation}
Indeed, the sum of two such residues lies in $(2N/3,4N/3)$ before reduction modulo $N$. For each nonzero profile write
\[
 E=E_U,\qquad p_k=\frac{|\widehat U(k)|^2}{E},\qquad
 \eta_N=\frac{\|(I-P_N)U\|_2^2}{E}=\sum_{k\notin S_N}p_k .
\]
Thus $p=(p_k)_{k\in\Z}$ is the distribution of angular energy. By \eqref{eq:Jfull},
\[
 c_U(s)=\sum_{k\in\Z}p_k\cos(ks)=3-\Jt_s^2 .
\]
When $\eta_N=0$, the projection removes the entire quadratic stress. The following estimate also controls the error when some energy lies outside $S_N$.

\begin{proposition}\label{prop:multi-leak}
For every bounded real vector profile and every integer $N\ge66$,
\begin{equation}\label{eq:multi-leakineq}
 \F_N(U)\le6M\|(I-P_N)U\|_2 .
\end{equation}
\end{proposition}
\begin{proof}
Write $P=P_N$, $W=(I-P)U$ and $L=\lfloor N/3\rfloor$. For each residue $a$ modulo $N$, let $Q_a$ be the projection onto that class. Products of classes have the sum of their residues, by covariance under the shift $2\pi/N$. In particular $P(PU\otimes PU)=0$. The projections are finite averages of shifts with complex coefficients.

Split $W=Z+T$ where
\[
 Z=\sum_{a=-L}^L(1-|a|/L)Q_aU,\qquad
 X=\sum_{a=1}^L(a/L)Q_aU,\qquad T=X+\overline X .
\]
Let $Y=\sum_{a=1}^{2L-1}(1-|a-L|/L)Q_aU$. Both $Z$ and $Y$ have sup norm at most $M$. The averaging kernel for $Z$ on the cyclic group is
$L^{-1}|\sum_{j=0}^{L-1}\exp(2\pi\ii j\ell/N)|^2$, of normalized mass one, and that for $Y$ differs by a phase. Moreover $\|Z\|_2,\|T\|_2\le\|W\|_2$ by their symbols, and $\|T\|_2=\sqrt2\|X\|_2$.

The real function $|X|^2$ has residues in $[-L+1,L-1]$. On $[-L+1,0]$ its coefficients agree with those of $Y\cdot\overline X$, because $(Y-X)\cdot\overline X$ has residues in $[1,2L-2]$, disjoint from that interval modulo $N$. By symmetry and orthogonality,
\[
 \|X\|_4^2\le\sqrt2\,\|Y\cdot\overline X\|_2
 \le \sqrt2\, M\|X\|_2 .
\]
In $T\otimes T$ the two products between $X$ and $\overline X$ are removed by $P$. Thus
$\|P(T\otimes T)\|_2\le2\|X\|_4^2\le2M\|T\|_2$.
Expanding $W\otimes W=Z\otimes W+T\otimes Z+T\otimes T$ gives
$\|P(W\otimes W)\|_2\le4M\|W\|_2$. Finally
\[
 P(U\otimes U)=P(U\otimes W+W\otimes U-W\otimes W).
\]
Taking the trace-free part is an orthogonal projection for the Frobenius norm. This proves \eqref{eq:multi-leakineq}.
\end{proof}

\begin{theorem}\label{thm:multi-bandpde}
Let $u$ be a bounded weak solution of \eqref{eq:NS} on $Q_-$ with $\nu>0$. Suppose there is an integer $N\ge66$ such that on almost every nonzero circle
\begin{equation}\label{eq:multi-scaleband}
 \eta_N<1,\qquad
 \frac{5rM}{\nu}\sqrt{\frac{\eta_N}{1-\eta_N}}\le N/3-1 .
\end{equation}
Then $u=0$ on $Q_-$. The same conclusion holds with any upper bound $D\ge\eta_N$ in place of $\eta_N$ in both inequalities.
\end{theorem}
\begin{proof}
Apply $P_N$ to \eqref{eq:NS} in the appropriate tensor ranks, set $g=P_Nu$, $F=P_N((u\otimes u)^0)$ and absorb the trace into the pressure. As in Section~\ref{sec:stress}, the same rotation average acts on every tensor index and commutes with the differential operators between the corresponding ranks. Since $|k|>N/3$ on $S_N$, conversion to Cartesian components and Parseval give
\[
 r\|\nabla g\|_2\ge (N/3-1)\sqrt{(1-\eta_N)E}.
\]
By \eqref{eq:multi-leakineq} and \eqref{eq:multi-scaleband}, $\|F\|_2\le(6/5)\nu\|\nabla g\|_2$, also on zero circles. The weight $V=(1+|x|^2-\nu t)^{-3}$ is rotation invariant. Lemma~\ref{lem:symstress} with $m=20$ gives
\begin{equation}\label{eq:multi-absorb}
 \nu\|\nabla g\|_V\le K_0\|F\|_V,\qquad K_0=0.665\sqrt{3/2}<0.815 .
\end{equation}
As $6K_0/5<1$, the gradient vanishes. The lower bound forces $E=0$ almost everywhere.
\end{proof}

\subsection{Consecutive harmonics and the Gowers \texorpdfstring{$U^2$}{U2} norm}\label{sec:many}

To test \eqref{eq:multi-scaleband} for many consecutive harmonics, put
$\G(U)=E^{-1}\sum_{j=1}^3\|U_j\|_{U^2(\T)}^2$.
Here $\G$ measures spectral concentration. Together with $\G(U)$, a weighted average of squared James constants bounds the fraction of energy outside $S_N$. With the Fej\'er kernel
$\Kb_L(s)=L^{-1}|\sum_{\ell=0}^{L-1}\e^{\ii\ell s}|^2$, set
\begin{equation}\label{eq:multi-avJ}
 \A_N(U)=\int_{\T}\Kb_{2N}(s)(\Jt_{2h+s}^2-3)\,\frac{\dd s}{2\pi}.
\end{equation}
The Fourier coefficients of this kernel suggest the weights $w_k$ below. We use the positive part of $w_k-3/5$ to define a deficit $D_N$,
\begin{align}
 w_k&=-\big(1-|k|/(2N)\big)_+\cos(2kh),\qquad b_k=(w_k-3/5)_+,\label{eq:multi-wk}\\
 D_N&=10\left(\frac35+\|b\|_{\ell^2}\G(U)-\A_N(U)\right).\label{eq:multi-joint}
\end{align}

\begin{theorem}\label{thm:multi-jointtheorem}
For every nonzero circle one has $0\le\eta_N\le D_N$ and
\[
 \F_N(U)\le6M\sqrt{E D_N}.
\]
Consequently, a bounded weak solution of \eqref{eq:NS} on $Q_-$ with $\nu>0$ vanishes if, for a fixed integer $N\ge66$, almost every nonzero circle satisfies
\begin{equation}\label{eq:multi-testD}
 D_N<1,\qquad
 \frac{5rM}{\nu}\sqrt{\frac{D_N}{1-D_N}}\le N/3-1 .
\end{equation}
The exponent $1/2$ in the angular stress bound cannot be increased, even for a fixed $N$. No optimality of the numerical constants in \eqref{eq:multi-testD} is asserted.
\end{theorem}
\begin{proof}
The triangle inequality in $\ell^2$ applied to $p_k=\sum_j|\widehat U_j(k)|^2/E$ gives $\|p\|_{\ell^2}\le\G(U)$. By \eqref{eq:Jfull} and the Fourier coefficients of $\Kb_{2N}$, $\A_N=\sum_k w_k p_k$. For $k\notin S_N$,
$-\cos(2kh)=1-2\cos^2(kh)\le1/2$, hence $w_k\le1/2$. It follows that
\[
 w_k\le \frac35+b_k-\frac1{10}\mathbf{1}_{S_N^c}(k).
\]
Multiplication by $p_k$ and summation give
$\A_N\le 3/5+\|b\|_{\ell^2}\G-\eta_N/10$. The bounds follow from Proposition~\ref{prop:multi-leak} and Theorem~\ref{thm:multi-bandpde}. Example~\ref{ex:multi-pert} proves sharpness of the exponent.
\end{proof}

The estimate also describes the energy distribution. Suppressing the $\ell^2$ subscript on sequence norms, one has the identity
\begin{equation}\label{eq:multi-defid}
\begin{aligned}
 \frac{D_N}{10}
 &=\|b\|_2(\G-\|p\|_2)
 +\frac{\|b\|_2\|p\|_2}{2}
   \left\|\frac b{\|b\|_2}-\frac p{\|p\|_2}\right\|_2^2
 +\sum_k(3/5-w_k)_+p_k .
\end{aligned}
\end{equation}
All three terms are nonnegative. In particular $D_N=0$ forces $p=b/\|b\|_1$. For a scalar profile in one component the first term vanishes identically. The second term measures how closely the normalized energy distribution follows the weights $b_k$.

\begin{example}\label{ex:multi-packet}
Let $p_k^*=b_k/\sum_\ell b_\ell$ and
\[
 F_*(\theta)=\sum_k\sqrt{p_k^*}\,\e^{\ii k\theta},\qquad U_*=F_*e_3 .
\]
The weights are even, so $F_*$ is real. We have $E=1$, $\G=\|p^*\|_2$ and $D_N=0$. Thus $P_NU_*=U_*$ and $\F_N(U_*)=0$. For $|k-N/2|\le N/16$,
\[
 b_k\ge (23/32)\cos(\pi/8)-3/5>0 .
\]
Since $b_k\le2/5$ and $b$ is supported in $|k|<2N$, this gives a block of order $N$ consecutive modes with comparable masses, $\max p_k^*=O(1/N)$ and $\G\asymp N^{-1/2}$.

\begin{figure}[!htbp]
\centering
\begingroup
\definecolor{bandshade}{gray}{0.90}
\setlength{\unitlength}{1pt}
\footnotesize
\begin{picture}(426,191)
\put(0,179){\makebox(0,0)[l]{\bfseries Energy per positive order, $2p_k^*$}}
\put(426,179){\makebox(0,0)[r]{\color{black}Retained orders $23$--$43$}}
\put(0,96){\makebox(0,0)[l]{\bfseries Quadratic spectrum, $|\widehat{F_*^2}(k)|$}}
\put(426,96){\makebox(0,0)[r]{\color{black}Differences and sums}}

\put(140.00,113.00){\color{bandshade}\rule{100.80pt}{54.00pt}}
\put(24.00,113.00){\makebox(0,0)[r]{0}}
\put(30.00,113.00){\color{black!25}\rule{388.00pt}{0.35pt}}
\put(24.00,140.00){\makebox(0,0)[r]{6\%}}
\put(30.00,140.00){\color{black!25}\rule{388.00pt}{0.35pt}}
\put(24.00,167.00){\makebox(0,0)[r]{12\%}}
\put(30.00,167.00){\color{black!25}\rule{388.00pt}{0.35pt}}
\put(155.32,113.00){\color{black}\rule{2.96pt}{10.17pt}}
\put(160.12,113.00){\color{black}\rule{2.96pt}{22.53pt}}
\put(164.92,113.00){\color{black}\rule{2.96pt}{32.67pt}}
\put(169.72,113.00){\color{black}\rule{2.96pt}{40.52pt}}
\put(174.52,113.00){\color{black}\rule{2.96pt}{46.07pt}}
\put(179.32,113.00){\color{black}\rule{2.96pt}{49.29pt}}
\put(184.12,113.00){\color{black}\rule{2.96pt}{50.21pt}}
\put(188.92,113.00){\color{black}\rule{2.96pt}{48.86pt}}
\put(193.72,113.00){\color{black}\rule{2.96pt}{45.30pt}}
\put(198.52,113.00){\color{black}\rule{2.96pt}{39.60pt}}
\put(203.32,113.00){\color{black}\rule{2.96pt}{31.86pt}}
\put(208.12,113.00){\color{black}\rule{2.96pt}{22.20pt}}
\put(212.92,113.00){\color{black}\rule{2.96pt}{10.74pt}}
\put(30.00,113.00){\color{black!70}\rule{388.00pt}{0.40pt}}
\put(140.00,30.00){\color{bandshade}\rule{100.80pt}{54.00pt}}
\put(24.00,30.00){\makebox(0,0)[r]{0}}
\put(30.00,30.00){\color{black!25}\rule{388.00pt}{0.35pt}}
\put(24.00,57.00){\makebox(0,0)[r]{0.5}}
\put(30.00,57.00){\color{black!25}\rule{388.00pt}{0.35pt}}
\put(24.00,84.00){\makebox(0,0)[r]{1}}
\put(30.00,84.00){\color{black!25}\rule{388.00pt}{0.35pt}}
\put(30.52,30.00){\color{black}\rule{2.96pt}{54.00pt}}
\put(35.32,30.00){\color{black}\rule{2.96pt}{52.29pt}}
\put(40.12,30.00){\color{black}\rule{2.96pt}{48.83pt}}
\put(44.92,30.00){\color{black}\rule{2.96pt}{44.26pt}}
\put(49.72,30.00){\color{black}\rule{2.96pt}{38.98pt}}
\put(54.52,30.00){\color{black}\rule{2.96pt}{33.29pt}}
\put(59.32,30.00){\color{black}\rule{2.96pt}{27.47pt}}
\put(64.12,30.00){\color{black}\rule{2.96pt}{21.73pt}}
\put(68.92,30.00){\color{black}\rule{2.96pt}{16.30pt}}
\put(73.72,30.00){\color{black}\rule{2.96pt}{11.36pt}}
\put(78.52,30.00){\color{black}\rule{2.96pt}{7.09pt}}
\put(83.32,30.00){\color{black}\rule{2.96pt}{3.67pt}}
\put(88.12,30.00){\color{black}\rule{2.96pt}{1.25pt}}
\put(280.12,30.00){\color{black}\rule{2.96pt}{0.61pt}}
\put(284.92,30.00){\color{black}\rule{2.96pt}{1.82pt}}
\put(289.72,30.00){\color{black}\rule{2.96pt}{3.54pt}}
\put(294.52,30.00){\color{black}\rule{2.96pt}{5.69pt}}
\put(299.32,30.00){\color{black}\rule{2.96pt}{8.18pt}}
\put(304.12,30.00){\color{black}\rule{2.96pt}{10.92pt}}
\put(308.92,30.00){\color{black}\rule{2.96pt}{13.80pt}}
\put(313.72,30.00){\color{black}\rule{2.96pt}{16.71pt}}
\put(318.52,30.00){\color{black}\rule{2.96pt}{19.54pt}}
\put(323.32,30.00){\color{black}\rule{2.96pt}{22.17pt}}
\put(328.12,30.00){\color{black}\rule{2.96pt}{24.43pt}}
\put(332.92,30.00){\color{black}\rule{2.96pt}{26.14pt}}
\put(337.72,30.00){\color{black}\rule{2.96pt}{27.00pt}}
\put(342.52,30.00){\color{black}\rule{2.96pt}{26.15pt}}
\put(347.32,30.00){\color{black}\rule{2.96pt}{24.40pt}}
\put(352.12,30.00){\color{black}\rule{2.96pt}{22.09pt}}
\put(356.92,30.00){\color{black}\rule{2.96pt}{19.43pt}}
\put(361.72,30.00){\color{black}\rule{2.96pt}{16.58pt}}
\put(366.52,30.00){\color{black}\rule{2.96pt}{13.67pt}}
\put(371.32,30.00){\color{black}\rule{2.96pt}{10.82pt}}
\put(376.12,30.00){\color{black}\rule{2.96pt}{8.12pt}}
\put(380.92,30.00){\color{black}\rule{2.96pt}{5.67pt}}
\put(385.72,30.00){\color{black}\rule{2.96pt}{3.55pt}}
\put(390.52,30.00){\color{black}\rule{2.96pt}{1.85pt}}
\put(395.32,30.00){\color{black}\rule{2.96pt}{0.64pt}}
\put(30.00,30.00){\color{black!70}\rule{388.00pt}{0.40pt}}
\put(31.82,26.00){\color{black}\rule{0.36pt}{4.00pt}}
\put(32.00,19.00){\makebox(0,0){0}}
\put(89.42,26.00){\color{black}\rule{0.36pt}{4.00pt}}
\put(89.60,19.00){\makebox(0,0){12}}
\put(142.22,26.00){\color{black}\rule{0.36pt}{4.00pt}}
\put(142.40,19.00){\makebox(0,0){23}}
\put(156.62,26.00){\color{black}\rule{0.36pt}{4.00pt}}
\put(156.80,19.00){\makebox(0,0){26}}
\put(190.22,26.00){\color{black}\rule{0.36pt}{4.00pt}}
\put(190.40,19.00){\makebox(0,0){33}}
\put(214.22,26.00){\color{black}\rule{0.36pt}{4.00pt}}
\put(214.40,19.00){\makebox(0,0){38}}
\put(238.22,26.00){\color{black}\rule{0.36pt}{4.00pt}}
\put(238.40,19.00){\makebox(0,0){43}}
\put(281.42,26.00){\color{black}\rule{0.36pt}{4.00pt}}
\put(281.60,19.00){\makebox(0,0){52}}
\put(348.62,26.00){\color{black}\rule{0.36pt}{4.00pt}}
\put(348.80,19.00){\makebox(0,0){66}}
\put(396.62,26.00){\color{black}\rule{0.36pt}{4.00pt}}
\put(396.80,19.00){\makebox(0,0){76}}
\put(415.82,26.00){\color{black}\rule{0.36pt}{4.00pt}}
\put(416.00,19.00){\makebox(0,0){80}}
\put(224.00,3.00){\makebox(0,0){Angular order $k$}}
\end{picture}
\endgroup
\par\smallskip
\begin{minipage}{.96\linewidth}
\refstepcounter{figure}\label{fig:bands}
\small\textbf{Figure~\thefigure.} Fourier spectra in Example~\ref{ex:multi-packet} for $N=66$. In the range shown, $P_N$ retains the shaded band. The velocity has positive orders $26$--$38$. On the nonnegative axis, the stress has only differences $0$--$12$ and sums $52$--$76$. Negative orders follow by reflection.
\end{minipage}
\end{figure}

For $N=66$ the positive orders in the support of $b$ are $26,\ldots,38$. This follows by substitution in \eqref{eq:multi-wk}, as $b_k>0$ requires $|k|<52.8$ and $k\in S_{66}$. The largest energy of a real harmonic, $2\max p_k^*$, is approximately $0.11157$. The adjacent orders exclude every nonidentity shift. In addition, $c_U(\pi/66)>0$ by pairing $33-j$ with $33+j$ for $1\le j\le5$ and observing that the lower orders have more mass. The unpaired orders $26,27$ give positive contributions. As $\cos(k\pi/N')$ is increasing in $N'\ge66$ for $1\le k\le38$, the bound $\Jt_{\pi/N'}\ge\sqrt3$ fails for every such $N'$. Here $U_1=U_2=0$, so $\delta_2=\delta_3=1$ in Corollary~\ref{thm:gj}. Figure~\ref{fig:bands} shows the separation of the velocity and stress frequencies.
\end{example}

Both measurements in \eqref{eq:multi-joint} matter for this example. At $N=66$ move the positive orders down by $16$ and reflect the negative orders accordingly, keeping all Fourier coefficients positive. The scalar $U^2$ norm is unchanged. All orders now lie outside $S_{66}$, while the square has a nonzero coefficient at $23=10+13\in S_{66}$. Conversely, the weighted mean $A_*=\sum w_kp_k^*$ is strictly below $w_{\max}=\max w_k$. Choose a positive maximizer $k_*$ and mix energy $q=(w_{\max}-A_*)/(1+w_{\max})$ at zero with energy $1-q$ at the pair $\pm k_*$. This scalar profile has the same $\A_N$ and nonzero projected stress from the interaction with the constant mode.

\begin{example}\label{ex:multi-pert}
For $N=66$ let $H(x_1,x_2)=2\sum_{k>0}\sqrt{p_k^*}\operatorname{Re}\big((x_1+\ii x_2)^k\big)$. For real $\epsilon$ take
\begin{equation}\label{eq:multi-shear}
 u_\epsilon(x,t)=\epsilon e_1+H(x_1-\epsilon(t+1),x_2)e_3,\qquad p(x,t)=0 .
\end{equation}
This is a Galilean translate of a stationary shear. Harmonicity of $H$ gives $\Delta u_\epsilon=0$. The convection $\epsilon(\partial_1 H)e_3$ cancels the time derivative. At $r=1$, $t=-1$ the rotating profile is
\mbox{$U_\epsilon=F_*e_3+\epsilon(\cos\theta,-\sin\theta,0)$}. The cross terms have orders $25$ through $39$ in absolute value, all retained, and both pure quadratic terms are removed. Hence
\[
 \F_N(U_\epsilon)=\sqrt{2}\,|\epsilon|,\qquad
 D_N(U_\epsilon)=\frac{10\epsilon^2}{1+\epsilon^2}
 \left(\frac35+\frac{\|b\|_2}{\sqrt2}-w_1\right).
\]
Indeed the added energy lies at orders $\pm1$, and $\|\cos\theta\|_{U^2}^2+\|\sin\theta\|_{U^2}^2=1/\sqrt2$. Since $M\sqrt E$ tends to a finite positive limit, the exponent $1/2$ in the angular stress estimate of Theorem~\ref{thm:multi-jointtheorem} is sharp. For $\epsilon\ne0$, the projected convection has orders $25,\ldots,37$ at this time. For fixed $\nu>0$ and sufficiently small $|\epsilon|$, \eqref{eq:multi-testD} holds strictly on this circle and hence nearby by continuity. These polynomial solutions grow at infinity and illustrate only the local estimates.
\end{example}

\subsection{A single angular step and the mixed Gowers box norm}\label{sec:box}

A rotation through a fixed angle cannot distinguish all Fourier orders. We now group the modes on which that rotation acts by the same phase. To allow the amplitude to vary around the circle, we normalize by the root mean square speed. On $E>0$ set
\[
 f_E=\frac{U_1+\ii U_2}{\sqrt E}=\frac{M}{\sqrt E}\,f,\qquad \|f_E\|_2\le1 .
\]
For a closed subgroup $\Lambda\subseteq\T$ let $\av$ denote normalized Haar integration on the indicated group. Define the mixed Gowers box norm by
\begin{equation}\label{eq:multi-box}
 \|f_E\|_{\Box(\Lambda,\T)}^4=\av_{s\in \Lambda}\left|\av_{\theta\in\T}
          f_E(\theta+s)\overline{f_E(\theta)}\right|^2.
\end{equation}
Expanding the square gives the four vertices $\theta,\theta+s,\theta+t,\theta+s+t$, with $s$ Haar on $\Lambda$ and $t,\theta$ independently Haar on $\T$. This is the compact-group version of the box average with two directions, cf.~\cite[Definition~1.9]{TZ}. It is the ordinary $U^2(\T)$ norm when $\Lambda=\T$.

Write $k\sim_{\Lambda}\ell$ if $\exp(\ii(k-\ell)s)=1$ for all $s\in \Lambda$. By orthogonality,
\begin{equation}\label{eq:multi-block}
 \|f_E\|_{\Box(\Lambda,\T)}^4=\sum_{a}q_a^2,\qquad
 q_a=\sum_{k\sim_{\Lambda} a}|\widehat{f_E}(k)|^2,\qquad
 \delta_{\Lambda}=1-\|f_E\|_{\Box(\Lambda,\T)}^4 .
\end{equation}
Here $a$ runs over distinct classes. As $\sum q_a\le1$, we have $0\le\delta_{\Lambda}\le1$. For the closed subgroup $\Lambda_s=\overline{\langle s\rangle}$ generated by $s$, the classes are precisely the eigenspaces of $T_s$ on the Fourier side. In particular $\Lambda_h$ gives classes modulo $2N$ and $\Lambda_{h/2}$ gives classes modulo $4N$ when $h=\pi/N$ with $N$ integral.

\begin{lemma}\label{lem:multi-class}
Suppose $\delta=\delta_{\Lambda}<1/2$ and $h\in \Lambda$. A class $a$ of maximal mass $p=q_a$ satisfies
\begin{equation}\label{eq:multi-plow}
 p\ge \frac{1+\sqrt{1-2\delta}}2,\qquad
 c_U(h)=p\cos(ah)+(1-p)c',\quad |c'|\le1 .
\end{equation}
There is a real horizontal profile $V_a$ whose complex component is supported on this class, with
\begin{equation}\label{eq:multi-classerr}
 \|V_a\|_\infty\le M,\qquad
 \|V_a\|_2^2=pE,\qquad
 \|(U\otimes U-V_a\otimes V_a)^0\|_2
 \le\sqrt{8/3}\,M\sqrt{(1-p)E}.
\end{equation}
\end{lemma}
\begin{proof}
We have $1-\delta\le\min\{p,p^2+(1-p)^2\}$, which gives the first assertion. Consider the projected complex component $Z=\av_{s\in \Lambda}\e^{-\ii as}T_s(U_1+\ii U_2)$ and $V_a=(\operatorname{Re} Z,\operatorname{Im} Z,0)$. This is a real orthogonal projection commuting with shifts. Its residual has energy $(1-p)E$, giving the correlation formula. The sup norm bound follows by averaging. For real vectors $x,y$ the differential of $A(x)=(x\otimes x)^0$ satisfies
\[
 |DA(x)y|^2=2|x|^2|y|^2+\tfrac23(x\cdot y)^2\le\tfrac83|x|^2|y|^2 .
\]
Integrating over the segment between $U$ and $V_a$ proves \eqref{eq:multi-classerr}.
\end{proof}

\begin{theorem}\label{thm:multi-mixthm}
Let $u$ be a bounded weak solution of \eqref{eq:NS} on $Q_-$ with $\nu>0$. Either of the following hypotheses on almost every nonzero circle implies $u=0$.
\begin{enumerate}
\item[(i)] For one fixed integer $N\ge66$, set $h=\pi/N$ and $\delta=\delta_{\Lambda_h}$. Assume
\[
 \delta<0.0392,\qquad |3-\Jt_h^2|\le0.47,\qquad
 (rM/\nu)\sqrt\delta\le N/3-1 .
\]
\item[(ii)] For some real $N\ge66$ that may vary from circle to circle, set $h=\pi/N$ and $\delta=\delta_{\Lambda_{h/2}}$. Assume
\[
 \delta<0.0768,\qquad \Jt_h\ge1.60,\qquad
 \frac{rM}{\nu}\left(\frac1N+\frac{\sqrt\delta}{20}\right)\le1 .
\]
\end{enumerate}
\end{theorem}
\begin{proof}
In case $\mathrm{(i)}$, \eqref{eq:multi-plow} gives $p>0.98$ and $|\cos(ah)|\le(0.47+1-p)/p<1/2$. Then $P_NV_a=V_a$ and $P_N(V_a\otimes V_a)=0$. Thus
\begin{equation}\label{eq:multi-classstress}
 \|P_NU\|_2^2\ge pE,\qquad
 \frac{\F_N(U)}{M\sqrt E}\le\sqrt{8/3}\sqrt{1-p}
 \le \frac{2}{\sqrt{3p}}\sqrt\delta .
\end{equation}
As in the proof of Theorem~\ref{thm:multi-bandpde}, set $g=P_Nu$ and $F=P_N((u\otimes u)^0)$. Then $r\|\nabla g\|_2\ge (N/3-1)\sqrt{pE}$. By the scale hypothesis, the ratio of $K_0\|F\|_2$ to $\nu\|\nabla g\|_2$ on nonzero circles is at most $2K_0/(\sqrt3\cdot0.98)<1$. Integration and \eqref{eq:multi-absorb} finish the proof.

In case $\mathrm{(ii)}$, $p>0.96$ and $\cos(ah)\le(0.44+1-p)/p<1/2$. Use the same fixed Fourier multiplier on every circle,
\[
 L_k=\frac{1}{|k|-1}\quad (|k|\ge21),\qquad L_k=0\quad (|k|\le20).
\]
Write $g=Lu$, $F=L((u\otimes u)^0)$. Since $(L_k)\in\ell^2$, Section~\ref{sec:stress} and Lemma~\ref{lem:symstress} give \eqref{eq:multi-absorb} for this pair. Every frequency in the selected class satisfies $\cos(kh)=\cos(ah)<1/2$, hence $|k|>N/3$. The angular derivative in Cartesian components gives $r\|\nabla g\|_2\ge\sqrt{pE}$.

Write $Z=(V_a)_1+\ii(V_a)_2$. In $(V_a\otimes V_a)^0$ the part involving $|Z|^2$ is $\operatorname{diag}(1/6,1/6,-1/3)|Z|^2$. The rest is the traceless horizontal block with first row $(\operatorname{Re}(Z^2),\operatorname{Im}(Z^2))/2$. The two parts are Frobenius orthogonal even after $L$. The first has nonzero frequencies $|k|\ge4N$, since $T_{h/2}|Z|^2=|Z|^2$. The second has $\cos(kh/2)=\cos(ah)<1/2$, hence $|k|>2N/3$. This is the reason for the half step. As $\||Z|^2\|_2\le M\sqrt{pE}$, we have
\[
 \|L((V_a\otimes V_a)^0)\|_2
 \le M\sqrt{pE}
 \left(\frac{1}{6(4N-1)^2}+\frac{1}{2(2N/3-1)^2}\right)^{1/2}
 \le \frac{1.091}{N} M\sqrt{pE}.
\]
By $\|L\|_{2\to2}=1/20$ and \eqref{eq:multi-classerr},
\[
 \|F\|_2\le M\sqrt{pE}\left(\frac{1.091}{N}
 +\frac{2}{\sqrt3\,p}\frac{\sqrt\delta}{20}\right).
\]
Since $K_0\max\{1.091,2/(0.96\sqrt3)\}<1$, the same absorption argument applies. The choices of $N$ and $a$ are used only to prove a uniform pointwise inequality between norms of $F$ and $\nabla g$. No variable operator is applied to the equation.
\end{proof}

\begin{comparison}
The James condition in Theorem~\ref{thm:multi-mixthm} cannot simply be dropped. Take the bounded solution $u\equiv a e_1$, $p=0$, with $a>0$. In the rotating frame $f_E=\e^{-\ii\theta}$, so $\delta_\Lambda=0$ for every closed subgroup. The scale condition holds for any fixed $N\ge66$ in (i) and for $N=\max\{66,ra/\nu\}$ in (ii). Yet $\Jt_h^2=3-\cos h$ fails both James tests. In (i) both $P_NU$ and $P_N((U\otimes U)^0)$ vanish.

More generally, fix an integer $N\ge66$ and $h=\pi/N$. Suppose that
\[
 \delta_{\Lambda_h}<0.0392,\qquad
 (rM/\nu)\sqrt{\delta_{\Lambda_h}}\le N/3-1
\]
on almost every nonzero circle. If $u\not\equiv0$, the contrapositive of (i) gives
\[
 \Jt_h\in[\sqrt2,\sqrt{2.53})\ \cup\ (\sqrt{3.47},2]
\]
on a set of nonzero circles of positive $\lambda$-measure. With outward rounding, this gives $\Jt_h<1.590598$ or $\Jt_h>1.862793$ there.
\end{comparison}

\begin{proposition}\label{prop:multi-sharp}
Let $N\ge66$ be an integer, $h=\pi/N$ and $\delta=\delta_{\Lambda_h}$. For nonzero bounded angular profiles satisfying the James bound $|3-\Jt_h^2|\le0.47$ of Theorem~\ref{thm:multi-mixthm}\textup{(i)}, the sharp leading coefficient of $\sqrt\delta$ in the bound for $\F_N(U)/(M\sqrt E)$ in \eqref{eq:multi-classstress} is $2/\sqrt3$ as $\delta\downarrow0$, uniformly over these integers $N$.
\end{proposition}
\begin{proof}
By \eqref{eq:multi-plow}, $p\to1$ uniformly in $N$ as $\delta\downarrow0$. The last inequality in \eqref{eq:multi-classstress} therefore gives the upper bound. Take $N=66$, $v=(\cos33\theta,\sin33\theta,0)$ and $U_\epsilon=(1+\epsilon\cos33\theta)v$, $0<\epsilon<1$. Here $M=1+\epsilon$, $E=1+\epsilon^2/2$, $c_U(h)=0$ and the complex orders $33,0,66$ give
\[
 \delta=1-\frac{1+\epsilon^4/8}{(1+\epsilon^2/2)^2}
       =\epsilon^2+O(\epsilon^4).
\]
The projection retains just $2\epsilon\cos(33\theta)(v\otimes v)^0$, at orders $\pm33,\pm99$. Its norm is $2\epsilon/\sqrt3$. Consequently,
\[
 \lim_{\epsilon\downarrow0}
 \frac{\F_{66}(U_\epsilon)}{M\sqrt{E\delta}}=\frac{2}{\sqrt3}.
\]
This proves sharpness for the uniform estimate. The different constants in Proposition~\ref{prop:gjstress} correspond to normalization by $M$ in place of $\sqrt E$.
\end{proof}

\begin{proof}[Proof of Corollary~\ref{thm:gj}]
Grouping frequencies in \eqref{eq:multi-block} and using $E\le M^2$, we obtain
\[
 1-\delta_\Lambda\ge \sum_k|\widehat{f_E}(k)|^4
 =\frac{M^4}{E^2}(1-\delta_2)\ge1-\delta_2 .
\]
By Lemma~\ref{lem:gjchar}, $\delta_\Lambda\le\delta_2\le\delta_j<1/50$. Apply the corresponding part of Theorem~\ref{thm:multi-mixthm} with the same $N$, using $\Lambda_h$ in (i) and $\Lambda_{h/2}$ in (ii).
\end{proof}

\begin{example}\label{ex:multi-congr}
For $N=66$, $m\ge2$, let $U_3=0$ and
\[
 U_1+\ii U_2=\sum_{\ell=0}^{m-1}\e^{\ii(25+264\ell)\theta}.
\]
All $m$ frequencies have equal mass and belong to one class for both shifts. Thus $\delta_{\Lambda}=0$ for both choices, $\Jt_h^2=3-\cos(25\pi/66)$ and $\F_N(U)=0$. Case (i) has no amplitude restriction here. Case (ii) also applies at the profile level if $rM/\nu\le66$. The deficit $\delta_2$ in Corollary~\ref{thm:gj} equals $1-m^{-3}$, and the orders $25,289$ are coprime. No nonidentity rotation fixes this profile. Put $\zeta=x_1+\ii x_2$. Reversing all frequency signs gives the profile at $r=1$ of the stationary potential flow
\[
 \phi=\operatorname{Re}\sum_{\ell=0}^{m-1}\frac{\zeta^{25+264\ell}}{25+264\ell},
 \qquad u=\nabla\phi,\qquad p=-|u|^2/2 .
\]
Harmonicity of $\phi$ proves \eqref{eq:NS}. The one-class condition and the cancellation hold on every circle $r>0$. As in \eqref{eq:multi-shear}, the solution is locally bounded but grows at spatial infinity.
\end{example}

Modulation shifts the orders of $Z=U_1+\ii U_2$ by $m$ and those of $Z^2$ by $2m$. It preserves the box norm but can move the quadratic interactions into the retained band. The James condition in Theorem~\ref{thm:multi-mixthm}(i) locates the dominant class relative to this band.

\begin{proposition}[Equal mixed box norms and different projected stresses]\label{prop:modulation}
Let $N=66$, $h=\pi/N$ and $\delta=\delta_{\Lambda_h}$. There is no function $\Phi:(0,1)\to[0,\infty)$ tending to zero at zero such that
\[
 \frac{\F_N(U)}{M\sqrt E}\le\Phi(\delta)
\]
for every horizontal trigonometric polynomial $U$ with $0<\delta<1$. In fact, two families with identical pointwise speeds and identical mixed box norms for every closed subgroup of $\T$ have a common deficit tending to zero, while their normalized stresses tend to $0$ and $\sqrt{3/8}$, respectively.
\end{proposition}

\begin{proof}
For a trigonometric polynomial $Z$ write $U[Z]=(\operatorname{Re}Z,\operatorname{Im}Z,0)$. For $0<\varepsilon<1$ take
\begin{equation}\label{eq:paired-modulation}
 Z_\varepsilon=\e^{-25\ii\theta}+\e^{-157\ii\theta}+\varepsilon\e^{-\ii\theta},
 \qquad W_\varepsilon=\e^{-20\ii\theta} Z_\varepsilon .
\end{equation}
The moduli agree, so both profiles have $M=2+\varepsilon$ and $E=2+\varepsilon^2$. Modulation multiplies the inner average in \eqref{eq:multi-box} by $\e^{-20\ii s}$, preserving its modulus for every $s$. The orders $-25$ and $-157$ agree modulo $132$, whereas $-1$ belongs to a different class. Thus \eqref{eq:multi-block} gives
\[
 \delta=1-\frac{4+\varepsilon^4}{(2+\varepsilon^2)^2}
       =\frac{4\varepsilon^2}{(2+\varepsilon^2)^2}.
\]

With $P=P_{66}$, the orthogonal splitting in the proof of Theorem~\ref{thm:multi-mixthm}(ii) gives
\begin{equation}\label{eq:modulated-stress}
 \F_{66}(U[Z])^2
 =\tfrac16\|P(|Z|^2)\|_2^2+\tfrac12\|P(Z^2)\|_2^2 .
\end{equation}
The projection retains residues $23,\ldots,43$ modulo $66$. In $P(|Z_\varepsilon|^2)$ the orders $\pm24,\pm156$ each have coefficient $\varepsilon$. For the two squares we obtain
\[
 \begin{aligned}
 P(Z_\varepsilon^2)&=2\varepsilon(\e^{-26\ii\theta}+\e^{-158\ii\theta}),\\
 P(W_\varepsilon^2)&=\e^{-90\ii\theta}+2\e^{-222\ii\theta}
                 +\e^{-354\ii\theta}+\varepsilon^2\e^{-42\ii\theta}.
 \end{aligned}
\]
By Parseval and \eqref{eq:modulated-stress},
\begin{equation}\label{eq:modulated-values}
 \F_{66}(U[Z_\varepsilon])^2=\tfrac{14}{3}\varepsilon^2,\qquad
 \F_{66}(U[W_\varepsilon])^2=3+\tfrac23\varepsilon^2+\tfrac12\varepsilon^4 .
\end{equation}
Since $M\sqrt E\to2\sqrt2$, the two limits follow. The second excludes any such $\Phi$.
\end{proof}

\begin{example}[Two profiles distinguished by the James constant]\label{ex:modulation}
Take $Z_A=10A Z_{1/10}$ and $Z_B=10A W_{1/10}$ in \eqref{eq:paired-modulation}, where $A>0$. Write $U_A=U[Z_A]$ and $U_B=U[Z_B]$. Both have $E=201A^2$, $M=21A$ and $\delta=400/201^2$. By \eqref{eq:Jfull},
\[
 \begin{aligned}
 \Jt_h(U_A)^2&=3-\frac{200\cos(25h)+\cos h}{201},&
 \Jt_h(U_A)&\approx1.620252,\\
 \Jt_h(U_B)^2&=3-\frac{200\cos(45h)+\cos(21h)}{201},&
 \Jt_h(U_B)&\approx1.880229 .
 \end{aligned}
\]
Choose $A$ so that $rM/\nu=200$. Both profiles satisfy $\delta<0.0392$ and $200\sqrt\delta=4000/201<21$. Only $U_A$ meets the remaining bound $|3-\Jt_h^2|\le0.47$ in Theorem~\ref{thm:multi-mixthm}(i). Indeed, the two absolute correlations are approximately $0.375$ and $0.535$. By \eqref{eq:modulated-values},
\[
 \F_{66}(U_A)^2=\frac{1400}{3}A^4,\qquad
 \F_{66}(U_B)^2=\frac{180403}{6}A^4,\qquad
 \frac{\F_{66}(U_B)}{\F_{66}(U_A)}
 =\sqrt{\frac{180403}{2800}}\approx8.027 .
\]

The right side of \eqref{eq:multi-classstress} for the normalized stress is $0.1152$ to four decimal places. The two values on the left are $0.0726$ and $0.5824$, respectively.

Yet $U_A$ fails \eqref{eq:multi-scaleband} for every integer $N'\ge66$. For $66\le N'\le74$ the order $1$ lies outside $S_{N'}$, so the left side of the scale inequality is at least $1000/\sqrt{200}>N'/3-1$ whenever $\eta_{N'}<1$. For $75\le N'\le470$ the order $25$ is also excluded, giving a lower bound of $1000\sqrt{101/100}$. For $N'\ge471$ all three orders are excluded. Hence \eqref{eq:multi-testD} fails as well, since $D_{N'}\ge\eta_{N'}$.

Both profiles occur on $r=1$ in smooth stationary solutions. For either polynomial $Z=\sum_{k>0}b_k\e^{-\ii k\theta}$ above, put $\zeta=x_1+\ii x_2$ and
\[
 \phi=\operatorname{Re}\sum_{k>0} b_k\zeta^k/k,\qquad u=\nabla\phi,\qquad p=-|u|^2/2 .
\]
Then $\Delta\phi=0$ and $u^r+\ii u^\theta=\sum_{k>0} b_k r^{k-1}\e^{-\ii k\theta}$. These solutions grow at infinity. The comparison concerns the angular hypotheses on a circle.
\end{example}

In Example~\ref{ex:modulation} a single James constant distinguishes the two profiles. We next vary the phase of one harmonic while keeping both James constants fixed at every angular step. Write $[g]_{\pm36}$ for the projection of $g$ onto the two angular frequencies $36$ and $-36$.

\begin{proposition}[Equal James constants and different vorticity production]\label{prop:phase-vorticity}
There is a family of divergence-free initial data $u_0^{(\alpha)}\in C_c^\infty(\R^3;\R^3)$, $0\le\alpha\le\pi$, with the same set of nonzero circles. On each such circle the angular mean in the rotating frame vanishes, and both
\[
 J(X_{u_0^{(\alpha)},h})\qquad\text{and}\qquad J(\widetilde X_{u_0^{(\alpha)},h})
\]
are independent of $\alpha$ for every $h\in\T$. The same holds for the energy-normalized mixed box norm $\|f_E\|_{\Box(\Lambda,\T)}$ in \eqref{eq:multi-box} for every closed subgroup $\Lambda\subseteq\T$.

Let $U_\alpha$ denote the initial profile in the rotating frame and set $\mathcal A=\{1<r<2,\ |z|<1\}$. On $\mathcal A$,
\begin{equation}\label{eq:phase-stress}
 \F_{72}(U_\alpha)=\frac{2}{\sqrt3\,r^2}\cos\frac{\alpha}{2}.
\end{equation}
For any $\nu>0$, let $\omega^{(\alpha)}$ denote the vorticity of the local smooth solution of \eqref{eq:NS} with initial data $u_0^{(\alpha)}$. Then on $\mathcal A$,
\begin{equation}\label{eq:phase-vorticity}
 [\partial_t\omega_3^{(\alpha)}(0)]_{\pm36}
 =\frac{72}{r^4}\cos\frac{\alpha}{2}
 \sin\left(36\theta+\frac{\alpha}{2}\right).
\end{equation}
\end{proposition}

\begin{proof}
Set
\[
 f_\alpha(\theta)=\cos6\theta+\sqrt2\cos18\theta+\cos(30\theta+\alpha)
\]
and let $F_\alpha$ be its periodic primitive of mean zero. Choose $\chi\in C_c^\infty((0,\infty)\times\R)$ equal to one on $1<r<2$, $|z|<1$. Put
\[
 \psi_\alpha=-\chi(r,z)F_\alpha(\theta),\qquad
 u_0^{(\alpha)}=(-\partial_2\psi_\alpha,\partial_1\psi_\alpha,0).
\]
The cutoff vanishes near the axis, so the fields are smooth, compactly supported and divergence free. In cylindrical components,
\[
 U_\alpha=\left(\frac{\chi}{r}f_\alpha,-(\partial_r\chi)F_\alpha,0\right).
\]
In particular, the angular mean vanishes. Varying $\alpha$ from zero multiplies the Fourier coefficients of $U_\alpha$ at orders $\pm30$ by $\e^{\pm\ii\alpha}$, respectively, and leaves the other coefficients unchanged. Thus the energy and the angular autocorrelation on every circle are independent of $\alpha$. The moduli of the Fourier coefficients of $U_{\alpha,1}+\ii U_{\alpha,2}$ are also unchanged. The claims about the two James constants and the mixed box norms follow from Proposition~\ref{prop:plane}, \eqref{eq:Jfull} and \eqref{eq:multi-block}.

On $\mathcal A$ we have $u_0^{(\alpha)}=r^{-1}f_\alpha e_r$ and $\|U_\alpha\|_2^2=2/r^2$. Here
\[
 c_{U_\alpha}(h)=\frac{\cos6h+2\cos18h+\cos30h}{4},
\]
so the two squared James constants are $2+2|c_{U_\alpha}(h)|$ and $3-c_{U_\alpha}(h)$, respectively.

The nonnegative frequencies of $f_\alpha^2$ lie in $\{0,12,24,36,48,60\}$. Only $36$ belongs to $S_{72}$, since the endpoints $24$ and $48$ are excluded. The two contributions at order $36$ arise from $6+30=18+18$. Thus
\[
 \begin{aligned}
 P_{72}(f_\alpha^2)
 &=\cos36\theta+\cos(36\theta+\alpha)\\
 &=2\cos(\alpha/2)\cos(36\theta+\alpha/2).
 \end{aligned}
\]
On $\mathcal A$ the trace-free stress in the rotating frame is
\[
 (U_\alpha\otimes U_\alpha)^0
 =r^{-2}f_\alpha^2\operatorname{diag}(2/3,-1/3,-1/3).
\]
The diagonal matrix has Frobenius norm $\sqrt{2/3}$ and the last cosine has normalized $L^2$ norm $1/\sqrt2$. This proves \eqref{eq:phase-stress}.

Finally, on $\mathcal A$ direct differentiation gives
\[
 \omega_3^{(\alpha)}(0)=-\frac{f_\alpha'}{r^2},\qquad
 (u_0^{(\alpha)}\cdot\nabla)u_0^{(\alpha)}
 =-\frac{f_\alpha^2}{r^3}e_r .
\]
Taking the curl of the momentum equation at $t=0$ yields
\[
 \partial_t\omega_3^{(\alpha)}(0)
 =\nu\Delta\omega_3^{(\alpha)}(0)-\frac{1}{r^4}\partial_\theta(f_\alpha^2).
\]
The scalar Laplacian preserves angular frequencies, so the diffusion term has no component at $\pm36$. Projecting the last identity and differentiating the formula for $P_{72}(f_\alpha^2)$ gives \eqref{eq:phase-vorticity}.
\end{proof}

\begin{comparison}
On $\mathcal A$ the initial axial vorticity has no component at $\pm36$ for any $\alpha$. At the two endpoints,
\[
 [\partial_t\omega_3^{(0)}(0)]_{\pm36}=\frac{72}{r^4}\sin36\theta,\qquad
 [\partial_t\omega_3^{(\pi)}(0)]_{\pm36}=0.
\]
The two interactions reinforce one another in the first case and cancel in the second. The equality of the James constants and the energy-normalized mixed box norms concerns the initial data only.
\end{comparison}

\subsection{Rigidity at maximal box norm}\label{sec:rigidity}

A single angular profile can have maximal box norm at any frequency. For a bounded solution on $Q_-$, equality on almost every nonzero circle determines the James constant at every angle.

\begin{proposition}\label{prop:boxrigidity}
Let $u$ be a bounded weak solution of \eqref{eq:NS} on $Q_-$ with $\nu>0$. Fix any closed subgroup $\Lambda\subseteq\T$ and put $f_E=(U_1+\ii U_2)/\sqrt E$ on $\{E=\|U\|_2^2>0\}$. The following conditions are equivalent. In (i), (iv) and (v) the assertions concern almost every nonzero circle, with the exceptional set in (v) independent of $h$.
\begin{enumerate}
\setlength{\itemsep}{0pt}
\item[\normalfont(i)] $\|f_E\|_{\Box(\Lambda,\T)}=1$.
\item[\normalfont(ii)] $u_3=0$ almost everywhere in $Q_-$.
\item[\normalfont(iii)] $u(x,t)=(b_1(t),b_2(t),0)$ almost everywhere for bounded measurable $b_1,b_2$.
\item[\normalfont(iv)] $\Jt_\pi=2$.
\item[\normalfont(v)] For every $h\in\T$,
\[
 J(\widetilde X_{u,h})=J(\widetilde X_{u,h}^*)=\sqrt{3-\cos h}.
\]
\end{enumerate}
\end{proposition}

\begin{proof}
By \eqref{eq:multi-block}, condition (i) gives
\[
 1=\sum_a q_a^2\le\Big(\sum_a q_a\Big)^2
   =\left(1-\frac{\|U_3\|_2^2}{E}\right)^2\le1 .
\]
This proves (ii), since $u_3$ also vanishes on the zero circles.

Write $\omega=\nabla\times u$. The interior estimates of \cite[Section~4]{KNSS} on translated time strips give uniform bounds on the spatial derivatives of $u$ and on $\partial_t\omega$. We first observe that if $\partial_t\omega=\nu\Delta\omega$, then $u$ is spatially constant. Indeed, the interior gradient estimate for the heat equation on arbitrarily large backward cylinders makes the bounded field $\omega$ constant. The identity $\int_{B_R}\omega\,dx=\int_{\partial B_R}n\times u\,dS$ then forces $\omega=0$ by boundedness of $u$. Hence $u$ is harmonic in space and bounded.

Under (ii), the stretching term in the third vorticity equation vanishes, so
\[
 \partial_t\omega_3+u\cdot\nabla\omega_3=\nu\Delta\omega_3 .
\]
We adapt the argument of \cite[proof of Theorem~5.1]{KNSS} to this scalar equation in three dimensions. If $A=\|\omega_3\|_\infty>0$, choose the sign of $\xi=\pm\omega_3$ so that $\sup\xi=A$. Fix $R>0$. After rescaling time to unit diffusivity, apply \cite[Lemma~2.1]{KNSS} on translates of $B_{2R}\times(-R^2,0)$ with tolerance $1/4$. The lemma gives a number $\delta_R\in(0,1/4]$ independent of the translate. Choose the centre of the top face where $\xi>(1-\delta_R)A$. The supremum of $|\xi|$ in this cylinder lies between $3A/4$ and $A$. On an earlier time slice the lemma gives $\xi\ge(3/4)^2 A>A/2$ throughout the concentric ball of radius $R$. Consequently
\[
 \tfrac12 A|B_R|\le \left|\int_{B_R}\omega_3\,dx\right|
 \le \|u\|_\infty\,|\partial B_R|,
\]
which is impossible as $R\to\infty$. Thus the horizontal velocity is divergence free and curl free in $(x_1,x_2)$. Its components are bounded harmonic functions on each horizontal plane for almost every $(z,t)$. They depend only on $z,t$, and $u_3=0$ makes the convection vanish. The vorticity therefore solves the heat equation, proving (iii).

Under (iii), $f_E$ is a unimodular multiple of $\e^{-\ii\theta}$ on every nonzero circle. This gives (i) for every $\Lambda$ and $c_U(h)=\cos h$ for all $h$. Formula \eqref{eq:Jfull} gives (v), which implies (iv).

Finally, (iv) and \eqref{eq:Jfull} give $\|U+T_\pi U\|_2=0$. Thus $\mathcal T_\pi u=-u$. By rotation covariance, $-u$ also solves \eqref{eq:NS} with the rotated pressure. Subtracting the two equations cancels the quadratic term. Taking the curl gives $\partial_t\omega=\nu\Delta\omega$. The observation above makes $u$ spatially constant, and $R_{-\pi}u=-u$ forces its third component to vanish. This proves (iii).
\end{proof}

\section*{Acknowledgements}
\addcontentsline{toc}{section}{Acknowledgements}

I thank the members of the Functional Analysis Research Team at the School of Mathematics and Statistics, Anqing Normal University, for helpful discussions and corrections.

The author used OpenAI's ChatGPT to assist with mathematical derivations, proof development and manuscript preparation. The author takes full responsibility for the content of this paper.

\begingroup
\fontsize{10.6}{13.5}\selectfont
\interlinepenalty=10000

\endgroup

\begin{thebibliography}{99}
\addcontentsline{toc}{section}{References}
\setlength{\itemsep}{7pt}
\setlength{\parskip}{0pt}
\raggedright

\bibitem{KNSS}
G. Koch, N. Nadirashvili, G. Seregin and V. \v{S}ver\'ak,
Liouville theorems for the Navier--Stokes equations and applications.
Acta Math. \textbf{203} (2009), 83--105.
\url{https://doi.org/10.1007/s11511-009-0039-6}

\bibitem{GL}
J. Gao, K.S. Lau,
On the geometry of spheres in normed linear spaces,
J. Aust. Math. Soc. A \textbf{48} (1990) 101--112.
\url{https://doi.org/10.1017/S1446788700035230}

\bibitem{LZ}
Y. Liu and P. Zhang,
On the global stability of large Fourier mode for 3-D Navier--Stokes equations.
Adv. Math. \textbf{438} (2024), 109475.
{\url{https://doi.org/10.1016/j.aim.2023.109475}}

\bibitem{James}
R.C. James,
Uniformly non-square Banach spaces.
Ann. of Math. (2) \textbf{80} (1964), 542--550.
\url{https://doi.org/10.2307/1970663}

\bibitem{Gao}
J. Gao,
The uniform degree of the unit ball of a Banach space (I).
Nanjing Daxue Xuebao, no.~1, 14--28 (1982) (in Chinese with English summary).

\bibitem{KMT}
M. Kato, L. Maligranda and Y. Takahashi,
On James and Jordan--von Neumann constants and the normal structure coefficient of Banach spaces.
Studia Math. \textbf{144} (2001), 275--295.
\url{https://doi.org/10.4064/sm144-3-5}

\bibitem{SST}
K.-S. Saito, M. Sato and R. Tanaka,
When does the equality $J(X^*)=J(X)$ hold for a two-dimensional Banach space $X$?
Acta Math. Sin. (Engl. Ser.) \textbf{31} (2015), 1303--1314.
\url{https://doi.org/10.1007/s10114-015-4539-3}

\bibitem{KST}
N. Komuro, K.-S. Saito and R. Tanaka,
A sufficient condition that $J(X^*)=J(X)$ holds for a Banach space $X$.
Tokyo J. Math. \textbf{41} (2018), 219--223.
\url{https://doi.org/10.3836/tjm/1502179259}

\bibitem{CSTY}
C.-C. Chen, R.M. Strain, T.-P. Tsai and H.-T. Yau,
Lower bound on the blow-up rate of the axisymmetric Navier--Stokes equations.
Int. Math. Res. Not. IMRN \textbf{2008} (2008), rnn016.
\url{https://doi.org/10.1093/imrn/rnn016}

\bibitem{SZhou}
G. Seregin and D. Zhou,
Regularity of solutions to the Navier--Stokes equations in ${\dot{B}}^{-1}_{\infty,\infty}$.
J. Math. Sci. (N.Y.) \textbf{244} (2020), 1003--1009. arXiv:1802.03600v2.
\url{https://doi.org/10.1007/s10958-020-04670-y}

\bibitem{AB}
D. Albritton and T. Barker,
On local Type I singularities of the Navier--Stokes equations and Liouville theorems.
J. Math. Fluid Mech. \textbf{21} (2019), Art. 43. arXiv:1811.00502v2.
\url{https://doi.org/10.1007/s00021-019-0448-z}

\bibitem{Ser}
G. Seregin,
Local regularity of axisymmetric solutions to the Navier--Stokes equations.
Anal. Math. Phys. \textbf{10} (2020), Art. 46. arXiv:2006.04140v1.
\url{https://doi.org/10.1007/s13324-020-00392-1}

\bibitem{LeiZ}
Z. Lei and Q.S. Zhang,
A Liouville theorem for the axially-symmetric Navier--Stokes equations.
J. Funct. Anal. \textbf{261} (2011), 2323--2345. arXiv:1011.5066v2.
\url{https://doi.org/10.1016/j.jfa.2011.06.016}

\bibitem{SZaj}
G. Seregin and W. Zajaczkowski,
A sufficient condition of regularity for axially symmetric solutions to the Navier--Stokes equations.
SIAM J. Math. Anal. \textbf{39} (2007), 669--685. arXiv:math/0702720v1.
\url{https://doi.org/10.1137/060669838}

\bibitem{SS}
G. Seregin and V. \v{S}ver\'ak,
On Type I singularities of the local axi-symmetric solutions of the Navier--Stokes equations.
Comm. Partial Differential Equations \textbf{34} (2009), 171--201. arXiv:0804.1803v1.
\url{https://doi.org/10.1080/03605300802683687}

\bibitem{CGR}
F.C. Cidral, E.M. Galego and M.A. Rinc\'on-Villamizar,
Optimal extensions of the Banach--Stone theorem.
J. Math. Anal. Appl. \textbf{430} (2015), 193--204.
\url{https://doi.org/10.1016/j.jmaa.2015.04.060}

\bibitem{GPSq}
E.M. Galego and A.L. Porto da Silva,
An Amir--Cambern theorem for quasi-isometries of $C_0(K,X)$ spaces.
Pacific J. Math. \textbf{297} (2018), 87--100.
\url{https://doi.org/10.2140/pjm.2018.297.87}

\bibitem{GPSd}
E.M. Galego and A.L. Porto da Silva,
Isomorphisms of $C_0(K,X)$ spaces with large distortion.
Math. Nachr. \textbf{292} (2019), 996--1007.
\url{https://doi.org/10.1002/mana.201800038}

\bibitem{LWB}
Q. Liu, Y. Wang and M. Bao,
How orthogonality influences geometric constants.
Preprint, arXiv:2507.17122v5 [math.FA] (2026).
\url{https://arxiv.org/abs/2507.17122v5}

\bibitem{KM01}
M. Kato and L. Maligranda,
On James and Jordan--von Neumann constants of Lorentz sequence spaces.
J. Math. Anal. Appl. \textbf{258} (2001), 457--465.
\url{https://doi.org/10.1006/jmaa.2000.7367}

\bibitem{MS09}
K.-I. Mitani and K.-S. Saito,
Dual of two dimensional Lorentz sequence spaces.
Nonlinear Anal. \textbf{71} (2009), 5238--5247.
\url{https://doi.org/10.1016/j.na.2009.04.007}

\bibitem{JN35}
P. Jordan and J. von Neumann,
On inner products in linear, metric spaces.
Ann. of Math. (2) \textbf{36} (1935), 719--723.
\url{https://doi.org/10.2307/1968653}

\bibitem{Clarkson37}
J.A. Clarkson,
The von Neumann--Jordan constant for the Lebesgue spaces.
Ann. of Math. (2) \textbf{38} (1937), 114--115.
\url{https://doi.org/10.2307/1968512}

\bibitem{LLZrig}
X. Li, Y. Liu and P. Zhang,
The rigidity of periodic solutions to Navier--Stokes equations with finite Fourier expansions.
Preprint (2026), \href{https://arxiv.org/abs/2612.27700}{arXiv:2612.27700}.

\bibitem{LLZcirc}
X. Li, Y. Liu and P. Zhang,
A quarter-logarithmic circulation criterion for the axisymmetric Navier--Stokes equations.
Preprint (2026), \href{https://arxiv.org/abs/2612.39204}{arXiv:2612.39204}.

\bibitem{ET}
T. Eisner and T. Tao,
Large values of the Gowers--Host--Kra seminorms.
J. Anal. Math. \textbf{117} (2012), 133--186.
\url{https://doi.org/10.1007/s11854-012-0018-2}

\bibitem{HK}
S. Herr and B. Kwak,
Global well-posedness of the cubic nonlinear Schr\"odinger equation on $\T^2$.
Invent. Math. \textbf{245} (2026), 513--629.
\url{https://doi.org/10.1007/s00222-026-01418-4}

\bibitem{TZ}
T. Tao and T. Ziegler,
Concatenation theorems for anti-Gowers-uniform functions and Host--Kra characteristic factors.
Discrete Anal. (2016), Paper No.~13, 61 pp.
\href{https://arxiv.org/abs/1603.07815}{arXiv:1603.07815}.

\bibitem{LRT}
Z. Lei, X. Ren and G. Tian,
A geometric characterization of potential Navier--Stokes singularities.
Preprint (2025), \href{https://arxiv.org/abs/2501.08976}{arXiv:2501.08976}.

\end{thebibliography}
\end{document}